\documentclass[11pt]{amsart}

\usepackage{amsmath,amssymb,mathrsfs}
\usepackage[hidelinks]{hyperref}

\numberwithin{equation}{section}

\newtheorem{theorem}{Theorem}[section]
\newtheorem{proposition}[theorem]{Proposition}
\newtheorem{lemma}[theorem]{Lemma}

\newtheorem{definition}[theorem]{Definition}
\newtheorem{remark}[theorem]{Remark}
\newtheorem{assumption}[theorem]{Assumption}
\newtheorem{example}[theorem]{Example}

\newcommand{\R}{\mathbb{R}}
\newcommand{\Z}{\mathcal Z}
\newcommand{\E}{\mathcal E}
\newcommand{\D}{\mathcal D}
\newcommand{\C}{\mathcal C}
\newcommand{\I}{\mathcal I}
\newcommand{\J}{\mathcal J}
\newcommand{\A}{\mathcal A}
\newcommand{\skw}{\operatorname{skw}}
\newcommand{\sym}{\operatorname{sym}}
\newcommand{\Div}{\operatorname{div}}
\newcommand{\Curl}{\operatorname{curl}}
\newcommand{\cof}{\operatorname{cof}}
\newcommand{\SO}{\operatorname{SO}}

\usepackage{mathtools}
\usepackage[hmargin=1in,vmargin=0.9in]{geometry}
\usepackage{tikz}
\usepackage{graphicx}
\usepackage{booktabs}
\usepackage{subcaption}
\usetikzlibrary{calc,arrows.meta}

\newtheorem{observation}[theorem]{Observation}

\newcommand{\cK}{\mathcal{K}}
\newcommand{\cM}{\mathcal{M}}
\newcommand{\alphamat}{\alpha}
\allowdisplaybreaks

\title{Angular-momentum balance as a nonlinear constraint in data-driven finite elasticity}
\author{R.~Codina}
\address{R.~Codina: Department of Civil and Environmental Engineering, Universitat Po\-li\-t\`ec\-ni\-ca de Ca\-ta\-lu\-nya (UPC), Jordi Girona 1--3, 08034 Barcelona, Spain; and International Centre for Numerical Methods in Engineering (CIMNE), Edifici C1, Campus Nord UPC, C/ Gran Capit\`a, S/N, 08034 Barcelona, Spain. ORCID: \href{https://orcid.org/0000-0002-7412-778X}{0000-0002-7412-778X}}
\email{ramon.codina@upc.edu}

\author{C.~G.~Gebhardt}
\address{C.~G.~Gebhardt: Geophysical Institute and Bergen Offshore Wind Centre, University of Bergen, All\'{e}gaten 70, 5007 Bergen, Norway. ORCID: \href{https://orcid.org/0000-0003-0942-5526}{0000-0003-0942-5526}}
\email{cristian.gebhardt@uib.no}
\thanks{Corresponding author: C.~G.~Gebhardt (cristian.gebhardt@uib.no).}

\author{M.~Ortiz}
\address{M.~Ortiz: Division of Engineering and Applied Science, California Institute of Technology, 1200 East California Boulevard, Pasadena, CA 91125, USA; and International Centre for Numerical Methods in Engineering (CIMNE) and Universitat Polit\`ecnica de Catalunya (UPC), Edifici C1, Campus Nord UPC, C/ Gran Capit\`a, S/N, 08034 Barcelona, Spain}
\email{ortiz@caltech.edu}
\date{\today}

\begin{document}

\begin{abstract}
{We formulate a data-driven problem for three-dimensional finite elasticity whose local state is the pair $(F,P)$ of deformation gradient and first Piola--Kirchhoff stress. Compatibility, force equilibrium, and their boundary conditions are linear, while conservation of angular momentum is imposed by the nonlinear pointwise constraint $PF^T-FP^T=0$. The analysis uses the $L^p$--$L^q$ framework, div--curl convergence, material-frame indifference, coercivity, and div--curl closedness to establish compactness and convergence results for the constrained, penalized, and discretized problems. A manufactured twisting-column example supplies an exact solution and a controlled angular-momentum violation. For approximations with $O(h)$ $L^2$-errors in both fields, we prove an $O(h)$ bound for the angular-momentum residual in $L^1$, without requiring exact compatibility or equilibrium. Finite-element computations exhibit $O(h)$ decay of the $L^2$ residual, cellwise enforcement to solver tolerance by a discrete multiplier, and exact $L^1$ penalization above the computed discrete multiplier threshold.}
\end{abstract} 


\maketitle

\section{Introduction}

Over the past decade, data-driven computational mechanics (DDCM) has developed into a model-free alternative to the classical practice of condensing experimental observations
into a parametrized constitutive law. Instead of fitting a stress--strain function and then solving a boundary-value problem with it, DDCM poses the problem directly in a phase
space of local material states. In finite elasticity, these states are pairs $(F,P)$ of deformation gradient and first Piola--Kirchhoff stress. The sought field must satisfy the
universal laws of mechanics exactly, while lying as close as possible, in a suitable metric, to a set of observed material states~\cite{KirchdoerferOrtiz2016}. Kinematic compatibility and balance of linear momentum hold for every material, and they are imposed as hard constraints. Empirical information enters only through the distance to the data set. This division of roles removes the modeling step, and with it the bias and calibration uncertainty that any choice of functional form introduces. The approach has
been extended to dynamics~\cite{KirchdoerferOrtiz2018}, to noisy data~\cite{KirchdoerferOrtiz2017}, to strongly nonlinear responses~\cite{Galetzka2021} and to ansatz-free inference~\cite{ContiHoffmannOrtiz2023a,ContiHoffmannOrtiz2023b}. Its mathematical foundations rest on a notion of convergence of data sets together with a transversality condition between data and constraints. These foundations were developed first for linear elasticity~\cite{ContiMullerOrtiz2018} and then for finite elasticity~\cite{ContiMullerOrtiz2020}.

In finite elasticity, compatibility, $F=\nabla\varphi$, and force balance, $\operatorname{div}P+f=0$, are linear in $(\varphi,F,P)$, $\varphi$ being the deformation and $f$ the vector of body forces. Balance of angular momentum is not. In terms of the nominal variables, it requires that $PF^T$ be symmetric at every material point of the computational domain $\Omega$, that is,
\begin{equation*}
    \mathcal{A}(F,P) := PF^T - FP^T = 0 \qquad \text{a.e. in } \Omega ,
\end{equation*}
a quadratic, pointwise constraint on the local state. In the classical theory this condition never has to be imposed. Any stress response $T(F)$ derived from a frame-indifferent stored energy satisfies $T(F)F^T\in\mathbb{R}^{3\times 3}_{\rm sym}$ identically, so angular momentum is built into the constitutive law. A material data set carries no such structure. Measurements may be noisy, may be recorded in a frame-dependent way, or may be contaminated by instrumentation artifacts that leak a spurious moment into the recorded stresses. Even when every observation is moment-balanced, the state that minimizes the distance to the data is generally not a data point and need not inherit the symmetry. In the data-driven setting, angular momentum must therefore be accounted for explicitly. It can be placed either on the material side, by filtering the data, or on the admissible side, as an additional constraint on the computed fields. The second option is the natural one when the data are corrupted: the nearest material state is then allowed to violate the balance, while the computed state is not. This parallels our companion treatment of the second law of thermodynamics in data-driven porous-media flow~\cite{CodinaGebhardtOrtizPorous}. The analytical framework of Sections~\ref{sec:theory} and~\ref{sec:numerics} (penalty and Lagrange-multiplier formulations, exact penalization under a global saddle-point hypothesis, penalty $\Gamma$-limit and fully discrete diagonal convergence) follows that of~\cite{CodinaGebhardtOrtizPorous}, with the bilinear angular-momentum equality $PF^T-FP^T=0$ in place of the scalar thermodynamic sign constraint; this bilinear structure requires compensated compactness for the products and an $L^1$ penalty instead of a positive-part penalty.

Imposing $\mathcal{A}(F,P)=0$ as a hard constraint requires care because the natural phase space is $L^p\times L^q$, with conjugate exponents, and the residual belongs only to $L^1$. The moment-balanced set $\mathcal C$ alone is not weakly sequentially closed. Conti, M\"uller and Ortiz (CMO) \cite[Lemmas 2.8 and 3.3]{ContiMullerOrtiz2020} already established weak sequential closedness of $\mathcal E=\mathcal E_0\cap\mathcal C$ using compensated compactness: on $\mathcal E_0$, $\operatorname{curl}F=0$ and $\operatorname{div}P=-f$, so every entry of $P_kF_k^T$ converges in distributions to the corresponding entry of $PF^T$ under weak phase-space convergence. Thus the equality passes to the limit exactly. We recall this result as the starting point for the penalty and discretization analysis.%

We also recall the conditional zero-distance attainment result of \cite[Theorem 5.5]{ContiMullerOrtiz2020}: under coercivity and div--curl closedness of moment-balanced material data, a sequence with vanishing deviation has a limit in the intersection of the admissible and material sets. The zero-infimum assumption must be verified for the specified loads and boundary conditions; it is not implied by the material hypotheses. When the infimum over $\mathcal E_0$ is zero, this result also gives a zero-distance solution in $\mathcal E$. When the infimum of the deviation functional is strictly positive, imposing angular-momentum balance on the material data set and imposing it on the admissible states are not necessarily equivalent. When the material data set is the graph of a constitutive law, an admissible state with zero deviation from the material data is a weak solution of the corresponding classical finite-elasticity boundary-value problem. This equivalence does not, by itself, establish the existence of such solutions.%

For positive-distance problems the direct method additionally requires appropriate lower semicontinuity and a finite-energy admissible state. Neither property follows from ordinary closedness, objectivity or coercivity of the material set. Nonconvex point clouds and objective data sets may admit oscillations that defeat lower semicontinuity. The original problem may then fail to attain its infimum. In the absence of weak lower semicontinuity, one may seek minimizers of the weakly lower-semicontinuous envelope of the original functional. However, minimizers of the relaxed functional need not be minimizers of the original functional, and existence for the relaxed problem does not establish existence for the original data-driven problem. Nevertheless, owing to the weak closedness of $\mathcal E$, relaxation along admissible sequences preserves angular-momentum balance exactly.%

A natural computational enforcement of the angular-momentum constraint uses a skew Lagrange multiplier $\Lambda\in L^\infty(\Omega;\R^{3\times3}_{\rm skw})$. The supremum of its pairing with the residual represents the indicator of $\mathcal C$ exactly, but does not imply a min--max identity or existence of a saddle point. The linearization of the constraint maps the reflexive phase space continuously into the nonreflexive space $L^1$; it cannot be onto, since quotients of reflexive Banach spaces are reflexive. A standard surjectivity-based multiplier theorem is therefore unavailable. Discretely, eliminating the symmetric multiplier components removes a redundant nullspace but does not establish an inf--sup condition.%

Restricting multipliers to $|\Lambda|\le\rho$ gives the $L^1$ penalty $\rho\int_\Omega|\mathcal A(F,P)|\,\mathrm{d}x$, which is finite in the natural phase space and weakly lower semicontinuous on $\mathcal E_0$. Under the explicit hypotheses of Assumption~\ref{ass:deviation}, the penalized problems attain their minima and sequentially $\Gamma$-converge to the constrained problem as $\rho\to\infty$. If a global saddle point exists, a weight at least as large as its multiplier norm makes that saddle-point state a global penalized minimizer; strict inequality ensures that every global penalized minimizer is constrained. A stationary multiplier alone does not supply this guarantee. The bounded-multiplier projection characterizes stationary enforcement and is used in our semismooth Newton computations.%

A manufactured twisting column supplies a smooth isochoric deformation, explicit body forces and tractions for a family of objective polyconvex energies, and a skew-injection identity $\Delta P=\Sigma F^{-T}$ for controlled data corruption. This is a reconstruction benchmark with a prescribed target state at each material point, rather than an objective constitutive data set. First-order $L^2$ errors of both fields imply a first-order $L^1$ residual independently of compatibility or equilibrium. The numerical studies report first-order residual decay in both $L^1$ and $L^2$, cellwise moment balance to solver tolerance, and agreement of reported diagnostics for the two enforcement methods on the tested meshes. No uniform multiplier bound or global optimality of all stationary solves is inferred.%

Section~\ref{sec:theory} recalls the CMO phase-space framework and conditional zero-distance theorem, develops the penalty analysis and discusses its constitutive limitations. Section~\ref{sec:numerics} establishes conditional discrete convergence and a discrete compensated-compactness result, and specializes to single-state reconstruction. Section~\ref{sec:example} presents the manufactured benchmark and numerical enforcement studies. Section~\ref{sec:conclusions} summarizes the results and remaining questions.%

\section{Theory}
\label{sec:theory}

\subsection{Classical three-dimensional finite elasticity}

Let $\Omega\subset\R^3$ be a bounded, connected, open Lipschitz domain. Let $\Gamma_D$ and $\Gamma_N$ be disjoint relatively open subsets of $\partial\Omega$ whose closures cover $\partial\Omega$ up to $\mathcal H^2$-null sets, and assume $\mathcal H^2(\Gamma_D)>0$. The unknown deformation is
\begin{equation}
    \varphi:\Omega\to\R^3,
\end{equation}
its deformation gradient is $F=\nabla\varphi:\Omega\to\R^{3\times3}$, and the first Piola--Kirchhoff stress is $P:\Omega\to\R^{3\times3}$. Given a body force $f$, a prescribed deformation $g_D$, and a prescribed nominal traction $h_N$, the material-independent field equations are
\begin{subequations}\label{eq:linear-laws}
\begin{align}
        F&=\nabla\varphi &&\text{in }\Omega,\label{eq:compatibility}\\
        \Div P+f&=0 &&\text{in }\Omega,\label{eq:equilibrium}\\
        \varphi&=g_D &&\text{on }\Gamma_D,\label{eq:dirichlet}\\
        P\nu&=h_N &&\text{on }\Gamma_N.\label{eq:neumann}
\end{align}
\end{subequations}
Here $\Div$ acts rowwise and $\nu$ is the outward unit normal. All relations in \eqref{eq:linear-laws} are linear in $(\varphi,F,P)$. Conservation of angular momentum is the additional nonlinear pointwise constraint
\begin{equation}\label{eq:angular-momentum}
    PF^T-FP^T=0\qquad\text{a.e. in }\Omega.
\end{equation}
Equivalently, $PF^T\in\R^{3\times3}_{\sym}$ a.e. The order in \eqref{eq:angular-momentum} is consistent with the convention that $P$ has a spatial row index and a referential column index.

Let $p,q\in(1,\infty)$ be conjugate exponents,
\begin{equation}\label{eq:conjugate}
    \frac1p+\frac1q=1.
\end{equation}
We assume
\begin{equation}
    f\in L^q(\Omega;\R^3),\qquad
    g_D\in W^{1-1/p,p}(\partial\Omega;\R^3),\qquad
    h_N\in W^{-1/q,q}(\partial\Omega;\R^3),
\end{equation}
although regularity for $f$ could be weakened. The traction condition is understood in the normal-trace sense. Equivalently, force equilibrium and the Neumann condition can be written weakly as
\begin{equation}\label{eq:weak-equilibrium}
    \int_\Omega P:\nabla v\,\mathrm{d} x
    =\int_\Omega f\cdot v\,\mathrm{d} x+\langle h_N,v\rangle_{\Gamma_N}
    \qquad\text{for every }v\in W_D^{1,p}(\Omega;\R^3),
\end{equation}
where
\begin{equation}
    W_D^{1,p}(\Omega;\R^3)
    :=\{v\in W^{1,p}(\Omega;\R^3):v=0\text{ on }\Gamma_D\}.
\end{equation}

A classical elastic material may be specified by a stress response $T:\R^{3\times3}\to\R^{3\times3}$,
\begin{equation}\label{eq:constitutive-graph}
    P=T(F),
\end{equation}
or by a stored-energy density $W$ with $T=DW$. Objectivity requires
\begin{equation}\label{eq:objectivity}
    W(QF)=W(F)\qquad\text{for every }Q\in\SO(3),
\end{equation}
and differentiation of \eqref{eq:objectivity} gives
\begin{equation}
    T(QF)=QT(F),\qquad T(F)F^T\in\R^{3\times3}_{\sym}.
\end{equation}
Thus an objective hyperelastic law satisfies angular-momentum conservation automatically. In the data-driven setting, however, the material set need not be a graph and \eqref{eq:angular-momentum} must be accounted for explicitly, either on the admissible side or on the material side.

\subsection{Data-driven formulation}

\subsubsection{Phase space and admissible sets}

The natural phase space is the reflexive Banach space
\begin{equation}\label{eq:phase-space}
    \Z:=L^p(\Omega;\R^{3\times3})\times L^q(\Omega;\R^{3\times3}),
    \qquad z=(F,P),
\end{equation}
with norm
\begin{equation}
    \lVert z\rVert_\Z:=\lVert F\rVert_{L^p}+\lVert P\rVert_{L^q}.
\end{equation}
For simplicity, all quantities in this section are taken to be dimensionless, so that $F$ and $P$ can be measured in the same norm without scaling factors; in Section~\ref{sec:singleton}, where $P$ carries units of stress, we introduce the appropriate scaling coefficients.

Define the affine set satisfying the linear geometric and conservation laws by
\begin{equation}\label{eq:E0}
    \begin{split}
        \E_0:=\big\{(F,P)\in\Z:\;&\text{there exists }\varphi\in W^{1,p}(\Omega;\R^3)
        \text{ such that }F=\nabla\varphi,\\
        &\varphi=g_D\text{ on }\Gamma_D,
        \text{ and \eqref{eq:weak-equilibrium} holds}\big\}.
    \end{split}
\end{equation}
The angular-momentum set and the fully admissible set are
\begin{equation}\label{eq:C-and-E}
    \C:=\{(F,P)\in\Z:PF^T-FP^T=0\text{ a.e.}\},
    \qquad \E:=\E_0\cap\C.
\end{equation}
Although $\E_0$ is affine, $\C$ is nonlinear and $\E$ is generally nonconvex. Neither orientation preservation ($\det F>0$) nor global noninterpenetration is imposed in this phase-space formulation, as in the basic CMO framework. Moment balance cannot enforce these restrictions (take $P=0$). The results concern the stated enlarged admissible class; adding physical invertibility restrictions requires separate compactness and recovery arguments.%

\begin{definition}[Div--curl convergence] \label{def:divcuurlconv}
A sequence $(F_k,P_k)\in\Z$ div--curl converges to $(F,P)\in\Z$ if
\begin{equation}
    F_k\rightharpoonup F\text{ in }L^p,
    \qquad P_k\rightharpoonup P\text{ in }L^q,
\end{equation}
and
\begin{equation}
    \Curl F_k\to\Curl F\text{ in }W^{-1,p},
    \qquad \Div P_k\to\Div P\text{ in }W^{-1,q}.
\end{equation}
The operators act rowwise.
\end{definition}

The div--curl lemma implies, under this convergence,
\begin{equation}\label{eq:div-curl-products}
    P_kF_k^T\rightharpoonup PF^T
    \qquad\text{in }\mathcal D'(\Omega;\R^{3\times3}),
    \qquad F_k:P_k\rightharpoonup F:P,
\end{equation}
where the last expression is to be read simply as $F_k:P_k\rightharpoonup F:P$ in distributions. In particular, the nonlinear product appearing in angular momentum is stable under the compatible/equilibrated weak convergence generated by $\E_0$.

\begin{lemma}[Weak closedness of the admissible set]\label{lem:weak-closed}
The sets $\E_0$ and $\E$ are sequentially weakly closed in $\Z$ \cite[Lemma 3.3]{ContiMullerOrtiz2020}.%
\end{lemma}

\begin{proof}
Let $(F_k,P_k)\in\E_0$ converge weakly to $(F,P)$. The Poincar\'e inequality and the fixed Dirichlet trace bound the associated deformations $\varphi_k$ in $W^{1,p}$. A subsequence converges weakly to a deformation $\varphi$ with $F=\nabla\varphi$ and trace $g_D$. Passing to the limit in \eqref{eq:weak-equilibrium} gives equilibrium and the traction condition, hence $(F,P)\in\E_0$. If additionally $(F_k,P_k)\in\E$, compatibility gives $\Curl F_k=0$ and equilibrium gives $\Div P_k=-f$. The div--curl lemma yields $P_kF_k^T\rightharpoonup PF^T$ in distributions. Since every $P_kF_k^T$ is symmetric, $PF^T$ is symmetric, and $(F,P)\in\E$.
\end{proof}

\subsubsection{Material data and deviation functional}

Let $\D_{\rm loc}\subset\R^{3\times3}\times\R^{3\times3}$ be the set of attainable local material states. The corresponding global local-material set is
\begin{equation}\label{eq:global-D}
    \D:=\{(F,P)\in\Z:(F(x),P(x))\in\D_{\rm loc}\text{ for a.e. }x\in\Omega\}.
\end{equation}
Material-frame indifference is expressed directly at the data-set level by
\begin{equation}\label{eq:data-objectivity}
    (F,P)\in\D_{\rm loc}\Longrightarrow(QF,QP)\in\D_{\rm loc}
    \qquad\text{for every }Q\in\SO(3).
\end{equation}
If angular momentum is built into the material data, we also require
\begin{equation}\label{eq:data-moment}
    (F,P)\in\D_{\rm loc}\Longrightarrow PF^T-FP^T=0.
\end{equation}

Let $V:\R^{3\times3}\to[0,\infty)$ be convex, $V(0)=0$, and let $V^*$ be its convex conjugate. Assume that constants $c_p,c_q>0$ exist such that
\begin{equation}\label{eq:V-growth}
    V(A)\ge c_p|A|^p,
    \qquad V^*(B)\ge c_q|B|^q.
\end{equation}
For example, $V(A)=|A|^p/p$ and $V^*(B)=|B|^q/q$. Convexity here concerns the auxiliary deviation function, not the physical stored energy $W$. An objective $W$ with stress-free rotations as its only global minimizers cannot be convex: the midpoint of $I$ and $\operatorname{diag}(-1,-1,1)$ is singular and would also minimize a convex $W$. Frame indifference alone does not preclude convexity (e.g., $W(F)=|F|^2$), but convexity is incompatible with this physical ground-state structure and a compression barrier. For objective deviation measurements one may also require $V(QA)=V(A)$, as for the norm powers above. Set%
\begin{equation}\label{eq:local-deviation}
    \psi_{\D_{\rm loc}}(F,P)
    :=\inf_{(F',P')\in\D_{\rm loc}}
    \big\{V(F-F')+V^*(P-P')\big\}.
\end{equation}

We call
\begin{equation}\label{eq:deviation-energy}
    \Psi_0(F,P) := \int_\Omega \psi_{\mathcal{D}_{\rm loc}}(F(x),P(x))\,\mathrm{d} x
\end{equation}
the \emph{deviation energy} of the state $(F,P)\in \Z$, and, for a pair of states $(F,P)\in \Z$ and $(F',P')\in\mathcal{D}$,
\begin{equation}\label{eq:deviation-energy-pair}
    \Psi(F,P;F',P') := \int_\Omega \bigl\{ V(F-F') + V^*(P-P') \bigr\}\,\mathrm{d} x .
\end{equation}
By definition of $\psi_{\mathcal{D}_{\rm loc}}$, $\Psi_0(F,P)\le\Psi(F,P;F',P')$ for every $(F',P')\in\mathcal{D}$. When $\mathcal{D}_{\rm loc}$ is closed, measurable selection of near-optimal material states shows that $\Psi_0(F,P)$ is the infimum of $\Psi(F,P;\cdot,\cdot)$ over $\mathcal{D}$. The definitions apply verbatim when the local data set depends on $x$, as for the single-state data sets of Section~\ref{sec:singleton}.

The data-driven finite-elasticity problem for a nonempty closed local data set (or a measurable closed-valued family with an integrable selection) is%
\begin{equation}\label{eq:DD-problem}
    \inf_{(F,P)\in\mathcal{E}} \Psi_0(F,P),
\end{equation}
or, equivalently,
\begin{equation}\label{eq:two-field-DD}
    \inf_{(F,P)\in\mathcal{E},\ (F',P')\in\mathcal{D}} \Psi(F,P;F',P').
\end{equation}
This separates universal field laws from empirical material information.

\begin{remark}[Two equivalent locations for angular momentum]
Under the hypotheses of Theorem~\ref{thm:zero-existence}, if the infimum over $\E_0$ is zero, it is attained in $\E\cap\D$; conversely, a zero-distance solution in $\E$ is also one in $\E_0$. At positive distance one only has $\inf_{\E_0}\Psi_0\le\inf_{\E}\Psi_0$, with possible strict inequality even when the data are moment-balanced. Retaining $\E=\E_0\cap\C$ is essential when the computed state must satisfy moment balance.%
\end{remark}

\subsection{Coercivity, compactness, and closedness}

\begin{definition}[$(p,q)$-coercive material data]
The local data set $\mathcal{D}_{\rm loc}$ is $(p,q)$-coercive if the power
density $(F,P)\mapsto F:P$ is coercive on $\mathcal{D}_{\rm loc}$, in the
sense that there exist constants $c_F,c_P,c>0$ such that
\begin{equation}\label{eq:data-coercivity}
    \frac{1}{c_F}|F|^p+\frac{1}{c_P}|P|^q-c\le F:P
    \qquad\text{for every } (F,P)\in\mathcal{D}_{\rm loc}.
\end{equation}
\end{definition}
Since $\mathcal{D}_{\rm loc}$ need not be a graph, coercivity is a property of the set rather than of a constitutive map.

For $(F,P)\in\E_0$, with $\varphi$ the associated deformation in the definition of $\E_0$ (unique by Poincar\'e's inequality, since $F=\nabla\varphi$, $\varphi=g_D$ on $\Gamma_D$, $\Omega$ is connected and $\mathcal H^2(\Gamma_D)>0$), integration by parts gives the power identity
\begin{equation}\label{eq:power-identity}
    \int_\Omega F:P\,\mathrm{d} x
    =\int_\Omega f\cdot\varphi\,\mathrm{d} x+\langle P\nu,\varphi\rangle_{\partial\Omega}.
\end{equation}
Identity \eqref{eq:power-identity} involves the normal trace $P\nu$ on $\partial\Omega$. For $(F,P)\in\mathcal{E}_0$ this trace is well defined: testing \eqref{eq:weak-equilibrium} with
$v\in C^\infty_c(\Omega;\mathbb{R}^3)$ gives $\operatorname{div}P=-f\in L^q$ (recall that this is the regularity assumed for $f$), so that $P\nu\in W^{-1/q,q}(\partial\Omega;\mathbb{R}^3)$ is defined through Green's formula. The estimate we need, however, involves only $\|P\|_{L^q}$, and it can be derived without any trace of $P$. Let $G\in W^{1,p}(\Omega;\mathbb{R}^3)$ be a lifting of $g_D$ with $\|G\|_{W^{1,p}}\le C\|g_D\|_{W^{1-1/p,p}(\partial\Omega)}$. Since $\varphi-G\in W^{1,p}_D(\Omega;\mathbb{R}^3)$, the weak equilibrium equation \eqref{eq:weak-equilibrium} with $v=\varphi-G$ gives
\begin{equation}\label{eq:power-weak}
    \int_\Omega F:P\,\mathrm{d} x
    = \int_\Omega P:\nabla G\,\mathrm{d} x + \int_\Omega f\cdot(\varphi-G)\,\mathrm{d} x
    + \langle h_N,\varphi-G\rangle_{\Gamma_N} .
\end{equation}
This identity holds for every $(F,P)\in\mathcal{E}_0$ with $P$ merely in $L^q$, and it coincides with \eqref{eq:power-identity} whenever $P\nu$ is defined, since then $\langle P\nu,\varphi\rangle_{\Gamma_D}=\langle P\nu,G\rangle_{\Gamma_D}$. Each term on the right-hand side of \eqref{eq:power-weak} is now estimated separately. By H\"older's inequality,
$|\int_\Omega P:\nabla G\,\mathrm{d} x|\le\|P\|_{L^q}\|G\|_{W^{1,p}}$. By the Poincar\'e inequality on $W^{1,p}_D(\Omega;\mathbb{R}^3)$, $\|\varphi-G\|_{W^{1,p}}\le C\|\nabla(\varphi-G)\|_{L^p}
\le C(\|F\|_{L^p}+\|G\|_{W^{1,p}})$. Consequently, $|\int_\Omega f\cdot(\varphi-G)\,\mathrm{d} x|\le C\|f\|_{L^q}(\|F\|_{L^p}+\|G\|_{W^{1,p}})$ and, by the trace theorem, $|\langle h_N,\varphi-G\rangle_{\Gamma_N}|\le C\|h_N\|_{W^{-1/q,q}}(\|F\|_{L^p}+\|G\|_{W^{1,p}})$. Collecting terms yields
\begin{equation}\label{eq:power-bound}
    \int_\Omega F:P\,\mathrm{d} x\le C_E\big(1+\lVert F\rVert_{L^p}+\lVert P\rVert_{L^q}\big).
\end{equation}

We now derive the fundamental estimate:
\begin{proposition}[Fundamental estimate]\label{prop:fundamental}
Assume \eqref{eq:V-growth} and that $\mathcal{D}_{\rm loc}$ is $(p,q)$-coercive. Then there exists a constant $C>0$, depending only on $p$, $q$, $c_p$, $c_q$, $c_F$, $c_P$, $c$, $|\Omega|$ and $C_E$, such that
\begin{equation}\label{eq:fundamental}
    \|F\|^p_{L^p}+\|P\|^q_{L^q}+\|F'\|^p_{L^p}+\|P'\|^q_{L^q}
    \le C\bigl(1+\Psi(F,P;F',P')\bigr)
\end{equation}
for every $(F,P)\in\mathcal{E}_0$ and every $(F',P')\in\mathcal{D}$.
\end{proposition}

\begin{proof}
Write $a:=\|F-F'\|_{L^p}$, $b:=\|P-P'\|_{L^q}$ and $\Psi:=\Psi(F,P;F',P')$. By \eqref{eq:V-growth},
\begin{equation}\label{eq:fund-ab}
    c_p\,a^p+c_q\,b^q\le\Psi .
\end{equation}
Pointwise in $\Omega$,
\begin{equation*}
    F:P = F':P' + (F-F'):P' + F':(P-P') + (F-F'):(P-P') .
\end{equation*}
We integrate this identity over $\Omega$. The left-hand side is bounded above by \eqref{eq:power-bound}. On the right-hand side, the first term is bounded below by the $(p,q)$-coercivity \eqref{eq:data-coercivity}, and the remaining three terms are bounded by H\"older's inequality. Together with $\|F\|_{L^p}\le\|F'\|_{L^p}+a$ and $\|P\|_{L^q}\le\|P'\|_{L^q}+b$, this gives
\begin{equation*}
    \frac{1}{c_F}\|F'\|^p_{L^p}+\frac{1}{c_P}\|P'\|^q_{L^q}
    \le c|\Omega| + C_{\mathcal{E}}\bigl(1+\|F'\|_{L^p}+\|P'\|_{L^q}+a+b\bigr)
    + a\|P'\|_{L^q} + \|F'\|_{L^p}\,b + ab .
\end{equation*}
Let $\varepsilon>0$. Young's inequality with conjugate exponents $p,q$, with weight $\varepsilon$ where needed, gives
\begin{align*}
  a\|P'\|_{L^q} &\le \varepsilon\|P'\|^q_{L^q}+C_\varepsilon a^p, &
  \|F'\|_{L^p}\,b &\le \varepsilon\|F'\|^p_{L^p}+C_\varepsilon b^q, &
  ab &\le \tfrac1p a^p+\tfrac1q b^q,\\
  C_{\mathcal{E}}\|F'\|_{L^p} &\le \varepsilon\|F'\|^p_{L^p}+C_\varepsilon, &
  C_{\mathcal{E}}\|P'\|_{L^q} &\le \varepsilon\|P'\|^q_{L^q}+C_\varepsilon, &
  C_{\mathcal{E}}(a+b) &\le a^p+b^q+C .
\end{align*}
Choosing $\varepsilon\le\min\{1/(4c_F),1/(4c_P)\}$ and absorbing the $\varepsilon$-terms into the left-hand side yields
\begin{equation*}
    \|F'\|^p_{L^p}+\|P'\|^q_{L^q}\le C\bigl(1+a^p+b^q\bigr)\le C(1+\Psi),
\end{equation*}
where the last inequality follows from \eqref{eq:fund-ab}. Finally, $\|F\|^p_{L^p}\le2^{p-1}(\|F'\|^p_{L^p}+a^p)$ and $\|P\|^q_{L^q}\le2^{q-1}(\|P'\|^q_{L^q}+b^q)$, and \eqref{eq:fund-ab} once more gives \eqref{eq:fundamental}.
\end{proof}

\begin{theorem}[Compactness]\label{thm:compactness}
 See \cite[Theorem 3.5]{ContiMullerOrtiz2020}.
Assume \eqref{eq:V-growth} and that $\D_{\rm loc}$ is $(p,q)$-coercive. Let $(F_k,P_k)\in\E_0$ and $(F_k',P_k')\in\D$ have uniformly bounded deviation energy. Then a subsequence and states $(F,P)\in\E_0$, $(F',P')\in\Z$ exist such that
\begin{equation}\label{eq:weak-conv}
    (F_k,P_k)\rightharpoonup(F,P),
    \qquad (F_k',P_k')\rightharpoonup(F',P')
    \qquad\text{in }\Z.
\end{equation}
If the deviation energies tend to zero, then $(F,P)=(F',P')$, the differences converge strongly in $L^p\times L^q$, and $(F_k',P_k')$ div--curl converges to $(F,P)$. If $(F_k,P_k)\in\E$, then $(F,P)\in\E$.
\end{theorem}

\begin{proof}
By Proposition~\ref{prop:fundamental}, uniformly bounded deviation energy implies that $(F_k,P_k)$ and $(F_k',P_k')$ are bounded in $\Z$. Since $\Z$ is reflexive, a common subsequence converges weakly as stated in \eqref{eq:weak-conv}, and Lemma~\ref{lem:weak-closed} gives $(F,P)\in\mathcal{E}_0$, or $(F,P)\in\mathcal{E}$ if $(F_k,P_k)\in\mathcal{E}$ for all $k$.

Assume now that the deviation energies tend to zero. By \eqref{eq:V-growth},
\begin{equation*}
    c_p\|F_k-F_k'\|^p_{L^p}+c_q\|P_k-P_k'\|^q_{L^q}
    \le\Psi(F_k,P_k;F_k',P_k')\to 0 ,
\end{equation*}
so the differences converge strongly to zero in $L^p\times L^q$. In particular, their weak limits coincide, and $(F',P')=(F,P)$. Moreover, since $\operatorname{curl}F_k=0$, $\operatorname{curl}F=0$ and $\operatorname{div}P_k=-f=\operatorname{div}P$,
\begin{equation*}
    \begin{aligned}
        \operatorname{curl}F_k'&=\operatorname{curl}(F_k'-F_k)\to0=\operatorname{curl}F
        \qquad\text{in }W^{-1,p},\\
        \operatorname{div}P_k'&=\operatorname{div}(P_k'-P_k)-f\to-f=\operatorname{div}P
        \qquad\text{in }W^{-1,q}
    \end{aligned}
\end{equation*}
because $\operatorname{curl}:L^p\to W^{-1,p}$ and $\operatorname{div}:L^q\to W^{-1,q}$ are continuous. Together with the weak convergence $(F_k',P_k')\rightharpoonup(F,P)$, this is div--curl convergence in the sense of Definition~\ref{def:divcuurlconv}.
\end{proof}

\begin{remark}[Fundamental estimate and transversality]\label{rem:transversality}
Proposition~\ref{prop:fundamental} states that states of $\E_0$ and $\D$ at bounded distance are themselves bounded, which is the compactness ingredient in the proof of Theorem~\ref{thm:compactness} and, through it, of the existence result of Theorem~\ref{thm:zero-existence}. In~\cite{ContiMullerOrtiz2018} this property was obtained from a transversality condition imposed on the pair $(\E_0,\D)$ jointly, and hence depending indirectly on the boundary data and the external forces. Following~\cite{ContiMullerOrtiz2020}, for a given constraint set $\E_0$, i.e., for fixed loads and boundary data, it is here a consequence of hypotheses on the data alone: the $(p,q)$-coercivity \eqref{eq:data-coercivity} of $\D_{\rm loc}$ and the growth bounds \eqref{eq:V-growth} of $V$ and $V^*$. The power bound \eqref{eq:power-bound} used in the proof is a property of the given $\E_0$, derived from the weak power identity \eqref{eq:power-weak}, and not an additional hypothesis; the loads affect only the constant $C_E$. In this sense the fundamental estimate is a transversality property of $\E_0$ and $\D$ whose hypotheses concern only the material data.
\end{remark}

\begin{definition}[Local div--curl closedness]
The set $\D_{\rm loc}$ is locally $(p,q)$ div--curl closed if, for every bounded open $\omega\subset\R^3$, any sequence in the induced local-material set on $\omega$ that div--curl converges to $(F,P)$ has $(F(x),P(x))\in\D_{\rm loc}$ for a.e. $x\in\omega$.
\end{definition}

This property is the finite-kinematics replacement for ordinary weak closedness. It is compatible with oscillations and exploits compensated compactness. For $p\ge3$, minors such as $\det F$ are also stable in distributions under the relevant convergence, which is essential for objective three-dimensional energy densities.

\begin{theorem}[Existence of a zero-distance solution]\label{thm:zero-existence}
Assume \eqref{eq:V-growth} and let $\D_{\rm loc}$ be nonempty, closed, $(p,q)$-coercive, locally div--curl closed, material-frame indifferent and moment-balanced. If the infimum of $\Psi_0$ over $\E_0$ is zero, then there is $(F,P)\in\E\cap\D$, and both infima over $\E_0$ and $\E$ are attained at zero. In particular this applies if the infimum of \eqref{eq:DD-problem} is zero. This is the conditional zero-distance result of \cite[Theorem 5.5]{ContiMullerOrtiz2020}.%
\end{theorem}

\begin{proof}
Choose a zero-distance minimizing sequence in $\E_0$ and near-optimal material selections by the equivalence of the one- and two-field formulations. Theorem~\ref{thm:compactness} gives a common weak limit in $\E_0$ and div--curl convergence of the material sequence. Local div--curl closedness places the limit in $\D$, and moment balance of the data places it in $\C$, hence in $\E$. Thus the limiting state has zero deviation.%
\end{proof}

\begin{remark}\label{rem:positive-distance}
For positive minimum distance, existence requires lower semicontinuity of the deviation energy along div--curl convergent sequences, or a suitable relaxation. Ordinary closedness of a finite point cloud does not provide this property; see Section~\ref{subs:existence-open} below.
\end{remark}

\subsection{Recovery of classical finite elasticity}

Suppose $\D_{\rm loc}$ is the graph of $T$,
\begin{equation}
    \D_{\rm loc,T}:=\{(F,T(F)):F\in\R^{3\times3}\}.
\end{equation}
A zero-distance (strong data-driven) solution is a state $(F,P)\in\E\cap\D$. It is equivalent to a deformation $\varphi\in W^{1,p}(\Omega;\R^3)$ with $T(\nabla\varphi)\in L^q$ satisfying the following relations in the weak and trace senses:%
\begin{subequations}\label{eq:classical-recovery}
\begin{align}
        \Div T(\nabla\varphi)+f&=0 &&\text{in }\Omega,\\
        \varphi&=g_D &&\text{on }\Gamma_D,\\
        T(\nabla\varphi)\nu&=h_N &&\text{on }\Gamma_N,\\
        T(\nabla\varphi)(\nabla\varphi)^T
        -\nabla\varphi\,T(\nabla\varphi)^T&=0 &&\text{in }\Omega.
\end{align}
\end{subequations}
If $T=DW$ and $W$ is objective, the last line follows automatically. Consequently,
\begin{equation}
    (F,P)\in\E\cap\D
    \Longleftrightarrow
    F=\nabla\varphi,\qquad P=T(\nabla\varphi),\qquad
    \varphi\text{ solves \eqref{eq:classical-recovery}}.
\end{equation}

\noindent The equivalence is not a general existence theorem. Even when a physical polyconvex energy admits minimizers, the full weak Euler--Lagrange equations require justified first variations and stress integrability. Zero infimum cannot be inferred from polyconvexity alone for arbitrary constitutive laws and loads.

\subsection{Angular momentum as a strong constraint}

Define the moment residual
\begin{equation}\label{eq:moment-map}
    \A(F,P):=PF^T-FP^T=2\skw(PF^T)
    \in\R^{3\times3}_{\rm skw}.
\end{equation}
Since $F\in L^p$ and $P\in L^q$, H\"older's inequality gives
\begin{equation}
    \A(F,P)\in L^1(\Omega;\R^{3\times3}_{\rm skw}).
\end{equation}
The strong constrained functional is
\begin{equation}\label{eq:strong-functional}
    \J(F,P):=\I_{\E_0}(F,P)+\I_{\C}(F,P)
    +\int_\Omega\psi_{\D_{\rm loc}}(F,P)\,\mathrm{d} x,
\end{equation}
where $\I_S$ is zero on $S$ and $+\infty$ elsewhere.

\begin{proposition}[Sequential stability of angular momentum]\label{prop:AM-stability}
If $(F_k,P_k)\in\E_0$, $(F_k,P_k)\rightharpoonup(F,P)$ in $\Z$, and $\A(F_k,P_k)=0$ a.e., then $\A(F,P)=0$ in distributions and hence a.e.
\end{proposition}

\begin{proof}
Within $\E_0$, $\Curl F_k=0$ and $\Div P_k=-f$. Therefore the div--curl lemma passes both products $P_kF_k^T$ and $F_kP_k^T$ to their distributional limits. Their difference converges to $\A(F,P)$ and is identically zero.
\end{proof}

This is the moment-equilibrium part of \cite[Lemma 3.3]{ContiMullerOrtiz2020}; we use its distributional product convergence to analyze the penalty.%

\subsection{Existence for moment-imbalanced data---A discussion}
\label{subs:existence-open}

Theorem~\ref{thm:zero-existence} is conditional on zero infimum and concerns constitutive equilibrium. For general observations at positive distance we do not establish attainment without additional hypotheses. The direct method requires weak closedness of $\E$, coercivity, a finite-energy state in $\E$, and weak lower semicontinuity of the deviation on the admissible class. The first two are available under the stated conditions. Nonemptiness is not automatic: for a fixed deformation the stress must satisfy force and moment equilibrium simultaneously with the prescribed tractions. No general solvability assertion is made here.

The fourth ingredient is a genuine obstruction. The failure of weak lower semicontinuity can be illustrated by a standard rank-one lamination construction (see~\cite{ContiMullerOrtiz2018, FonsecaMuller1999} for the related theory of relaxation under differential constraints). For example, on the unit cube take $F_1=I$, $F_2=\operatorname{diag}(2,1,1)$, and the compact objective data set
\begin{equation}
    \D_{\rm loc}=\bigcup_{i=1}^2\{(QF_i,0):Q\in\SO(3)\}.
\end{equation}
It is moment-balanced and $(p,q)$-coercive because it is bounded. With zero loads, impose Dirichlet data on the two faces normal to $e_1$ equal to $\bar F x$, where $\bar F=(F_1+F_2)/2$. Let $w$ be a one-periodic Lipschitz scalar function with $w(0)=0$ and derivative alternating between $-1/2$ and $1/2$ on the two half-periods. Then $\varphi_k(x)=\bar F x+k^{-1}w(kx_1)e_1$, $P_k=0$ for integer $k$ are admissible, with gradients alternating between $F_1$ and $F_2$. They converge weakly to $(\bar F,0)$. Their deviation vanishes, whereas the limit has strictly positive deviation, since $\bar F$ is not in either rotation orbit. Thus (D3) below is not implied by objectivity, coercivity and closedness; this data set is not div--curl closed. Nonconvexity is not itself a proof of failure of lower semicontinuity, and not every objective set is nonconvex (a norm ball times $\{0\}$ is convex and objective).

The relevant relaxation is the weakly lower-semicontinuous envelope of $I_\E+\Psi_0$. Coercivity and weak sequential compactness yield abstract relaxed minimizers when the relaxed infimum is finite. An integral representation and recovery sequences respecting the nonlinear pointwise constraint are separate questions. In a suitable differential-constraint relaxation theory, quasiconvex envelopes are natural candidates~\cite{FonsecaMuller1999}; we do not assert an integral representation for this mixed-growth, extended-valued problem. In particular, relaxing $\Psi_0$ on $\E_0$ and subsequently imposing $\E$ need not equal relaxation on $\E$. Weak closedness of $\E$ ensures that any weak limit of constrained recovery sequences retains moment balance.

Under Assumption~\ref{ass:deviation}, including the independent lower-semicontinuity hypothesis (D3), constrained and penalized minimizers exist. This assumption is verified for the spatially prescribed singleton reconstruction data of Section~\ref{sec:singleton} when $\E\ne\emptyset$, as for the manufactured column. It is not established for general frame-indifferent constitutive data.%

\subsection{Lagrange-multiplier formulation}

Let
\begin{equation}
    \mathcal M:=L^\infty(\Omega;\R^{3\times3}_{\rm skw}).
\end{equation}
For $\Lambda\in\mathcal M$, define
\begin{equation}\label{eq:lagrangian}
    \mathscr L(F,P,\Lambda)
    :=\ \I_{\E_0}(F,P)
    +\int_\Omega\psi_{\D_{\rm loc}}(F,P)\,\mathrm{d} x
    +\int_\Omega\Lambda:\A(F,P)\,\mathrm{d} x.
\end{equation}
The multiplier is skew-symmetric and unrestricted in sign because angular momentum is an equality constraint.

\begin{proposition}[Exact pointwise dual representation]
For every $(F,P)\in\Z$,
\begin{equation}\label{eq:dual-indicator}
    \I_{\C}(F,P)
    =\sup_{\Lambda\in\mathcal M}
    \int_\Omega\Lambda:\A(F,P)\,\mathrm{d} x.
\end{equation}
Consequently,
\begin{equation}
    \inf_{(F,P)\in\Z}\sup_{\Lambda\in\mathcal M}
    \mathscr L(F,P,\Lambda)
    =\inf_{(F,P)\in\Z}\J(F,P).
\end{equation}
\end{proposition}

\begin{proof}
If $\A(F,P)=0$, the supremum is zero. Otherwise there is a measurable set of positive measure on which $\A(F,P)\ne0$. Taking bounded skew multipliers with arbitrarily large amplitude and aligned with $\A(F,P)$ makes the pairing arbitrarily large.
\end{proof}

The identity is an inf--sup representation, not by itself a min--max theorem. Because $(F,P)\mapsto\Lambda:\A(F,P)$ is bilinear and the material distance is generally nonconvex, interchanging infimum and supremum requires additional convexity or relaxation hypotheses.

\subsection{Penalty enforcement of angular momentum}

At the natural regularity $L^p\times L^q$, the residual belongs only to $L^1$. Define
\begin{equation}\label{eq:L1-penalty}
    \J_\rho(F,P)
    :=\I_{\E_0}(F,P)
    +\int_\Omega\psi_{\D_{\rm loc}}(F,P)\,\mathrm{d} x
    +\rho\int_\Omega|\A(F,P)|\,\mathrm{d} x,
    \qquad \rho\ge0.
\end{equation}

The analysis of the penalized problem rests on the following refinement of
Proposition~\ref{prop:AM-stability}. It shows that the moment residual is continuous in the sense
of distributions along weakly convergent sequences in $\mathcal{E}_0$, whether
or not the constraint is satisfied along the sequence.

\begin{lemma}[Distributional continuity of the moment residual]
\label{lem:A-continuity}
Let $(F_k,P_k)\in\mathcal{E}_0$ with $(F_k,P_k)\rightharpoonup(F,P)$ weakly in
$\Z$. Then $(F,P)\in\mathcal{E}_0$ and
\begin{equation}\label{eq:A-distributional}
    P_kF_k^T \to PF^T, \qquad
    \mathcal{A}(F_k,P_k)\to\mathcal{A}(F,P)
    \qquad\text{in } \mathcal{D}'(\Omega;\mathbb{R}^{3\times 3}).
\end{equation}
\end{lemma}

\begin{proof}
By Lemma~\ref{lem:weak-closed}, $(F,P)\in\mathcal{E}_0$. Let $\varphi_k,\varphi\in
W^{1,p}(\Omega;\mathbb{R}^3)$ be the deformations associated with $(F_k,P_k)$
and $(F,P)$. Since $\Omega$ is connected and $\mathcal{H}^2(\Gamma_D)>0$, each
deformation is uniquely determined by its gradient and its trace on
$\Gamma_D$. Let $G\in W^{1,p}(\Omega;\mathbb{R}^3)$ be a lifting of $g_D$.
Poincar\'e's inequality applied to $\varphi_k-G\in W^{1,p}_D(\Omega;
\mathbb{R}^3)$ shows that $(\varphi_k)$ is bounded in $W^{1,p}$. By Rellich's
theorem and uniqueness of the limit, the whole sequence satisfies
$\varphi_k\to\varphi$ strongly in $L^p(\Omega;\mathbb{R}^3)$.

Denote by $P^i$ the $i$-th row of $P$ and by $\varphi^l$ the $l$-th component
of $\varphi$, so that $(PF^T)_{il}=P^i\cdot\nabla\varphi^l$. Fix
$\eta\in C^\infty_c(\Omega)$. Then
\begin{equation}\label{eq:A-split}
    \int_\Omega \eta\, P_k^i\cdot\nabla\varphi_k^l\,\mathrm{d} x
    = \int_\Omega P_k^i\cdot\nabla(\eta\varphi_k^l)\,\mathrm{d} x
    - \int_\Omega \varphi_k^l\, P_k^i\cdot\nabla\eta\,\mathrm{d} x .
\end{equation}
The test function $v:=\eta\varphi_k^l e_i$ belongs to $W^{1,p}_0(\Omega;
\mathbb{R}^3)\subset W^{1,p}_D(\Omega;\mathbb{R}^3)$ and vanishes on
$\partial\Omega$. Moreover $P_k:\nabla v=P_k^i\cdot\nabla(\eta\varphi_k^l)$.
The weak equilibrium equation \eqref{eq:weak-equilibrium} therefore gives
\begin{equation*}
    \int_\Omega P_k^i\cdot\nabla(\eta\varphi_k^l)\,\mathrm{d} x
    = \int_\Omega f_i\,\eta\,\varphi_k^l\,\mathrm{d} x
    \;\longrightarrow\;
    \int_\Omega f_i\,\eta\,\varphi^l\,\mathrm{d} x
    = \int_\Omega P^i\cdot\nabla(\eta\varphi^l)\,\mathrm{d} x ,
\end{equation*}
since $f\in L^q$ and $\varphi_k\to\varphi$ in $L^p$, and since the limit
$(F,P)$ satisfies \eqref{eq:weak-equilibrium} as well. In the last term of \eqref{eq:A-split},
$\varphi_k^l\nabla\eta\to\varphi^l\nabla\eta$ strongly in $L^p$, while
$P_k^i\rightharpoonup P^i$ weakly in $L^q$. Hence the product integral
converges to $\int_\Omega\varphi^l P^i\cdot\nabla\eta\,\mathrm{d} x$. Recombining the
two limits gives
$\int_\Omega\eta\,(P_kF_k^T)_{il}\,\mathrm{d} x\to\int_\Omega\eta\,(PF^T)_{il}\,\mathrm{d} x$.
The statement for $\mathcal{A}=PF^T-(PF^T)^T$ follows by transposition.
\end{proof}

\begin{lemma}[Weak lower semicontinuity of the $L^1$ penalty]
\label{lem:penalty-lsc}
The functional
\begin{equation*}
    \mathcal{P}_1(F,P) := \int_\Omega |\mathcal{A}(F,P)|\,\mathrm{d} x
\end{equation*}
is weakly sequentially lower semicontinuous on $\mathcal{E}_0$. That is, if
$(F_k,P_k)\in\mathcal{E}_0$ and $(F_k,P_k)\rightharpoonup(F,P)$ in $\Z$, then
\begin{equation}\label{eq:penalty-lsc}
    \mathcal{P}_1(F,P)\le\liminf_{k\to\infty}\mathcal{P}_1(F_k,P_k).
\end{equation}
\end{lemma}

\begin{proof}
Let
$\mathcal{T}:=\{\Lambda\in C^\infty_c(\Omega;\mathbb{R}^{3\times3}_{\rm skw}):
|\Lambda|\le 1 \text{ in } \Omega\}$.
We first show that, for every $A\in L^1(\Omega;\mathbb{R}^{3\times3}_{\rm skw})$,
\begin{equation}\label{eq:L1-dual}
    \int_\Omega |A|\,\mathrm{d} x = \sup_{\Lambda\in\mathcal{T}}\int_\Omega \Lambda:A\,\mathrm{d} x .
\end{equation}
The inequality ``$\ge$'' follows from $\Lambda:A\le|\Lambda||A|\le|A|$. For the
converse, set $\Lambda_0:=A/|A|$ on $\{A\neq0\}$ and $\Lambda_0:=0$ elsewhere,
so that $\Lambda_0$ is measurable and skew-valued, with $|\Lambda_0|\le1$ and
$\Lambda_0:A=|A|$. Let $\Omega_n\Subset\Omega$ be an increasing exhaustion of
$\Omega$, and let $\Lambda_n:=(\chi_{\Omega_n}\Lambda_0)*\theta_{\varepsilon_n}$,
where $\theta_\varepsilon$ is a standard mollifier and
$\varepsilon_n<\operatorname{dist}(\Omega_n,\partial\Omega)$ is chosen so small
that $\|\Lambda_n-\chi_{\Omega_n}\Lambda_0\|_{L^1}<1/n$. Each $\Lambda_n$ is
smooth, compactly supported in $\Omega$ and skew-valued. It also satisfies
$|\Lambda_n|\le1$, since it is a local average of values in the closed unit
ball, which is convex. Thus $\Lambda_n\in\mathcal{T}$ and
$\Lambda_n\to\Lambda_0$ in $L^1$. Along a subsequence the convergence holds
a.e., and dominated convergence (with majorant $|A|$) gives
$\int_\Omega\Lambda_n:A\,\mathrm{d} x\to\int_\Omega|A|\,\mathrm{d} x$. This proves
\eqref{eq:L1-dual}.

Now fix $\Lambda\in\mathcal{T}$. By Lemma~\ref{lem:A-continuity}, applied
entrywise with the test functions $\Lambda_{il}$,
\begin{equation*}
    \int_\Omega \Lambda:\mathcal{A}(F,P)\,\mathrm{d} x
    = \lim_{k\to\infty}\int_\Omega \Lambda:\mathcal{A}(F_k,P_k)\,\mathrm{d} x
    \le \liminf_{k\to\infty}\mathcal{P}_1(F_k,P_k).
\end{equation*}
Taking the supremum over $\Lambda\in\mathcal{T}$ and using \eqref{eq:L1-dual}
with $A=\mathcal{A}(F,P)$ gives \eqref{eq:penalty-lsc}.
\end{proof}

The existence and convergence results below require the following hypotheses
on the deviation energy $\Psi_0$ of \eqref{eq:deviation-energy}, where
$\psi_{\mathcal{D}_{\rm loc}}$ may depend on $x$, as for the single-state data
sets of Section~\ref{sec:singleton}.

\begin{assumption}[Deviation functional]\label{ass:deviation}
\leavevmode
\begin{enumerate}
\item[(D1)] (Finiteness) There exists $(F,P)\in\mathcal{E}$ with
  $\Psi_0(F,P)<\infty$.
\item[(D2)] (Coercivity) There exist $c>0$ and $C\ge0$ such that
\begin{equation*}
    \Psi_0(F,P)\ge c\bigl(\|F\|^p_{L^p}+\|P\|^q_{L^q}\bigr)-C
    \qquad\text{for every } (F,P)\in\mathcal{E}_0 .
\end{equation*}
\item[(D3)] (Lower semicontinuity) If $(F_k,P_k)\in\mathcal{E}_0$ and
  $(F_k,P_k)\rightharpoonup(F,P)$ in $\Z$, then
  $\Psi_0(F,P)\le\liminf_{k}\Psi_0(F_k,P_k)$.
\end{enumerate}
\end{assumption}

\begin{remark}[On Assumption~\ref{ass:deviation}]\label{rem:deviation}
Under \eqref{eq:V-growth} and the $(p,q)$-coercivity of $\mathcal{D}_{\rm loc}$, (D2) is the
content of the fundamental estimate \eqref{eq:fundamental}, applied to a near-optimal
measurable selection of material states. When $\mathcal{D}_{\rm loc}$ is
bounded, (D2) follows directly from \eqref{eq:V-growth}. For a single-state data set
$\mathcal{D}_{\rm loc}(x)=\{(\tilde F(x),\tilde P(x))\}$ with
$(\tilde F,\tilde P)\in \Z$, as in Section~\ref{sec:singleton}, the deviation reduces to
$\psi=V(F-\tilde F)+V^*(P-\tilde P)$. This integrand is convex in $(F,P)$, so
(D3) holds, (D2) follows from \eqref{eq:V-growth}, and (D1) holds if $\E\ne\emptyset$ and $V,V^*$ have the corresponding upper growth bounds.
 For finite point clouds and other nonconvex data sets, (D3)
fails in general, as fine-scale oscillations may lower the deviation in the
limit (Remark~\ref{rem:positive-distance}). 
In that case a relaxed formulation may be needed; the original attainment claim is not established.%
\end{remark}

\begin{theorem}[Existence for the penalized problem]\label{thm:penalty-existence}
Let Assumption~\ref{ass:deviation} hold. Then, for every $\rho\ge0$, the
penalized functional $\mathcal{J}_\rho$ of \eqref{eq:L1-penalty} attains its minimum on $\Z$.
Every minimizer $(F_\rho,P_\rho)$ belongs to $\mathcal E_0$ and, for $\rho>0$, satisfies%
\begin{equation}\label{eq:residual-bound}
    \int_\Omega|\mathcal{A}(F_\rho,P_\rho)|\,\mathrm{d} x\le\frac{m}{\rho},
    \qquad m:=\inf_{\Z}\mathcal{J}<\infty .
\end{equation}
\end{theorem}

\begin{proof}
On $\mathcal{E}$ the penalty vanishes, and off $\mathcal{E}$ the functional
$\mathcal{J}$ of \eqref{eq:strong-functional} is infinite. Hence $\mathcal{J}_\rho\le\mathcal{J}$ on
$\Z$, and by (D1)
\begin{equation*}
    \inf_{\Z}\mathcal{J}_\rho\le m<\infty .
\end{equation*}
Let $(F_k,P_k)$ be a minimizing sequence for $\mathcal{J}_\rho$. Then
$(F_k,P_k)\in\mathcal{E}_0$, and $\Psi_0(F_k,P_k)\le\mathcal{J}_\rho(F_k,P_k)$
is bounded, because the penalty is nonnegative. By (D2), $(F_k,P_k)$ is
bounded in $\Z$. Since $1<p,q<\infty$, $\Z$ is reflexive, and a subsequence
converges weakly to some $(F_\rho,P_\rho)$. By Lemma~\ref{lem:weak-closed},
$(F_\rho,P_\rho)\in\mathcal{E}_0$. By (D3) and
Lemma~\ref{lem:penalty-lsc},
\begin{equation*}
    \mathcal{J}_\rho(F_\rho,P_\rho)
    \le \liminf_k\Psi_0(F_k,P_k)+\rho\liminf_k\mathcal{P}_1(F_k,P_k)
    \le \liminf_k\mathcal{J}_\rho(F_k,P_k)=\inf_{\Z}\mathcal{J}_\rho .
\end{equation*}
Hence $(F_\rho,P_\rho)$ is a minimizer. Finally,
$\rho\,\mathcal{P}_1(F_\rho,P_\rho)\le\mathcal{J}_\rho(F_\rho,P_\rho)\le m$,
which yields \eqref{eq:residual-bound} for $\rho>0$.
\end{proof}

No hypothesis on angular momentum is placed on the data: the material states
may violate $\mathcal{A}=0$, and the minimizer is the best compromise, in the
sense of $\mathcal{J}_\rho$, between proximity to the data and moment balance.
The bounded-multiplier representation of the penalty also yields an exactness
statement at the continuum level.

\begin{proposition}[Exact penalization]\label{prop:exact-penalty}
Let $((F^*,P^*),\Lambda^*)\in \Z\times\mathcal{M}$ be a saddle point of the
Lagrangian $\mathscr L$ of \eqref{eq:lagrangian}, that is,
$\mathscr L(F^*,P^*,\Lambda)\le\mathscr L(F^*,P^*,\Lambda^*)
\le\mathscr L(F,P,\Lambda^*)$ for all $(F,P)\in \Z$ and $\Lambda\in\mathcal{M}$,
with finite value. Then $(F^*,P^*)\in\mathcal{E}$ minimizes $\mathcal{J}$. If,
moreover, $\rho\ge\|\Lambda^*\|_{L^\infty}$, then $(F^*,P^*)$ also minimizes
$\mathcal{J}_\rho$. If $\rho>\|\Lambda^*\|_{L^\infty}$, every global minimizer of $\mathcal J_\rho$ is a global constrained minimizer, and conversely. At equality only inclusion of the constrained minimizers in the penalized minimizers is guaranteed.%
\end{proposition}

\begin{proof}
Taking $\Lambda=t\Lambda'$ in the left inequality and letting $t\to\pm\infty$
gives $\int_\Omega\Lambda':\mathcal{A}(F^*,P^*)\,\mathrm{d} x=0$ for every
$\Lambda'\in\mathcal{M}$. Hence $\mathcal{A}(F^*,P^*)=0$, and
$\mathscr L(F^*,P^*,\Lambda^*)=\mathcal{J}(F^*,P^*)$. For skew $A$,
$\sup\{\Lambda:A:\Lambda\in\mathbb{R}^{3\times3}_{\rm skw},\ |\Lambda|\le\rho\}
=\rho|A|$. Consequently, if $|\Lambda^*|\le\rho$ a.e., then for every
$(F,P)\in \Z$,
\begin{equation*}
    \mathcal{J}_\rho(F,P)\ge\mathscr L(F,P,\Lambda^*)
    \ge\mathscr L(F^*,P^*,\Lambda^*)=\mathcal{J}(F^*,P^*)
    =\mathcal{J}_\rho(F^*,P^*).
\end{equation*}
Since $\mathcal{J}\ge\mathcal{J}_\rho$, the same chain shows that $(F^*,P^*)$
minimizes $\mathcal J$. More precisely, for $(F,P)\in\E_0$,
\begin{equation}
    \mathcal J_\rho(F,P)\ge m+(\rho-\|\Lambda^*\|_{L^\infty})\mathcal P_1(F,P),
\end{equation}
where $m=\mathcal J(F^*,P^*)$. Strict inequality between the weight and the multiplier norm forces every global penalized minimizer to satisfy the constraint. Every constrained minimizer has penalized value $m$.%
\end{proof}

\begin{theorem}[Penalty limit]\label{thm:penalty-limit}
Let Assumption~\ref{ass:deviation} hold. Let $\rho_k\to\infty$ and
$\varepsilon_k\downarrow0$, and let $(F_k,P_k)$ be $\varepsilon_k$-minimizers
of $\mathcal{J}_{\rho_k}$, that is,
$\mathcal{J}_{\rho_k}(F_k,P_k)\le\inf_{\Z}\mathcal{J}_{\rho_k}+\varepsilon_k$.
Such sequences exist by Theorem~\ref{thm:penalty-existence}, even with
$\varepsilon_k=0$. Then:
\begin{enumerate}
\item[(i)] $(F_k,P_k)$ is bounded in $\Z$, and
  $\displaystyle\int_\Omega|\mathcal{A}(F_k,P_k)|\,\mathrm{d} x
  \le\frac{m+\varepsilon_k}{\rho_k}\to0$;
\item[(ii)] every weak cluster point $(F,P)$ belongs to $\mathcal{E}$ and
  minimizes $\mathcal{J}$; in particular, the constrained problem has
  minimizers;
\item[(iii)] $\displaystyle\lim_{k\to\infty}\inf_{\Z}\mathcal{J}_{\rho_k}
  =\min_{\Z}\mathcal{J}=m$.
\end{enumerate}
Moreover, $\mathcal{J}_{\rho_k}$ $\Gamma$-converges to $\mathcal{J}$ with respect
to sequential weak convergence in $\Z$.
\end{theorem}

\begin{proof}
As in the proof of Theorem~\ref{thm:penalty-existence},
$\mathcal{J}_{\rho_k}(F_k,P_k)\le m+\varepsilon_k$. Hence
$\Psi_0(F_k,P_k)\le m+\varepsilon_k$, which, by (D2), gives boundedness in $\Z$.
The residual bound in (i) follows from
$\rho_k\mathcal{P}_1(F_k,P_k)\le\mathcal{J}_{\rho_k}(F_k,P_k)$.

Let $(F_k,P_k)\rightharpoonup(F,P)$ along a subsequence, not relabeled. By
Lemma~\ref{lem:weak-closed}, $(F,P)\in\mathcal{E}_0$. By Lemma~\ref{lem:penalty-lsc} and (i),
$\mathcal{P}_1(F,P)\le\liminf_k\mathcal{P}_1(F_k,P_k)=0$. Hence
$\mathcal{A}(F,P)=0$ a.e., and $(F,P)\in\mathcal{E}$. By (D3),
\begin{equation*}
    \begin{aligned}
        \mathcal{J}(F,P)&=\Psi_0(F,P)\le\liminf_k\Psi_0(F_k,P_k)
        \le\liminf_k\mathcal{J}_{\rho_k}(F_k,P_k)\\
        &\le\liminf_k\inf_{\Z}\mathcal{J}_{\rho_k}
        \le\limsup_k\inf_{\Z}\mathcal{J}_{\rho_k}\le m .
    \end{aligned}
\end{equation*}
Since $(F,P)\in\mathcal{E}$, also $\mathcal{J}(F,P)\ge m$. All inequalities are
therefore equalities, which proves (ii) and (iii) along the subsequence.
Because $\rho\mapsto\inf_{\Z}\mathcal{J}_\rho$ is nondecreasing and bounded
by $m$, (iii) holds for the whole sequence.

For $\Gamma$-convergence, the liminf inequality follows from the same argument
applied to an arbitrary sequence $(F_k,P_k)\rightharpoonup(F,P)$ with
$\liminf_k\mathcal{J}_{\rho_k}(F_k,P_k)<\infty$. Restricting to a subsequence
that realizes the liminf, the values are bounded, so
$\mathcal{P}_1(F_k,P_k)\to0$. Lemma~\ref{lem:penalty-lsc} and (D3) then give
$\mathcal{J}(F,P)\le\liminf_k\mathcal{J}_{\rho_k}(F_k,P_k)$. For the limsup
inequality, the constant sequence suffices: if $(F,P)\in\mathcal{E}$, then
$\mathcal{J}_{\rho_k}(F,P)=\mathcal{J}(F,P)$; otherwise $\mathcal{J}(F,P)=\infty$
and there is nothing to prove.
\end{proof}

\begin{remark}[On the hypotheses of the penalty limit]\label{rem:penalty-hyp}
Theorem~\ref{thm:penalty-limit} requires no equi-integrability of the residuals. Under (D1)--(D3), constrained existence also follows directly from weak closedness. The penalty results do not require a multiplier, whereas finite-weight exactness of global minimizers in Proposition~\ref{prop:exact-penalty} requires a global saddle point. If (D3) fails, replacing $\Psi_0$ by its weakly lower-semicontinuous envelope on $\E_0$ defines a modified problem to which the same proofs apply when (D1)--(D3) hold. Its constrained functional need not be the relaxation of the original constrained functional, because recovery sequences for the deviation alone may violate angular momentum.%

\end{remark}

\begin{remark}[Higher-power penalties]
If stronger integrability gives $\A(F,P)\in L^r$ for some $r>1$, one may replace the last term of \eqref{eq:L1-penalty} by $\rho\lVert\A(F,P)\rVert_{L^r}^r$. A quadratic penalty is justified, for example, when the chosen approximation space supplies $PF^T\in L^2$ uniformly; it is not automatic from conjugate $L^p$--$L^q$ control.
\end{remark}

\subsection{Approximation of material data}

Let $\D_{{\rm loc},k}$ be experimental or sampled approximations of $\D_{\rm loc}$ and let $\psi_k$ be defined as in \eqref{eq:local-deviation}. A useful finite-dimensional consistency condition is local uniform convergence on bounded sets,
\begin{equation}\label{eq:local-data-convergence}
    \sup_{|F|+|P|\le R}|\psi_k(F,P)-\psi(F,P)|\to0
    \qquad\text{for every }R<\infty,
\end{equation}
together with uniform $(p,q)$-coercivity. In the full infinite-dimensional theory, \eqref{eq:local-data-convergence} is replaced by a div--curl-compatible Mosco or $\Gamma$-convergence statement. The limiting data must remain material-frame indifferent; a practical way to ensure this is to augment every observation by its orbit
\begin{equation}
    \{(QF,QP):Q\in\SO(3)\}.
\end{equation}
If angular momentum is assigned to the material side, observations should additionally be projected or filtered so that \eqref{eq:data-moment} holds.

\begin{theorem}[Stability under material-data approximation]
 Assume nonempty closed $\D_{{\rm loc},k}$ with uniform $(p,q)$-coercivity and a common deviation function satisfying \eqref{eq:V-growth}. Suppose the functionals $I_\E+\Psi_k$, where $\Psi_k$ is the integral of $\psi_k$, sequentially $\Gamma$-converge in the weak topology of $\Z$ to $I_\E+\Psi_0$ and that the latter has finite infimum. Then the sequence is equicoercive, the infima converge, every weak cluster point of vanishing-error quasi-minimizers is a limiting minimizer, and at least one such cluster point exists. On $\E$ weak convergence implies div--curl convergence, so this hypothesis is a constrained div--curl consistency condition.
\end{theorem}

\begin{proof}
 Uniform coercivity and Proposition~\ref{prop:fundamental}, applied to near-optimal material selections, bound all finite sublevels in $\Z$. A recovery sequence for any state of finite limiting energy bounds the infima from above for all sufficiently large $k$. Recovery at each such state gives the limsup bound by the limiting infimum. Weak compactness gives a cluster point of any sequence of quasi-minimizers along a subsequence realizing the liminf of the infima; the liminf inequality bounds its energy above by that liminf. Together these bounds give convergence of infima and attainment, and the same liminf inequality shows that every weak cluster point is minimizing.
\end{proof}

\begin{example}[Three-dimensional objective material example]\label{ex:W6}
\rm
For an explicitly verified objective constitutive class, we use the three-dimensional example of \cite[Example 4.16]{ContiMullerOrtiz2020}:
\begin{equation}\label{eq:example-energy}
    W_6(F)=\frac12|F|^2+\frac a4|F|^4+\frac e6|F|^6
    +\frac{\beta}{2}\left(\det F-1-\frac{1+3a+9e}{\beta}\right)^2,
\end{equation}
with $a,e>0$ and $0<\beta<c_*e$, where $c_*$ is the minimum of $3$ and the positive constant in CMO Proposition 4.14. The energy is objective and polyconvex; CMO Lemma 3.6(ii), Proposition 4.14 and Example 4.16 establish $(6,6/5)$-coercivity, local div--curl closedness and global minimizers precisely in $\SO(3)$. The stress is $DW_6(F)$, and moment balance follows from objectivity. These properties give conditional zero-distance attainment, not zero infimum for arbitrary loading. \hfill$\square$
\end{example}

\section{Numerics}
\label{sec:numerics}

This section addresses the spatial discretization of the data-driven problem. Section~\ref{sec:spatial} gives conditions under which fully discrete penalized problems converge, and Section~\ref{sec:singleton} specializes the formulation to single-state data sets, which are used in the computations of Section~\ref{sec:example}.

\subsection{Spatial discretization}
\label{sec:spatial}

Let $\{\mathcal T_h\}$ be a shape-regular family of tetrahedral meshes. 
Let $Y_h\subset W^{1,p}(\Omega;\R^3)$ be a conforming affine deformation space with a consistent discrete Dirichlet lifting,
 and let $S_h\subset L^q(\Omega;\R^{3\times3})$ be a stress space. Define
\begin{equation}
    F_h=\nabla\varphi_h,\qquad \varphi_h\in Y_h,
\end{equation}
and impose discrete equilibrium by
\begin{equation}\label{eq:discrete-equilibrium}
    \int_\Omega P_h:\nabla v_h\,\mathrm{d} x
    =\int_\Omega f\cdot v_h\,\mathrm{d} x+\langle h_N,v_h\rangle_{\Gamma_N}
    \qquad\text{for every }v_h\in Y_{h,0}.
\end{equation}
The resulting affine set is denoted $\E_{0,h}$. A conforming strong discretization sets
\begin{equation}
    \E_h:=\{(F_h,P_h)\in\E_{0,h}:\A(F_h,P_h)=0\text{ a.e.}\}.
\end{equation}
Because this nonlinear elementwise condition may be restrictive, the penalized alternative is
\begin{equation}\label{eq:fully-discrete}
    \J_{h,k,\rho}(F_h,P_h)
    :=\ \I_{\E_{0,h}}(F_h,P_h)
    +\int_\Omega\psi_k(F_h,P_h)\,\mathrm{d} x
    +\rho\int_\Omega|\A(F_h,P_h)|\,\mathrm{d} x.
\end{equation}

Let $(h_j,k_j,\rho_j)$ be a diagonal sequence of mesh sizes, data-sampling indices and penalty weights, with $h_j\downarrow0$, $k_j\to\infty$ and $\rho_j\to\infty$. We write
\begin{equation*}
    \J_j:=\J_{h_j,k_j,\rho_j},\qquad
    \Psi^{(k)}(F,P):=\int_\Omega\psi_k(F,P)\,\mathrm{d} x ,
\end{equation*}
and recall that $\Psi_0$ denotes the limiting deviation energy \eqref{eq:deviation-energy}. In the single-state case of Section~\ref{sec:singleton}, no data approximation is involved, and $\psi_k=\psi_{\D_{\rm loc}}$ for every $k$.

\begin{assumption}[Discrete consistency and stability]\label{ass:discrete}
\leavevmode
\begin{enumerate}
\item[(A1)] (Discrete weak closedness and continuity of the residual) If $(F_j,P_j)\in\E_{0,h_j}$ and $(F_j,P_j)\rightharpoonup(F,P)$ weakly in $\Z$, then $(F,P)\in\E_0$ and
\begin{equation*}
    \A(F_j,P_j)\to\A(F,P)\qquad\text{in }\mathcal D'(\Omega;\R^{3\times3}).
\end{equation*}
\item[(A2)] (Uniform coercivity) There exist $c>0$ and $C\ge0$, independent of $h$ and $k$, such that
\begin{equation*}
    \Psi^{(k)}(F,P)\ge c\bigl(\|F\|^p_{L^p}+\|P\|^q_{L^q}\bigr)-C
    \qquad\text{for every }(F,P)\in\E_{0,h}\text{ and all }h,k .
\end{equation*}
\item[(A3)] (Consistency of the deviation energies) If $(F_j,P_j)\in\E_{0,h_j}$ and $(F_j,P_j)\rightharpoonup(F,P)$ weakly in $\Z$, then
\begin{equation*}
    \Psi_0(F,P)\le\liminf_{j\to\infty}\Psi^{(k_j)}(F_j,P_j).
\end{equation*}
\item[(A4)] (Admissible diagonal) For every $(F,P)\in\E$ with $\Psi_0(F,P)<\infty$, there exist $(\widehat F_j,\widehat P_j)\in\E_{0,h_j}$ such that $(\widehat F_j,\widehat P_j)\to(F,P)$ strongly in $\Z$,
\begin{equation}\label{eq:penalty-leakage}
    \limsup_{j\to\infty}\Psi^{(k_j)}(\widehat F_j,\widehat P_j)\le\Psi_0(F,P)
    \qquad\text{and}\qquad
    \rho_j\int_\Omega|\A(\widehat F_j,\widehat P_j)|\,\mathrm{d} x\to0 .
\end{equation}
\end{enumerate}
\end{assumption}

Hypothesis (A1) is the discrete counterpart of Lemma~\ref{lem:weak-closed} and Lemma~\ref{lem:A-continuity}; for the natural finite-element pairing it is verified in Proposition~\ref{prop:discrete-cgdg} below. Hypotheses (A2) and (A3) concern the material data. When the data are not approximated, (A2) is the coercivity (D2) on the discrete admissible sets, which Proposition~\ref{prop:discrete-cgdg}(iii) provides, and (A3) holds whenever $\Psi_0$ is weakly lower semicontinuous on $\Z$, as for the convex deviation of single-state data. For approximated or nonconvex data, (A3) is a genuine consistency condition on the data sets. Hypothesis (A4) couples the three approximation parameters. Its last condition is the only restriction introduced by the penalty: strong recovery gives $\int_\Omega|\A(\widehat F_j,\widehat P_j)|\,\mathrm{d} x\to0$, but the product with $\rho_j$ must also vanish.

\begin{theorem}[Fully discrete diagonal convergence]\label{thm:diagonal}
Let Assumption~\ref{ass:discrete} hold. Then the following statements hold.
\begin{enumerate}
\item[(i)] $\J_j$ $\Gamma$-converges to $\J$ with respect to sequential weak convergence in $\Z$.
\item[(ii)] The family $(\J_j)$ is equicoercive: for every $M<\infty$, the set $\bigcup_j\{z\in\Z:\J_j(z)\le M\}$ is bounded in $\Z$, hence weakly sequentially relatively compact, since $\Z$ is reflexive.
\item[(iii)] Assume, in addition, (D1), that is, $m:=\inf_\Z\J<\infty$. Let $\varepsilon_j\downarrow0$ and let $z_j\in\Z$ satisfy $\J_j(z_j)\le\inf_\Z\J_j+\varepsilon_j$. Then $(z_j)$ is bounded in $\Z$, every weak cluster point of $(z_j)$ belongs to $\E$ and minimizes $\J$, and
\begin{equation*}
    \lim_{j\to\infty}\inf_\Z\J_j=\min_\Z\J=m .
\end{equation*}
In particular, the constrained problem has minimizers.
\end{enumerate}
\end{theorem}

\begin{proof}
(i) \emph{Liminf inequality.} Let $z_j=(F_j,P_j)\rightharpoonup z=(F,P)$ weakly in $\Z$. If $\liminf_j\J_j(z_j)=\infty$, there is nothing to prove. Otherwise, we pass to a subsequence, not relabeled, along which $\J_j(z_j)$ converges to the liminf and is bounded by some $M$. Then $z_j\in\E_{0,h_j}$, and, since $\psi_{k_j}\ge0$,
\begin{equation*}
    \int_\Omega|\A(F_j,P_j)|\,\mathrm{d} x\le\frac{M}{\rho_j}\to0 .
\end{equation*}
Hence $\A(F_j,P_j)\to0$ strongly in $L^1$, and in particular in $\mathcal D'$. By (A1), $z\in\E_0$ and $\A(F_j,P_j)\to\A(F,P)$ in $\mathcal D'$. By uniqueness of distributional limits, $\A(F,P)=0$ a.e., so that $z\in\E$. By (A3) and nonnegativity of the penalty,
\begin{equation*}
    \J(z)=\Psi_0(z)\le\liminf_{j\to\infty}\Psi^{(k_j)}(z_j)\le\lim_{j\to\infty}\J_j(z_j).
\end{equation*}

\emph{Limsup inequality.} Let $z\in\Z$. If $\J(z)=\infty$, there is nothing to prove. Otherwise, $z\in\E$ and $\Psi_0(z)<\infty$. Let $\widehat z_j$ be the sequence given by (A4). It converges strongly, hence weakly, to $z$, and
\begin{equation*}
    \limsup_{j\to\infty}\J_j(\widehat z_j)
    \le\limsup_{j\to\infty}\Psi^{(k_j)}(\widehat z_j)
    +\lim_{j\to\infty}\rho_j\int_\Omega|\A(\widehat z_j)|\,\mathrm{d} x
    \le\Psi_0(z)=\J(z).
\end{equation*}

(ii) If $\J_j(z)\le M$, then $z\in\E_{0,h_j}$ and $\Psi^{(k_j)}(z)\le M$, since the penalty is nonnegative. By (A2), $c(\|F\|^p_{L^p}+\|P\|^q_{L^q})\le M+C$, a bound independent of $j$.

(iii) Let $\delta>0$ and choose $z^\delta\in\E$ with $\J(z^\delta)\le m+\delta$. With the recovery sequence $\widehat z_j^\delta$ of (A4),
\begin{equation*}
    \limsup_{j\to\infty}\inf_\Z\J_j\le\limsup_{j\to\infty}\J_j(\widehat z^\delta_j)\le m+\delta .
\end{equation*}
Since $\delta$ is arbitrary, $\limsup_j\inf_\Z\J_j\le m$. Consequently, $\J_j(z_j)\le m+1$ for all sufficiently large $j$, and $(z_j)$ is bounded by (ii). Let $z$ be a weak cluster point, attained along a subsequence $(z_{j'})$. By the liminf inequality,
\begin{equation*}
    \J(z)\le\liminf_{j'}\J_{j'}(z_{j'})
    \le\liminf_{j'}\inf_\Z\J_{j'}
    \le\limsup_{j}\inf_\Z\J_{j}\le m .
\end{equation*}
In particular $\J(z)<\infty$, so $z\in\E$ and $\J(z)\ge m$. Hence $\J(z)=m$, $z$ minimizes $\J$, and $\inf_\Z\J_{j'}\to m$. Applying this argument to an arbitrary subsequence of $(z_j)$ shows that the whole sequence of infima converges to $m$.
\end{proof}

We now verify (A1), and the recovery part of (A4), for the natural finite-element pairing used in Section~\ref{sec:singleton}. Let $\{\mathcal T_h\}$ be a shape-regular family of tetrahedral meshes of $\Omega$, such that $\overline{\Gamma}_D$ is a union of boundary faces of every mesh. Fix a polynomial degree $r\ge0$, and let
\begin{equation*}
    V_h:=\mathrm{CG}_{r+1}(\mathcal T_h;\R^3),\qquad
    Y_{h,0}:=V_h\cap W^{1,p}_D(\Omega;\R^3),\qquad
    S_h:=\mathrm{DG}_r(\mathcal T_h;\R^{3\times3}).
\end{equation*}
Let $G\in W^{1,p}(\Omega;\R^3)$ be a lifting of $g_D$, and let $\mathcal I_h$ denote the Scott--Zhang interpolant onto $V_h$, which preserves homogeneous boundary values on $\Gamma_D$~\cite{ScottZhang1990}. The discrete deformations are $Y_h:=\mathcal I_hG+Y_{h,0}$. We set
\begin{equation*}
    \E_{0,h}:=\bigl\{(F_h,P_h):\ F_h=\nabla\varphi_h\text{ for some }\varphi_h\in Y_h,\
    P_h\in S_h,\ \text{and \eqref{eq:discrete-equilibrium} holds for all }v_h\in Y_{h,0}\bigr\}.
\end{equation*}
Note that $F_h\in S_h$, since $\nabla V_h\subset S_h$.

\begin{proposition}[Natural $\mathrm{CG}/\mathrm{DG}$ pairing]\label{prop:discrete-cgdg}
In the setting just described, the following statements hold.
\begin{enumerate}
\item[(i)] Hypothesis (A1) holds for every sequence $h_j\to0$.
\item[(ii)] For every $(F,P)\in\E_0$, there exist $(\widehat F_h,\widehat P_h)\in\E_{0,h}$ with $(\widehat F_h,\widehat P_h)\to(F,P)$ strongly in $\Z$ as $h\to0$. If $(F,P)\in\E$, then
\begin{equation}\label{eq:cgdg-leakage}
    \int_\Omega|\A(\widehat F_h,\widehat P_h)|\,\mathrm{d} x
    \le2\bigl(\|\widehat P_h\|_{L^q}\|\widehat F_h-F\|_{L^p}
    +\|F\|_{L^p}\|\widehat P_h-P\|_{L^q}\bigr)\to0 .
\end{equation}
\item[(iii)] The power bound \eqref{eq:power-bound} holds on $\E_{0,h}$ with a constant independent of $h$. Consequently, under the hypotheses of Proposition~\ref{prop:fundamental}, the fundamental estimate \eqref{eq:fundamental} holds on $\E_{0,h}$ with a constant independent of $h$.
\end{enumerate}
\end{proposition}

\begin{proof}
We use three standard properties of the interpolation operators on shape-regular meshes.
\begin{itemize}
\item[(a)] For every $v\in W^{1,p}(\Omega;\R^3)$, $\mathcal I_hv\to v$ in $W^{1,p}$, and $\mathcal I_hv\in Y_{h,0}$ if $v\in W^{1,p}_D(\Omega;\R^3)$~\cite{ScottZhang1990}.
\item[(b)] 
The elementwise polynomial moment projection $\Pi_h$ onto $S_h$, defined by $\int_K(\Pi_hP-P):Q_h=0$ for all tensor polynomials $Q_h$ of degree at most $r$, extends the $L^2$ projection to $L^q$ even when $q<2$. Scaling to a reference element gives uniform $L^q$ boundedness by finite-dimensional norm equivalence and H\"older's inequality; density then yields $\Pi_hP\to P$ in $L^q$.%
\item[(c)] (Superapproximation~\cite{NitscheSchatz1974}) Let $\mathcal L_h$ be the nodal Lagrange interpolant onto $\mathrm{CG}_{r+1}(\mathcal T_h)$, and let $\eta\in C^\infty_c(\Omega)$. There is $C_\eta$, independent of $h$, such that
\begin{equation}\label{eq:superapprox}
    \|\eta w_h-\mathcal L_h(\eta w_h)\|_{W^{1,p}}\le C_\eta\,h\,\|w_h\|_{W^{1,p}}
    \qquad\text{for every }w_h\in\mathrm{CG}_{r+1}(\mathcal T_h),\ h\le1 .
\end{equation}
Indeed, on each element $K$, $D^{r+2}w_h=0$, so that $|\eta w_h|_{W^{r+2,p}(K)}\le C_\eta\|w_h\|_{W^{r+1,p}(K)}$. The local interpolation estimate followed by elementwise inverse estimates then gives $|\eta w_h-\mathcal L_h(\eta w_h)|_{W^{1,p}(K)}\le C_\eta h^{r+1}\|w_h\|_{W^{r+1,p}(K)}\le C_\eta h\|w_h\|_{W^{1,p}(K)}$. The $L^p$ part is bounded in the same way. Moreover, $\mathcal L_h(\eta w_h)$ vanishes on $\partial\Omega$, because $\eta$ vanishes near $\partial\Omega$.
\end{itemize}

(i) Let $(F_j,P_j)\in\E_{0,h_j}$ converge weakly to $(F,P)$ in $\Z$, with deformations $\varphi_j\in Y_{h_j}$. Since $\varphi_j-\mathcal I_{h_j}G\in W^{1,p}_D$, and $(\mathcal I_{h_j}G)$ is bounded in $W^{1,p}$ by (a), Poincar\'e's inequality shows that $(\varphi_j)$ is bounded in $W^{1,p}$. Along a subsequence, $\varphi_j\rightharpoonup\varphi$ in $W^{1,p}$ and $\varphi_j\to\varphi$ in $L^p$. The limit satisfies $F=\nabla\varphi$ and $\varphi-G\in W^{1,p}_D$, because $\mathcal I_{h_j}G\to G$ strongly and $W^{1,p}_D$ is weakly closed. Since $\varphi$ is determined by $F$ and its trace on $\Gamma_D$, the whole sequence converges. Let $v\in W^{1,p}_D(\Omega;\R^3)$. Testing \eqref{eq:discrete-equilibrium} with $\mathcal I_{h_j}v\in Y_{h_j,0}$, and using $\mathcal I_{h_j}v\to v$ strongly in $W^{1,p}$ and $P_j\rightharpoonup P$ weakly in $L^q$, we obtain \eqref{eq:weak-equilibrium} in the limit. Hence $(F,P)\in\E_0$.

For the residual, fix $\eta\in C^\infty_c(\Omega)$ and indices $i,l$, and write $P^i$ for the $i$-th row of $P$ and $\varphi^l$ for the $l$-th component of $\varphi$. As in the proof of Lemma~\ref{lem:A-continuity},
\begin{equation*}
    \int_\Omega\eta\,P_j^i\cdot\nabla\varphi_j^l\,\mathrm{d} x
    =\int_\Omega P_j^i\cdot\nabla(\eta\varphi_j^l)\,\mathrm{d} x
    -\int_\Omega\varphi_j^l\,P_j^i\cdot\nabla\eta\,\mathrm{d} x .
\end{equation*}
The last term converges to $\int_\Omega\varphi^l\,P^i\cdot\nabla\eta\,\mathrm{d} x$, by the strong convergence of $\varphi_j$ in $L^p$ and the weak convergence of $P_j$ in $L^q$. For the first term, let $v_j:=\mathcal L_{h_j}(\eta\varphi_j^l)\,e_i\in Y_{h_j,0}$. It vanishes on $\partial\Omega$, so testing \eqref{eq:discrete-equilibrium} with $v_j$ produces no traction term, and
\begin{equation*}
    \int_\Omega P_j^i\cdot\nabla(\eta\varphi_j^l)\,\mathrm{d} x
    =\int_\Omega f\cdot v_j\,\mathrm{d} x
    +\int_\Omega P_j:\nabla\bigl(\eta\varphi_j^le_i-v_j\bigr)\,\mathrm{d} x .
\end{equation*}
By \eqref{eq:superapprox}, the last integral is bounded by $C_\eta h_j\|P_j\|_{L^q}\|\varphi_j\|_{W^{1,p}}\to0$. Moreover, $v_j-\eta\varphi_j^le_i\to0$ in $W^{1,p}$ and $\eta\varphi_j^l\to\eta\varphi^l$ in $L^p$, so that $\int_\Omega f\cdot v_j\,\mathrm{d} x\to\int_\Omega f_i\,\eta\varphi^l\,\mathrm{d} x$. Since $\eta\varphi^le_i\in W^{1,p}_0(\Omega;\R^3)$ and $(F,P)\in\E_0$, this limit equals $\int_\Omega P^i\cdot\nabla(\eta\varphi^l)\,\mathrm{d} x$. Collecting terms gives $\int_\Omega\eta\,(P_jF_j^T)_{il}\,\mathrm{d} x\to\int_\Omega\eta\,(PF^T)_{il}\,\mathrm{d} x$, and the statement for $\A$ follows by transposition.

(ii) Let $(F,P)\in\E_0$ with deformation $\varphi$, and set $\widehat\varphi_h:=\mathcal I_h\varphi$, $\widehat F_h:=\nabla\widehat\varphi_h$ and $\widehat P_h:=\Pi_hP$. Since $\varphi-G\in W^{1,p}_D$, property (a) gives $\widehat\varphi_h-\mathcal I_hG=\mathcal I_h(\varphi-G)\in Y_{h,0}$, so that $\widehat\varphi_h\in Y_h$. For every $v_h\in Y_{h,0}$, $\nabla v_h\in S_h$, and therefore
\begin{equation*}
    \int_\Omega\widehat P_h:\nabla v_h\,\mathrm{d} x=\int_\Omega P:\nabla v_h\,\mathrm{d} x
    =\int_\Omega f\cdot v_h\,\mathrm{d} x+\langle h_N,v_h\rangle_{\Gamma_N},
\end{equation*}
by \eqref{eq:weak-equilibrium}. Thus $(\widehat F_h,\widehat P_h)\in\E_{0,h}$, and it converges strongly by (a) and (b). If $\A(F,P)=0$, then pointwise
\begin{equation*}
    \widehat P_h\widehat F_h^T-PF^T=\widehat P_h(\widehat F_h-F)^T+(\widehat P_h-P)F^T,
\end{equation*}
so that $|\A(\widehat F_h,\widehat P_h)|\le2\bigl(|\widehat P_h||\widehat F_h-F|+|\widehat P_h-P||F|\bigr)$, and H\"older's inequality gives \eqref{eq:cgdg-leakage}.

(iii) Let $(F_h,P_h)\in\E_{0,h}$ with deformation $\varphi_h\in Y_h$, and set $G_h:=\mathcal I_hG$. Testing \eqref{eq:discrete-equilibrium} with $v_h=\varphi_h-G_h\in Y_{h,0}$ gives the discrete counterpart of \eqref{eq:power-weak}, with $G$ replaced by $G_h$. Since $\|G_h\|_{W^{1,p}}$ is bounded uniformly in $h$ by (a), the estimates following \eqref{eq:power-weak} apply verbatim and give \eqref{eq:power-bound} with a constant independent of $h$. The proof of Proposition~\ref{prop:fundamental} uses only \eqref{eq:V-growth}, the coercivity of the data and \eqref{eq:power-bound}, so it carries over unchanged.
\end{proof}

\begin{remark}[Admissibility of the diagonal]\label{rem:admissible-diagonal}
By Proposition~\ref{prop:discrete-cgdg}(ii), every constrained state admits a recovery sequence whose angular-momentum leakage vanishes as $h\to0$. For a fixed state $z\in\E$ and a fixed sequence $\rho_j\to\infty$, sufficiently fast mesh refinement therefore makes $\rho_j\int_\Omega|\A(\widehat F_j,\widehat P_j)|\,\mathrm{d} x$ tend to zero. Hypothesis (A4), however, requires a single diagonal that works for every $z\in\E$. Without a uniform rate of the leakage on $\E$, which is not available without additional regularity, the admissibility of a given diagonal must be assumed. If a class of states admits the rate of Remark~\ref{rem:diagonal}, the choice $\rho_hh^{\zeta}\to0$ is admissible for that class.
\end{remark}

\begin{remark}[Choice of the diagonal]\label{rem:diagonal}
The penalty parameter must grow slowly enough that the consistency defect in angular momentum is not magnified. If a recovery construction gives
\begin{equation}
    \int_\Omega|\A(\widehat F_h,\widehat P_h)|\,\mathrm{d} x\le C h^{\zeta},
\end{equation}
then it suffices to choose $\rho_h\to\infty$ with $\rho_hh^{\zeta}\to0$. By \eqref{eq:cgdg-leakage}, $\zeta$ is the rate at which the recovery sequence of Proposition~\ref{prop:discrete-cgdg}(ii) approximates $(F,P)$ in $\Z$; Proposition~\ref{obs:eA-rate} gives $\zeta=1$ for first-order approximations in the quadratic setting. Simultaneously, the material sampling scale must be chosen so that the consistency conditions (A3) and (A4) hold. This is the finite-elasticity counterpart of balancing spatial, data, and constraint-penalty errors.
\end{remark}

\subsection{A particular case: single-state data set}
\label{sec:singleton}
\label{sec:formulation}

Let $p=q=2$, so that $\Z=L^2(\Omega;\R^{3\times3})\times L^2(\Omega;\R^{3\times3})$, let $(\tilde F,\tilde P)\in\Z$, and suppose that the local data set consists of a single state at each point, $\D_{\rm loc}(x)=\{(\tilde F(x),\tilde P(x))\}$. With $V(A)=\tfrac{\alphamat}{2}|A|^2$, for a reference modulus $\alphamat>0$ discussed below, the deviation energy is
\begin{equation}\label{eq:singleton-deviation}
    \Psi_0(F,P)=\frac{\alphamat}{2}\|F-\tilde F\|^2_{L^2}+\frac{1}{2\alphamat}\|P-\tilde P\|^2_{L^2},
\end{equation}
a coercive, strictly convex and weakly lower semicontinuous quadratic functional on $\Z$, finite everywhere. Since $\E_0$ is a closed affine set, the unconstrained problem of minimizing $\Psi_0$ over $\E_0$ has a unique minimizer whenever $\E_0\neq\emptyset$: the projection of $(\tilde F,\tilde P)$ onto $\E_0$ in the $\alphamat$-weighted norm of $\Z$. The constrained problem is not convex, because $\C$ is not. Nevertheless, Assumption~\ref{ass:deviation} holds as soon as $\E\neq\emptyset$ (Remark~\ref{rem:deviation}), so that the penalized problems have minimizers for every weight (Theorem~\ref{thm:penalty-existence}), and their cluster points as the weight tends to infinity minimize the constrained problem (Theorem~\ref{thm:penalty-limit}), which therefore has minimizers. Neither uniqueness of constrained minimizers nor convergence of a numerical solver to a global minimizer follows from these statements. No material-data approximation is involved in this case; spatial discretization and constraint enforcement remain separate issues.

A nonzero singleton is not invariant under the left rotation action \eqref{eq:data-objectivity}. Rotating the target together with the mechanical problem gives covariance, not material-set invariance. Orbit augmentation $\{(Q\tilde F(x),Q\tilde P(x)):Q\in\SO(3)\}$ would restore material-set objectivity but its deviation is generally nonconvex and need not satisfy (D3). The singleton formulation is a spatially prescribed field-reconstruction problem, not a general objective constitutive model. From here on we restore physical units:
 ${F}$ is dimensionless, while ${P}$ carries units of stress. Let $\alphamat>0$ be a reference modulus; in the example of Section~\ref{sec:example} it is the modulus that scales the material law \eqref{eq:law}. The deviation functional weights its two terms by $\alphamat$ and $\alphamat^{-1}$, so that \emph{both} terms of $\psi$ have consistent (energy-density) units:
\begin{equation}
    \label{eq:psi}
    \psi({F},{P};\tilde{{F}},\tilde{{P}}):=\frac \alphamat2|{F}-\tilde{{F}}|^2+\frac1{2\alphamat}|{P}-\tilde{{P}}|^2.
\end{equation}
This is the local distance $\psi_{{\D_{\rm loc}}}$ of \eqref{eq:local-deviation} (Section~\ref{sec:theory}) with $V({A})=\tfrac{\alphamat}{2}|{A}|^2$, whose convex conjugate is $V^*({B})=\tfrac{1}{2\alphamat}|{B}|^2$, and with a data set consisting of a single state at each point, ${\D_{\rm loc}}({x}) = \{(\tilde{{F}}({x}), \tilde{{P}}({x}))\}$.

The single-state data-driven problem is posed in primal (saddle-point) form, ready for finite-element discretization. Compatibility and equilibrium, i.e., the affine set ${\E}_0$, are enforced in all cases through the functional
\begin{equation}
    \label{eq:cK0}
    \cK_0({\varphi},
    {F},{P},
    {\lambda},
    {\mu})=
    \int_{\Omega}\psi({F},
    {P};
    \tilde{{F}},
    \tilde{{P}})
    {\,\mathrm{d}x}
    +
    \langle{\lambda},
    {\Div}{P}+{f}\rangle+\int_{\Omega}{\mu}:({F}-\nabla{\varphi}){\,\mathrm{d}x},
\end{equation}
with ${\lambda}$ (vector-valued, dual to equilibrium) and ${\mu}$ (tensor-valued, dual to compatibility) the Lagrange multipliers enforcing the affine constraints defining ${\E}_0$, ${f}$ the body force of \eqref{eq:equilibrium}, and $(\tilde{{F}},\tilde{{P}})$ the data. The equilibrium pairing is understood in the weak sense, integrated by parts against ${\lambda}$, which is exactly where the Neumann traction ${h}_N$ of \eqref{eq:neumann} enters---as a natural boundary condition on $\Gamma_N$, not an independently imposed constraint:
\begin{equation}
    \label{eq:equilibrium-weak}
    \langle{\lambda},{\Div}{P}+{f}\rangle:=
    -\int_{\Omega} {P}:\nabla{\lambda}\,{\,\mathrm{d}x}+\int_{\Omega} {f}\cdot{\lambda}\,{\,\mathrm{d}x}
    +\int_{\Gamma_N}{h}_N\cdot{\lambda}\,\mathrm ds,
\end{equation}
with ${\lambda}={0}$ on $\Gamma_D$ (matching the Dirichlet condition \eqref{eq:dirichlet}), so that no boundary term survives there and ${h}_N$ appears exclusively through the $\Gamma_N$ integral above; this is also exactly how the finite-element implementation of Section~\ref{sec:numerical} assembles the term. The functional $\cK_0$ does not enforce angular momentum. Following Section~\ref{sec:theory}, we add it in two ways, by a penalty and by a Lagrange multiplier.

\subsubsection{Penalized formulation.} 

Following Section~\ref{sec:theory},
we enforce ${\A}({F},{P})={0}$ through the $L^1$ penalty of \eqref{eq:L1-penalty},
\begin{equation}
    \label{eq:penalties}
    \mathcal P_1({F},{P}):=\int_{\Omega}|{\A}({F},{P})|{\,\mathrm{d}x},
\end{equation}
with $|\cdot|$ the Frobenius norm. The penalized problem is: find $({\varphi},{F},{P},{\lambda},{\mu})$ such that
\begin{equation}
    \label{eq:saddle}
    \arg\inf_{({\varphi},{F},{P})}\ \sup_{({\lambda},{\mu})}\ \cK({\varphi},{F},{P},{\lambda},{\mu}),
\end{equation}
where, for a penalty weight $\hat\rho\ge0$,
\begin{equation}
    \label{eq:cK}
    \cK({\varphi},{F},{P},{\lambda},{\mu})=\cK_0({\varphi},{F},{P},{\lambda},{\mu})
    +\hat\rho\int_{\Omega}|{\A}({F},{P})|{\,\mathrm{d}x}.
\end{equation}
For $\hat\rho=0$, $\cK=\cK_0$ is the unconstrained fit. Since $\psi$ has the units of $\alphamat$ (both terms) and ${\A}$ is stress-valued, the weight $\hat\rho$ is dimensionless. The penalty is not differentiable where ${\A}={0}$; it is handled without regularization through its dual representation: since $\sup_{|{\Lambda}|\le\hat\rho}{\Lambda}:{\A}=\hat\rho|{\A}|$ pointwise, the penalty term equals $\sup\int_{\Omega}{\Lambda}:{\A}({F},{P}){\,\mathrm{d}x}$ over the \emph{bounded} multipliers ${\Lambda}\in L^\infty(\Omega;\R^{3\times3}_{\rm skw})$ with $|{\Lambda}|\le\hat\rho$ a.e.\ in ${\Omega}$. As ${\Lambda}$ is skew, ${\Lambda}:{\A}({F},{P})=2\,{\Lambda} {F}:{P}$, so its directional derivatives are $2\,{\Lambda} {F}:\delta {P}$ and $-2\,{\Lambda} {P}:\delta {F}$, and the saddle problem is completed by its stationarity (Euler--Lagrange) system, obtained by varying each of the five unknowns in turn, together with the optimality condition for the bounded multiplier:
\begin{subequations}
\label{eq:penalty-optimality}
\begin{align}
&\delta {P}:\qquad \tfrac1{\alphamat}\,({P}-\tilde{{P}})+2{\Lambda} {F}-\nabla{\lambda}={0}
&&\text{in }{\Omega}, \label{eq:pen-P}\\
&\delta {F}:\qquad \alphamat\,({F}-\tilde{{F}})-2{\Lambda} {P}+{\mu}={0}
&&\text{in }{\Omega}, \label{eq:pen-F}\\
&\delta{\varphi}:\qquad \int_{\Omega}{\mu}:\nabla\delta{\varphi}{\,\mathrm{d}x}=0
&&\forall\,\delta{\varphi},\ \delta{\varphi}|_{\Gamma_D}={0}, \label{eq:pen-phi}\\
&\delta{\mu}:\qquad {F}=\nabla{\varphi}
&&\text{in }{\Omega},\ \ {\varphi}={g}_D\text{ on }\Gamma_D, \label{eq:pen-mu}\\
&\delta{\lambda}:\qquad -\!\int_{\Omega} {P}:\nabla\delta{\lambda}{\,\mathrm{d}x}+\int_{\Omega} {f}\cdot\delta{\lambda}{\,\mathrm{d}x}
+\int_{\Gamma_N}{h}_N\cdot\delta{\lambda}\,\mathrm ds=0
&&\forall\,\delta{\lambda},\ \delta{\lambda}|_{\Gamma_D}={0}, \label{eq:pen-lam}\\
&{\Lambda}:\qquad {\Lambda}=\Pi_{\hat\rho}\big({\Lambda}+c\,{\A}({F},{P})\big)
&&\text{a.e.\ in }{\Omega}, \label{eq:pen-Lam}
\end{align}
\end{subequations}
where $\Pi_{\hat\rho}({Z}):={Z}\min\{1,\hat\rho/|{Z}|\}$ is the pointwise projection onto the ball $\{|{Z}|\le\hat\rho\}$ of ${\R^{3\times3}_{\rm skw}}$ and $c>0$ is arbitrary (we take $c=1/\alphamat$, so that $c\,{\A}$ is dimensionless like ${\Lambda}$). Condition \eqref{eq:pen-Lam} is equivalent to $|{\Lambda}|\le\hat\rho$ and ${\Lambda}:{\A}({F},{P})=\hat\rho|{\A}({F},{P})|$ a.e., i.e., ${\Lambda}\in\hat\rho\,\partial|{\A}({F},{P})|$: wherever $|{\Lambda}|<\hat\rho$ it forces ${\A}({F},{P})={0}$, and ${\A}({F},{P})\ne{0}$ is possible only where the bound is active, $|{\Lambda}|=\hat\rho$. Here \eqref{eq:pen-mu} and \eqref{eq:pen-lam} are compatibility and weak equilibrium (with the Neumann traction as a natural condition), and \eqref{eq:pen-P}--\eqref{eq:pen-F} relate the fitted fields to the data through the bounded multiplier. The projection is piecewise smooth, and the system is solved by a semismooth Newton method; it is linear for $\hat\rho=0$ and nonlinear (nonsmooth and bilinear in $({\Lambda},{F},{P})$) for $\hat\rho>0$.

\subsubsection{Lagrange-multiplier formulation} 

We enforce ${\A}({F},{P})={0}$ \emph{exactly}, via a Lagrange multiplier ${\Lambda}$ in the multiplier space $\cM=L^\infty(\Omega;\R^{3\times3}_{\rm skw})$, added to $\cK_0$ in place of the penalty term. The multiplier problem is: find $({\varphi}, {F}, {P}, {\lambda}, {\mu}, {\Lambda})$ such that
\begin{equation}
    \label{eq:saddle-Lambda}
    \arg\inf_{({\varphi},{F},{P})}\ \sup_{({\lambda},{\mu},{\Lambda})}\ \cK_\Lambda({\varphi},{F},{P},{\lambda},{\mu},{\Lambda}),
\end{equation}
where
\begin{equation}
    \label{eq:saddle-multiplier}
    \cK_\Lambda({\varphi},{F},{P},{\lambda},{\mu},{\Lambda})
    =\cK_0({\varphi},{F},{P},{\lambda},{\mu})
    +\int_{\Omega}{\Lambda}:{\A}({F},{P}){\,\mathrm{d}x}.
\end{equation}
Since ${\A}$ is stress-valued and ${\Lambda}:{\A}$ must have the units of $\psi$, the multiplier ${\Lambda}$ is dimensionless. As ${\Lambda}$ is skew, ${\Lambda}:{\A}({F},{P})=2\,{\Lambda} {F}:{P}$, so its directional derivatives are $2\,{\Lambda} {F}:\delta {P}$ and $-2\,{\Lambda} {P}:\delta {F}$, and the saddle problem is completed by its stationarity (Euler--Lagrange) system, obtained by varying each of the six unknowns in turn:
\begin{subequations}
\label{eq:saddle-optimality}
\begin{align}
&\delta {P}:\qquad \tfrac1{\alphamat}\,({P}-\tilde{{P}})+2{\Lambda} {F}-\nabla{\lambda}={0}
&&\text{in }{\Omega}, \label{eq:opt-P}\\
&\delta {F}:\qquad \alphamat\,({F}-\tilde{{F}})-2{\Lambda} {P}+{\mu}={0}
&&\text{in }{\Omega}, \label{eq:opt-F}\\
&\delta{\varphi}:\qquad \int_{\Omega}{\mu}:\nabla\delta{\varphi}{\,\mathrm{d}x}=0
&&\forall\,\delta{\varphi},\ \delta{\varphi}|_{\Gamma_D}={0}, \label{eq:opt-phi}\\
&\delta{\mu}:\qquad {F}=\nabla{\varphi}
&&\text{in }{\Omega},\ \ {\varphi}={g}_D\text{ on }\Gamma_D, \label{eq:opt-mu}\\
&\delta{\lambda}:\qquad -\!\int_{\Omega} {P}:\nabla\delta{\lambda}{\,\mathrm{d}x}+\int_{\Omega} {f}\cdot\delta{\lambda}{\,\mathrm{d}x}
+\int_{\Gamma_N}{h}_N\cdot\delta{\lambda}\,\mathrm ds=0
&&\forall\,\delta{\lambda},\ \delta{\lambda}|_{\Gamma_D}={0}, \label{eq:opt-lam}\\
&\delta{\Lambda}:\qquad {\A}({F},{P})={P}{F}^T-{F}{P}^T={0}
&&\text{a.e.\ in }{\Omega}. \label{eq:opt-Lam}
\end{align}
\end{subequations}
Here \eqref{eq:opt-mu} and \eqref{eq:opt-lam} are compatibility and weak equilibrium (with the Neumann traction as a natural condition), \eqref{eq:opt-P}--\eqref{eq:opt-F} relate the fitted fields to the data through the multiplier, and \eqref{eq:opt-Lam} is the exact angular-momentum constraint. This system is nonlinear (bilinear in $({\Lambda},{F},{P})$).

\subsubsection{Relation between the two formulations.} 

The projection condition \eqref{eq:pen-Lam} replaces the exact constraint \eqref{eq:opt-Lam}. Any stationary solution of the latter whose multiplier satisfies $\|\Lambda\|_{L^\infty}\le\hat\rho$ is also a stationary solution of the penalized system. This is a stationarity statement, not a local or global minimization theorem. At a stationary penalized point a nonzero residual requires an active multiplier bound; the converse need not hold. Under Assumption~\ref{ass:deviation}, Theorem~\ref{thm:penalty-limit} establishes convergence of global minimizers, while Proposition~\ref{prop:exact-penalty} gives finite-weight global exactness under its global saddle hypothesis.

For the quadratic singleton problem there is a simple sufficient certificate for the latter hypothesis. At a fixed skew multiplier $\Lambda$, the primal second variation on the affine admissible set, for increments $(H,K)$ of $(F,P)$, is
\begin{equation}\label{eq:certificate-hessian}
    D^2\mathscr L[(H,K),(H,K)]
    =\int_\Omega\bigl(\alphamat|H|^2+\alphamat^{-1}|K|^2+4K:\Lambda H\bigr)\,\mathrm{d}x.
\end{equation}
Since $4|K:\Lambda H|\le 2\|\Lambda\|_{\rm op}(\alphamat|H|^2+\alphamat^{-1}|K|^2)$, the Lagrangian is convex in the primal variables if $\operatorname*{ess\,sup}_\Omega\|\Lambda\|_{\rm op}\le1/2$, or equivalently, for three-dimensional skew matrices,
\begin{equation}\label{eq:certificate-bound}
    \|\Lambda\|_{L^\infty}\le 1/\sqrt{2}.
\end{equation}
Here the $L^\infty$ norm uses the Frobenius norm. Strict inequality gives strict convexity. In the continuum the quadratic fixed-multiplier term is well defined on $L^2\times L^2$; in the discrete problem the same bound applies with exact integration. A feasible stationary point satisfying this bound minimizes the fixed-multiplier Lagrangian on the affine constraint set and is a global saddle point (with equality constraint multipliers of arbitrary sign). For a larger multiplier, positive semidefiniteness of the discrete Hessian restricted to the homogeneous affine constraints would give another sufficient certificate. Such a restricted spectral calculation is not reported here.%

\subsubsection{Functional setting and finite-element spaces} 

In the single-state case, the five fields of the formulations above are sought in the continuous product space
\begin{equation}\label{eq:singleton-space}
    \mathcal{Y}:=H^1_{g_D}(\Omega;\R^3)\times L^2(\Omega;\R^{3\times3})\times L^2(\Omega;\R^{3\times3})\times H^1_D(\Omega;\R^3)\times L^2(\Omega;\R^{3\times3}),
    \qquad ({\varphi},{F},{P},{\lambda},{\mu})\in\mathcal{Y},
\end{equation}
where $H^1_{g_D}$ collects the deformations with trace $g_D$ on $\Gamma_D$ and $H^1_D$ those with vanishing trace; the multiplier formulation adds ${\Lambda}\in\cM$. Without the angular-momentum term, the constraints are affine and the objective is strictly convex and quadratic, so that the five-field saddle-point optimality system is necessary and sufficient for the unique minimizer, provided the constraint operator has closed range; this inf--sup property is the elasticity counterpart of the one established for the Darcy problem in~\cite{Bazon2025}. The multipliers ${\lambda}$ and ${\mu}$ represent the affine set $\E_0$ exactly, both with and without the angular-momentum term. That term is bilinear and nonconvex, however, so stationary points of the penalized and multiplier formulations need not be global minimizers.

For the discrete problem, we use the spaces $Y_h,Y_{h,0},S_h$ from Proposition~\ref{prop:discrete-cgdg}, including the discrete lifting of nonhomogeneous Dirichlet data:
\begin{equation}\label{eq:singleton-discrete-space}
    \mathcal Y_h=Y_h\times S_h\times S_h\times Y_{h,0}\times S_h.
\end{equation}
Thus the discrete trace approximates the prescribed trace unless the latter is exactly representable. Since $\nabla V_h\subset S_h$, testing compatibility against all of $S_h$ gives $F_h=\nabla\varphi_h$ exactly; equilibrium holds in the discrete weak form. Proposition~\ref{prop:discrete-cgdg} verifies (A1), the mechanical strong recovery property and, under material coercivity, the discrete power estimate supporting (A2). The singleton quadratic functional supplies (A2) and (A3); (A4) still requires an admissible diagonal, as explained in Remark~\ref{rem:admissible-diagonal}.

The angular-momentum residual of $\mathrm{DG}_r$ fields is in $\mathrm{DG}_{2r}$. A skew multiplier with three independent $\mathrm{DG}_r$ components enforces only its $\mathrm{DG}_r$ moments for $r>0$; full pointwise enforcement can instead use all skew $\mathrm{DG}_{2r}$ moments, without any automatic stability guarantee. The pointwise bounded-multiplier representation of the $L^1$ penalty is exactly realized by cellwise constant multipliers for $r=0$; for higher degree the finite-dimensional supremum need not give the exact integral of the norm. Removing symmetric components eliminates the corresponding nullspace but does not prove invertibility or an inf--sup bound. All computations below use $r=0$.%

\subsubsection{Angular-momentum residual of approximate states} 

The quadratic setting also gives a simple bound for the angular-momentum residual of any approximation whose errors in ${F}$ and ${P}$ are of first order in $L^2$, whether or not the constraint is enforced.

\begin{proposition}[Rate of the angular-momentum residual]
\label{obs:eA-rate}
Let ${F}$, ${P}\in L^2(\Omega;\R^{3\times3})$ satisfy ${\A}({F},{P})={0}$ a.e.\ in ${\Omega}$, and let the approximations ${F}_h$, ${P}_h\in L^2(\Omega;\R^{3\times3})$ satisfy $e_F:=\|{F}_h-{F}\|_{L^2}\le C_Fh$ and $e_P:=\|{P}_h-{P}\|_{L^2}\le C_Ph$. Then
\begin{equation}
    e_{\A}^{(1)}:=\|{\A}({F}_h,{P}_h)\|_{L^1}\le C_1h+C_2h^2=O(h),
\end{equation}
with $C_1=2\big(\|{F}\|_{L^2}C_P+\|{P}\|_{L^2}C_F\big)$ and $C_2=2C_FC_P$.
\end{proposition}
\begin{proof}
Write ${F}_h={F}+\delta {F}$, ${P}_h={P}+\delta {P}$. Then
\begin{equation}
    {\A}({F}_h,{P}_h)=({P}+\delta {P})({F}+\delta {F})^T-({F}+\delta {F})({P}+\delta {P})^T ,
\end{equation}
and multiplying out and collecting by order in $(\delta {F},\delta {P})$,
\begin{equation}
    {\A}({F}_h,{P}_h)=\underbrace{{\A}({F},{P})}_{={0}}
    +\underbrace{\big(\delta {P}\,{F}^T-{F}\,\delta {P}^T\big)+\big({P}\,\delta {F}^T-\delta {F}\,{P}^T\big)}_{\text{linear in }(\delta {F},\delta {P})}
    +\underbrace{\big(\delta {P}\,\delta {F}^T-\delta {F}\,\delta {P}^T\big)}_{\text{bilinear in }(\delta {F},\delta {P})} .
\end{equation}

Take the $L^1$ norm and use the triangle inequality; each of the six products is bounded pointwise by $|{A} {B}| \le |{A}| |{B}|$ (Frobenius norm) and then by the Cauchy--Schwarz inequality, so that only $L^2$ norms appear:
\begin{align*}
\|\delta {P}\,{F}^T\|_{L^1}&\le\|\delta {P}\|_{L^2}\|{F}\|_{L^2}=\|{F}\|_{L^2}\,e_P,\\
\|{P}\,\delta {F}^T\|_{L^1}&\le\|{P}\|_{L^2}\|\delta {F}\|_{L^2}=\|{P}\|_{L^2}\,e_F,\\
\|\delta {P}\,\delta {F}^T\|_{L^1}&\le\|\delta {P}\|_{L^2}\|\delta {F}\|_{L^2}=e_P\,e_F,
\end{align*}
and likewise for ${F}\,\delta {P}^T$, $\delta {F}\,{P}^T$ and $\delta {F}\,\delta {P}^T$. Hence
\begin{equation}
    e_{\A}^{(1)}\le 2\|{F}\|_{L^2}\,e_P+2\|{P}\|_{L^2}\,e_F+2\,e_P\,e_F .
\end{equation}

With $e_F\le C_Fh$ and $e_P\le C_Ph$,
\begin{equation}
    e_{\A}^{(1)}\le 2\big(\|{F}\|_{L^2}C_P+\|{P}\|_{L^2}C_F\big)\,h+2C_FC_P\,h^2=C_1h+C_2h^2 .
\end{equation}
\end{proof}

The $O(h)$ term comes from the linear part, and the quadratic part is of higher order. In general the residual is not better than $O(h)$: the linear part combines $\delta {F}$ and $\delta {P}$ without cancellation, so the residual is of the same order as the errors in ${F}$ and ${P}$, although ${\A}({F}_h,{P}_h)={0}$ is not enforced. Proposition~\ref{obs:eA-rate} uses only the $L^2$ setting of the formulation; this is why it bounds the residual in $L^1$, the natural space of products of $L^2$ fields. Applied to recovery sequences, it supplies the estimate assumed in Remark~\ref{rem:diagonal} with exponent one.

\section{Example}
\label{sec:example}
\subsection{The manufactured twisting column}
\label{sec:manufactured}

Following \cite[Example~9.6]{Haider2017}, a standard large-strain torsion benchmark, let ${\Omega}=(-\ell/2,\ell/2)\times(-\ell/2,\ell/2)\times(0,L)$ be a solid column of square cross-section $\ell\times\ell$ and length $L$, with axis $x_3$; concretely, $\ell=1\,\mathrm{m}$, $L=6\,\mathrm{m}$, matching their configuration exactly.

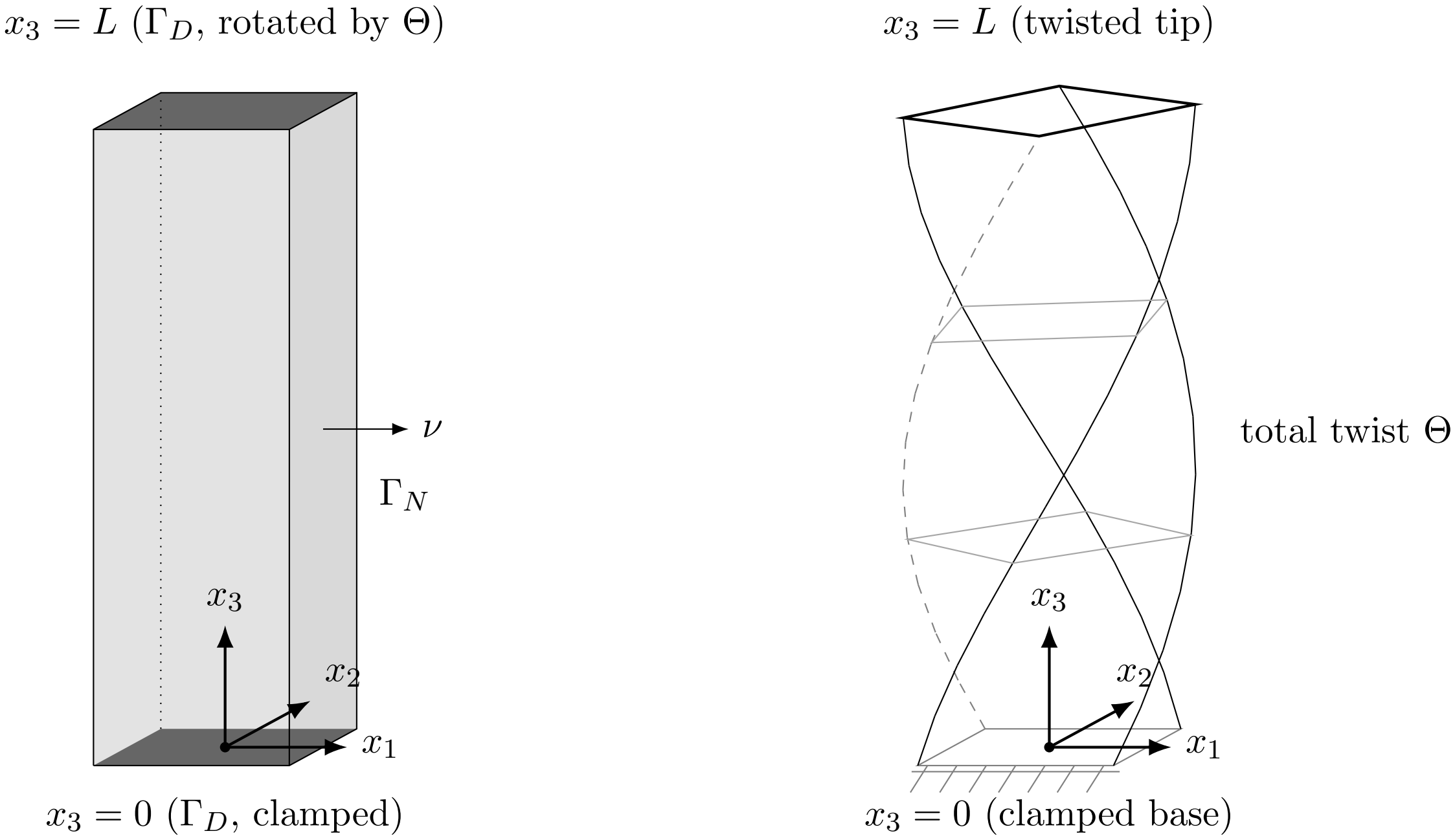
\begin{figure}[htbp]
\centering
\begin{minipage}[t]{0.49\linewidth}
\centering
\begin{tikzpicture}[>=Latex,scale=1.25,shift={(-1.075,-0.15)}] 
\useasboundingbox (-3.2+1.075,-0.85+0.15) rectangle (3.2+1.075,6.15+0.15);
\coordinate (A) at (0,0);
\coordinate (B) at (1.6,0);
\coordinate (d) at (0.55,0.3);
\coordinate (A2) at ($(A)+(d)$);
\coordinate (B2) at ($(B)+(d)$);
\coordinate (At) at ($(A)+(0,5.2)$);
\coordinate (Bt) at ($(B)+(0,5.2)$);
\coordinate (A2t) at ($(A2)+(0,5.2)$);
\coordinate (B2t) at ($(B2)+(0,5.2)$);
\fill[black!60] (At)--(Bt)--(B2t)--(A2t)--cycle; 
\fill[gray!22] (A)--(B)--(Bt)--(At)--cycle;       
\fill[gray!30] (B)--(B2)--(B2t)--(Bt)--cycle;     
\fill[black!60] (A)--(B)--(B2)--(A2)--cycle;      
\draw (A)--(B)--(B2)--(B2t)--(A2t)--(At)--(A);
\draw (B)--(Bt)--(At);
\draw (Bt)--(B2t);
\draw[dotted] (A2)--(A2t); 
\coordinate (O) at ($(A)!0.5!(B2)$);
\foreach \v/\n/\p in {{1.0,0}/x_1/right, {0.70,0.38}/x_2/above right, {0,1.0}/x_3/above}{
  \draw[->,thick] (O)--++(\v) node[\p]{$\n$};%
}
\fill (O) circle (1.2pt);
\coordinate (Ctop) at ($(At)!0.5!(B2t)$);
\coordinate (Cbottom) at ($(A)!0.5!(B)$);
\coordinate (Fcenter) at ($(B)!0.5!(B2t)$);
\draw[->] (Fcenter)--++(0.7,0) node[right]{${\nu}$};
\node[below] at (1.075,-0.30+0.15) {$x_3=0$ ($\Gamma_D$, clamped)}; 
\node[above] at (1.075,5.65+0.15) {$x_3=L$ ($\Gamma_D$, rotated by $\Theta$)}; 
\node[below right] at ($(Fcenter)+(0.35,-0.3)$) {$\Gamma_N$};
\end{tikzpicture}
\end{minipage}\hfill
\begin{minipage}[t]{0.49\linewidth}
\centering
\begin{tikzpicture}[>=Latex,scale=1.25]
\useasboundingbox (-3.2,-0.85) rectangle (3.2,6.15); 
\def\Wh{0.8}
\def\Dx{0.275}
\def\Dy{0.15}
\def\Height{5.2}
\def\ThetaRad{2.6179938780} 
\def\AQ{0.7853981634}   
\def\ATh{2.3561944902}  
\def\AFi{3.9269908170}  
\def\ASe{5.4977871438}  
\def\Rt{1.41421356}
\pgfmathsetmacro\bflx{\Rt*cos(\AFi r)*\Wh+\Rt*sin(\AFi r)*\Dx}
\pgfmathsetmacro\bfly{\Rt*sin(\AFi r)*\Dy}
\pgfmathsetmacro\bfrx{\Rt*cos(\ASe r)*\Wh+\Rt*sin(\ASe r)*\Dx}
\pgfmathsetmacro\bfry{\Rt*sin(\ASe r)*\Dy}
\pgfmathsetmacro\bbrx{\Rt*cos(\AQ r)*\Wh+\Rt*sin(\AQ r)*\Dx}
\pgfmathsetmacro\bbry{\Rt*sin(\AQ r)*\Dy}
\pgfmathsetmacro\bblx{\Rt*cos(\ATh r)*\Wh+\Rt*sin(\ATh r)*\Dx}
\pgfmathsetmacro\bbly{\Rt*sin(\ATh r)*\Dy}
\coordinate (BFL) at (\bflx,\bfly);
\coordinate (BFR) at (\bfrx,\bfry);
\coordinate (BBR) at (\bbrx,\bbry);
\coordinate (BBL) at (\bblx,\bbly);
\pgfmathsetmacro\tflA{\AFi+\ThetaRad}
\pgfmathsetmacro\tfrA{\ASe+\ThetaRad}
\pgfmathsetmacro\tbrA{\AQ+\ThetaRad}
\pgfmathsetmacro\tblA{\ATh+\ThetaRad}
\pgfmathsetmacro\tflx{\Rt*cos(\tflA r)*\Wh+\Rt*sin(\tflA r)*\Dx}
\pgfmathsetmacro\tfly{\Rt*sin(\tflA r)*\Dy+\Height}
\pgfmathsetmacro\tfrx{\Rt*cos(\tfrA r)*\Wh+\Rt*sin(\tfrA r)*\Dx}
\pgfmathsetmacro\tfry{\Rt*sin(\tfrA r)*\Dy+\Height}
\pgfmathsetmacro\tbrx{\Rt*cos(\tbrA r)*\Wh+\Rt*sin(\tbrA r)*\Dx}
\pgfmathsetmacro\tbry{\Rt*sin(\tbrA r)*\Dy+\Height}
\pgfmathsetmacro\tblx{\Rt*cos(\tblA r)*\Wh+\Rt*sin(\tblA r)*\Dx}
\pgfmathsetmacro\tbly{\Rt*sin(\tblA r)*\Dy+\Height}
\coordinate (TFL) at (\tflx,\tfly);
\coordinate (TFR) at (\tfrx,\tfry);
\coordinate (TBR) at (\tbrx,\tbry);
\coordinate (TBL) at (\tblx,\tbly);
\draw[gray] (BFL)--(BFR)--(BBR)--(BBL)--cycle;
\def\drawcorner#1#2{%
  \foreach \i in {1,...,12}{%
    \pgfmathsetmacro\tA{(\i-1)/12}%
    \pgfmathsetmacro\tB{\i/12}%
    \pgfmathsetmacro\angA{#1+\ThetaRad*\tA}%
    \pgfmathsetmacro\angB{#1+\ThetaRad*\tB}%
    \pgfmathsetmacro\xA{\Rt*cos(\angA r)*\Wh+\Rt*sin(\angA r)*\Dx}%
    \pgfmathsetmacro\yA{\Rt*sin(\angA r)*\Dy+\Height*\tA}%
    \pgfmathsetmacro\xB{\Rt*cos(\angB r)*\Wh+\Rt*sin(\angB r)*\Dx}%
    \pgfmathsetmacro\yB{\Rt*sin(\angB r)*\Dy+\Height*\tB}%
    \draw[#2] (\xA,\yA) -- (\xB,\yB);%
  }%
}
\drawcorner{\ATh}{dashed,gray}
\drawcorner{\AFi}{}
\drawcorner{\ASe}{}
\drawcorner{\AQ}{}
\draw[thick] (TFL)--(TFR)--(TBR)--(TBL)--cycle;
\def\drawslice#1#2{%
  \pgfmathsetmacro\ao{\AFi+\ThetaRad*#1}%
  \pgfmathsetmacro\at{\ASe+\ThetaRad*#1}%
  \pgfmathsetmacro\au{\AQ+\ThetaRad*#1}%
  \pgfmathsetmacro\av{\ATh+\ThetaRad*#1}%
  \pgfmathsetmacro\xo{\Rt*cos(\ao r)*\Wh+\Rt*sin(\ao r)*\Dx}%
  \pgfmathsetmacro\yo{\Rt*sin(\ao r)*\Dy+\Height*#1}%
  \pgfmathsetmacro\xt{\Rt*cos(\at r)*\Wh+\Rt*sin(\at r)*\Dx}%
  \pgfmathsetmacro\yt{\Rt*sin(\at r)*\Dy+\Height*#1}%
  \pgfmathsetmacro\xu{\Rt*cos(\au r)*\Wh+\Rt*sin(\au r)*\Dx}%
  \pgfmathsetmacro\yu{\Rt*sin(\au r)*\Dy+\Height*#1}%
  \pgfmathsetmacro\xv{\Rt*cos(\av r)*\Wh+\Rt*sin(\av r)*\Dx}%
  \pgfmathsetmacro\yv{\Rt*sin(\av r)*\Dy+\Height*#1}%
  \draw[#2] (\xo,\yo)--(\xt,\yt)--(\xu,\yu)--(\xv,\yv)--cycle;%
}
\drawslice{0.33}{gray!70}
\drawslice{0.67}{gray!70}
\foreach \t in {0.05,0.2,0.35,0.5,0.65,0.8,0.95}{
  \draw[gray] ($(BFL)!\t!(BFR)$) -- ($(BFL)!\t!(BFR)+(-0.14,-0.22)$);%
}
\draw[gray] ($(BFL)+(-0.05,-0.05)$) -- ($(BFR)+(0.05,-0.05)$);
\coordinate (O) at (0,0);
\foreach \v/\n/\p in {{1.0,0}/x_1/right, {0.70,0.38}/x_2/above, {0,1.0}/x_3/above}{
  \draw[->,thick] (O)--++(\v) node[\p]{$\n$};%
}
\fill (O) circle (1.2pt);
\node[below] at (0,-0.30) {$x_3=0$ (clamped base)};
\node[above] at (0,5.65) {$x_3=L$ (twisted tip)};
\node[right] at (1.45,{\Height*0.5}) {total twist $\Theta$};
\end{tikzpicture}
\end{minipage}
\caption{The twisting column. (a)~Reference configuration ${\Omega}$: the base $x_3=0$ is
clamped, the tip $x_3=L$ carries a prescribed rigid rotation by $\Theta$, and the
lateral faces (one shown, with outward normal ${\nu}$) form $\Gamma_N$, carrying the
traction ${h}_N$. (b)~Deformed configuration ${\varphi}({\Omega})$ for an illustrative twist
$\Theta=5\pi/6$.}
\label{fig:setup}
\end{figure}

\begin{figure}[htbp]
\centering
\begin{tikzpicture}[>=Latex,scale=1.3]
\draw[dashed] (-1,-1) rectangle (1,1);
\begin{scope}[rotate=35]
\draw[thick] (-1,-1) rectangle (1,1);
\end{scope}
\draw[->] (-1.9,0)--(2.1,0) node[right]{$x_1,\varphi_1$};
\draw[->] (0,-1.9)--(0,2.1) node[above]{$x_2,\varphi_2$};
\coordinate (P0) at (1,1);
\coordinate (P1) at ({1.41421356*cos(80)},{1.41421356*sin(80)});
\draw[gray] (0,0)--(P0);
\draw[gray] (0,0)--(P1);
\fill (P0) circle (1.3pt) node[right=2pt]{$(x_1,x_2)$};
\fill (P1) circle (1.3pt) node[above=2pt]{$(\varphi_1,\varphi_2)$};
\draw[->] ({0.6*cos(45)},{0.6*sin(45)}) arc[start angle=45,end angle=80,radius=0.6];
\node at (0.30,0.78) {$\theta(x_3)$};
\node[below right] at (0.45,0.45) {$r$};
\end{tikzpicture}
\caption{Rigid rotation of the cross-section at height $x_3$ by
$\theta(x_3)=\kappa x_3$: the corner $(x_1,x_2)$ (dashed) moves to
$(\varphi_1,\varphi_2)$ (solid) at the same distance $r$ from the axis.}
\label{fig:crosssection}
\end{figure}
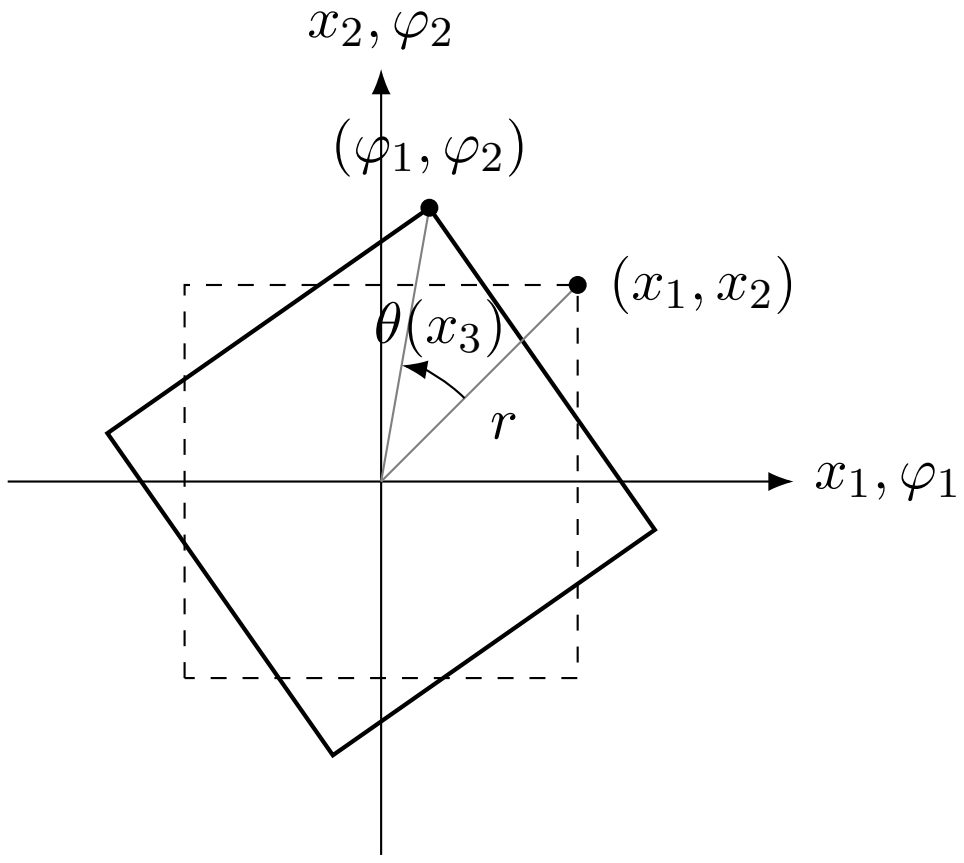

Write $r^2:=x_1^2+x_2^2$ for the squared distance from the axis. Fix a total twist angle $\Theta$ and set the (constant) twist rate $\kappa:=\Theta/L$. The manufactured deformation rigidly rotates every cross-section $x_3=\mathrm{const}$ about the axis by the angle $\theta(x_3):=\kappa x_3$ (Fig.~\ref{fig:crosssection}),
\begin{equation}
    \label{eq:phi}
    {\varphi}({x})=\big(x_1\cos\theta(x_3)-x_2\sin\theta(x_3),\ x_1\sin\theta(x_3)+x_2\cos\theta(x_3),\ x_3\big).
\end{equation}

Write $c:=\cos\theta(x_3)$, $s:=\sin\theta(x_3)$, and $\varphi_1:=x_1c-x_2s$, $\varphi_2:=x_1s+x_2c$ for the in-plane components of \eqref{eq:phi}, so that ${\varphi}=(\varphi_1,\varphi_2,x_3)$ and $\varphi_1^2+\varphi_2^2=r^2$. At $x_3=0$, $\theta=0$ and ${\varphi}={x}$; at $x_3=L$, $\theta=\Theta$.

Differentiating \eqref{eq:phi}, using $\partial\varphi_1/\partial x_3=-\kappa\varphi_2$
and $\partial\varphi_2/\partial x_3=\kappa\varphi_1$,
\begin{equation}
    \label{eq:F}
    {F}=\nabla{\varphi}=\begin{pmatrix}
    c & -s & -\kappa\varphi_2\\
    s & c & \kappa\varphi_1\\
    0 & 0 & 1
    \end{pmatrix}.
\end{equation}

Explicit computation yields
\begin{equation}
    \label{eq:J}
    \det {F}=\det\begin{pmatrix}
    c & -s & -\kappa\varphi_2\\
    s & c & \kappa\varphi_1\\
    0 & 0 & 1
    \end{pmatrix}=c^2+s^2=1
    \qquad\text{identically in }{\Omega}\text{, for every }\kappa.
\end{equation}
Thus the twisting column is \emph{exactly isochoric} and an orientation-preserving diffeomorphism for \emph{any} twist angle $\Theta$---in sharp contrast to a generic manufactured field. A direct computation gives
\begin{equation}
    \label{eq:cofF}
    \cof {F} = {F}^{-T}=\begin{pmatrix}
    c & -s & 0\\
    s & c & 0\\
    \kappa x_2 & -\kappa x_1 & 1
    \end{pmatrix},
\end{equation}
the identity $\cof {F}={F}^{-T}$ (cf.~\cite{Ciarlet1988}) holding because $\det {F}\equiv1$. The Frobenius norm is
\begin{equation}
    \label{eq:Fnorm}
    |{F}|^2=2(c^2+s^2)+\kappa^2(\varphi_1^2+\varphi_2^2)+1=3+\kappa^2r^2,
\end{equation}
depending only on the distance $r$ from the twist axis, as expected: the local shear strain grows with distance from the axis.

We use the three-dimensional objective material law $W_6$ of Example~\ref{ex:W6}, eq.~\eqref{eq:example-energy}, scaled by the modulus $\alphamat>0$ (eq.~\eqref{eq:example-energy} is dimensionless; $\alphamat$ gives $W$ the units of energy density and ${P}={T}({F})$ the units of stress, consistent with the deviation \eqref{eq:psi}),
\begin{equation}
    \label{eq:law}
    \begin{aligned}
    W({F})&=\alphamat\Big(\tfrac{1}{2}|{F}|^2+\tfrac{a}{4}|{F}|^4+\tfrac{e}{6}|{F}|^6\Big)+g(\det {F}),\\
    {T}({F})&=\alphamat\big(1+a|{F}|^2+e|{F}|^4\big){F}+g'(\det {F})\,\cof {F},
    \end{aligned}
\end{equation}
with $g(t)=\tfrac{\alphamat\beta}{2}\big(t-1-\tfrac{1+3a+9e}{\beta}\big)^2$, where ${T}=DW$, $a,e>0$ and $0<\beta<c_*e$ as in Example~\ref{ex:W6}; $g$ is convex and smooth. As shown below, the entire family \eqref{eq:law} admits a closed-form manufactured solution on the twisting column. Since the stress ${T}$ is objective (Section~\ref{sec:theory}), angular momentum holds automatically:

\begin{observation}[Exact angular momentum for the manufactured pair]
\label{obs:baseline}
Let ${P}:={T}({F})$ with ${F}$ given by \eqref{eq:F} and ${T}$ any law of the form \eqref{eq:law}. Then ${\A}({F},{P})={0}$ identically in ${\Omega}$, for every $\alphamat,a,e>0$, every convex $g$ differentiable at $1$, and every twist rate $\kappa$.
\end{observation}
\begin{proof}
Since $(\cof {F}){F}^T=(\det {F})\,{I}$, ${T}({F}){F}^T=\alphamat(1+a|{F}|^2+e|{F}|^4){F}{F}^T+g'(\det {F})\det {F}\,{I}$ is symmetric for every ${F}$, so ${\A}({F}, {T}({F})) = {T}({F}){F}^T - {F}\,{T}({F})^T ={T}({F}){F}^T-({T}({F}){F}^T)^T={0}$.
\end{proof}

By \eqref{eq:J}, $\det {F}\equiv1$ everywhere, so $g'(\det {F})\equiv g'(1)=:g_1$ is a \emph{constant}, here $g_1=-\alphamat(1+3a+9e)$, independent of $\beta$, and, writing $\chi(r) := \alphamat\big(1+a|{F}|^2+e|{F}|^4\big)$, with $|{F}|^2=3+\kappa^2r^2$ by \eqref{eq:Fnorm}, for the position-dependent (but $x_3$-independent) scalar coefficient of ${F}$ in \eqref{eq:law},
\begin{equation}
    \label{eq:P}
    {P}={T}({F})=\chi(r)\,{F}+g_1\,\cof {F}.
\end{equation}
Since $T(I)=\alphamat(1+3a+9e)I+g_1I=0$, the reference configuration is stress-free, and $W$ is minimized exactly on $\SO(3)$ (Example~\ref{ex:W6}). On the isochoric twisting column the volumetric term enters only through the constant $g_1$; the coefficient $\beta$ drops out of the manufactured solution, the data and the tractions. The coefficients of the numerical tests are $\alphamat=1$, $a=1$ and $e=4$; any admissible $\beta$ gives the same results.

The cofactor \eqref{eq:cofF} is divergence-free: each of its rows has, in the directions in which it is differentiated, only entries depending on the complementary variables (rows 1 and 2 depend on $x_3$ only, and are differentiated in $x_1,x_2$; the entries $\kappa x_2,-\kappa x_1$ of row 3 are differentiated in $x_1,x_2$ respectively and vanish, since $\kappa x_2$ does not depend on $x_1$ and $\kappa x_1$ does not depend on $x_2$, while $(\cof {F})_{33}=1$ is constant), so ${\Div}(\cof {F})={0}$ row-wise. Since $g'(\det {F})\equiv g_1$ is constant, ${\Div}(g_1\cof {F})={0}$ \emph{regardless of $g$}, and the equilibrium body force ${f} := - {\Div} {T}(\nabla{\varphi})$ reduces to the divergence of the $\chi {F}$ term alone:
\begin{equation}
    {\Div}{T}({F})={\Div}(\chi {F})=\underbrace{(\nabla\chi\cdot {F}_{i:})}_{\text{row }i}+\chi{\Div}{F}.
\end{equation}
A direct computation from \eqref{eq:F} gives the purely kinematic identity
${\Div}{F}=-\kappa^2(\varphi_1,\varphi_2,0)$, and, since
$\nabla\chi=\alphamat\big(a+2e|{F}|^2\big)\nabla|{F}|^2$ with $\nabla|{F}|^2=(2\kappa^2x_1,2\kappa^2x_2,0)$,
$\nabla\chi\cdot {F}_{i:}=2\alphamat\kappa^2\big(a+2e|{F}|^2\big)\varphi_i$ for $i=1,2$ (the third-column entries of
${F}$ do not contribute, since $\partial\chi/\partial x_3=0$). Collecting
terms,
\begin{equation}
    {\Div}{T}({F})=\kappa^2\big(2\alphamat(a+2e|{F}|^2)-\chi\big)(\varphi_1,\varphi_2,0),
\end{equation}
so that the fully closed-form manufactured body force, for the entire
polyconvex family \eqref{eq:law}, is
\begin{equation}
    \label{eq:f}
    {f}({x})=\alphamat\kappa^2\big(1+a(1+\kappa^2r^2)+e(3+\kappa^2r^2)(\kappa^2r^2-1)\big)\big(\varphi_1({x}),\varphi_2({x}),0\big),
\end{equation}
a radial body force in the twisted (deformed) configuration. For $e=0$ it points outward---the finite-elasticity analogue of a centrifugal load required to sustain the twist against the material's resistance to shear; for the coefficients used here and the twist $\Theta=2\pi$ of Section~\ref{sec:numerical} (with $\kappa^2r^2\le\kappa^2\ell^2/2\approx0.55$) the sextic term dominates and it points inward throughout ${\Omega}$. Notably, the function $g$ enters the stress field \eqref{eq:P} but drops out of the body force entirely.

Boundary data: $\Gamma_D=\{x_3=0\}\cup\{x_3=L\}$ (the two square end faces, matching the clamped base of \cite[Example~9.6]{Haider2017}, with the tip now carrying a prescribed static twist in place of their initial angular velocity), with
\begin{equation}
    {g}_D:={\varphi}\big|_{\Gamma_D}=
    \begin{cases} {x}, & x_3=0\ \text{(clamped base)},\\
        (x_1\cos\Theta-x_2\sin\Theta,\ x_1\sin\Theta+x_2\cos\Theta,\ L), & x_3=L\ \text{(twisted tip)},
    \end{cases}
\end{equation}
and $\Gamma_N$ the four rectangular lateral faces $x_1=\pm \ell/2$, $x_2=\pm \ell/2$ ($0<x_3<L$), each with constant reference normal ${\nu}\in\{\pm {e}_1,\pm {e}_2\}$. From \eqref{eq:F}--\eqref{eq:cofF}, picking out the corresponding column of ${F}$ and of $\cof {F}$,
\begin{equation}
    \label{eq:hN}
    \begin{aligned}
        {h}_N&:={P}\big|_{\Gamma_N}{\nu}
        =\chi\big(r|_{\Gamma_N}\big)\,{F}|_{\Gamma_N}{\nu}+g_1\,(\cof {F})|_{\Gamma_N}{\nu}\\
        &=\begin{cases}
        \pm\big[\chi(r)(c,s,0)+g_1(c,s,\kappa x_2)\big], & x_1=\pm \ell/2,\\[4pt]
        \pm\big[\chi(r)(-s,c,0)+g_1(-s,c,-\kappa x_1)\big], & x_2=\pm \ell/2,
    \end{cases}
    \end{aligned}
\end{equation}
with $r^2=(\ell/2)^2+x_2^2$ on the faces $x_1=\pm \ell/2$ and $r^2=x_1^2+(\ell/2)^2$ on the faces $x_2=\pm \ell/2$; unlike a circular mantle, ${h}_N$ is not constant along each face but remains fully explicit. By construction, $({\varphi},{F},{P})$ with ${f},{g}_D,{h}_N$ as above solves the strong problem of Section~\ref{sec:theory} exactly, i.e., $({F},{P}) \in {\E}\cap{\D}_{\mathrm{loc},T}$ with ${\D}_{\mathrm{loc},T} = \{({F},{T}({F})):{F}\in{\R^{3\times3}}\}$, and the data-driven problem \eqref{eq:DD-problem} attains its minimum value zero at this state, for every twist angle $\Theta$.

\subsection{The perturbed twisting column}
\label{sec:violation}

The manufactured pair $({F},{P})$ of Section~\ref{sec:manufactured} satisfies \eqref{eq:angular-momentum} exactly, for every objective law \eqref{eq:law}. To build synthetic data that violate it in a controlled, tunable way we reuse the following exact, material-law-independent identity.

\begin{observation}[Skew injection identity]
\label{obs:injection}
Let ${F}\in{\R^{3\times3}}$ be invertible and let ${\Sigma}\in{\R^{3\times3}_{\rm skw}}$
be any fixed skew-symmetric matrix (with the units of ${P}$). Set $\Delta {P} := {\Sigma} {F}^{-T}$. Then
\begin{equation}
    \Delta {P}\,{F}^T-{F}\,\Delta {P}^T=2{\Sigma},
\end{equation}
independently of ${F}$.
\end{observation}
\begin{proof}
$\Delta {P}\,{F}^T={\Sigma} {F}^{-T}{F}^T={\Sigma}$, and ${F}\,\Delta {P}^T={F}({\Sigma} {F}^{-T})^T={F} {F}^{-1}{\Sigma}^T={\Sigma}^T=-{\Sigma}$. Subtracting, $\Delta {P}\,{F}^T-{F}\,\Delta {P}^T={\Sigma}-(-{\Sigma})=2{\Sigma}$.
\end{proof}

Thus a residual can be prescribed in advance: for fixed ${F}$, the stress increment $\Delta {P}={\Sigma} {F}^{-T}$ changes the angular-momentum residual by exactly $2{\Sigma}$, ${\A}({F},{P}+\Delta {P}) = {\A}({F}, {P})+2{\Sigma}$, without perturbing ${F}$ (a residual equal to ${\Sigma}$ is obtained with $\tfrac12{\Sigma} {F}^{-T}$).

The manufactured solution carries a torsion about the column axis $x_3$. We distort the data with a spurious \emph{bending} moment about the transverse axis $x_2$, for instance a sensor artifact that leaks a transverse moment into the torque data recorded at a given height. It is represented by the skew tensor
\begin{equation}
    {\Sigma}_0:={e}_1\otimes {e}_3-{e}_3\otimes {e}_1
\end{equation}
(a unit moment about $x_2$, orthogonal to the twist axis), localized near mid-height by a one-dimensional Gaussian bump
\begin{equation}
    b(x_3;L,\sigma):=\exp\!\left(-\frac{(x_3/L-\tfrac12)^2}{\sigma^2}\right),\qquad\sigma>0.
\end{equation}

\begin{figure}[htbp]
\centering
\begin{tikzpicture}[>=Latex]
\draw[very thick] (0,0)--(0,6);
\foreach \y/\lbl in {0/{$x_3=0$},3/{$x_3=L/2$},6/{$x_3=L$}}{
  \draw (-0.06,\y)--(0.06,\y);
  \node[left] at (-0.1,\y) {\lbl};%
}
\draw[gray,thin] (0.9,0)--(0.9,6);
\draw[thick,domain=0:6,samples=100,smooth,variable=\y]
  plot ({0.9+3*exp(-((\y/6-0.5)^2)/0.0225)},{\y});
\node[anchor=west] at (2.2,4.7) {$b(x_3;L,\sigma)$};
\draw[dashed] (0.9,3)--(3.9,3);
\fill (3.9,3) circle (1.5pt);
\node[anchor=west] at (4.05,3) {$b=1$: distortion, bending moment ${\Sigma}_0$ (about $x_2$)};
\draw[->,thick] ($(0,5.4)+(-60:0.4 and 0.12)$) arc[start angle=-60,end angle=250,x radius=0.4,y radius=0.12];
\node[anchor=west,align=left] at (1.05,5.4) {manufactured torsion about $x_3$};
\end{tikzpicture}
\caption{Localized injection: the bump $b(x_3;L,\sigma)$ (plotted sideways) sets where the skew
tensor ${\Sigma}_0$ is added to the torsion-consistent stress via
$\alphamat\hat\tau\gamma\,b\,{\Sigma}_0{F}^{-T}$ in \eqref{eq:Ptilde}.}
\label{fig:violation}
\end{figure}
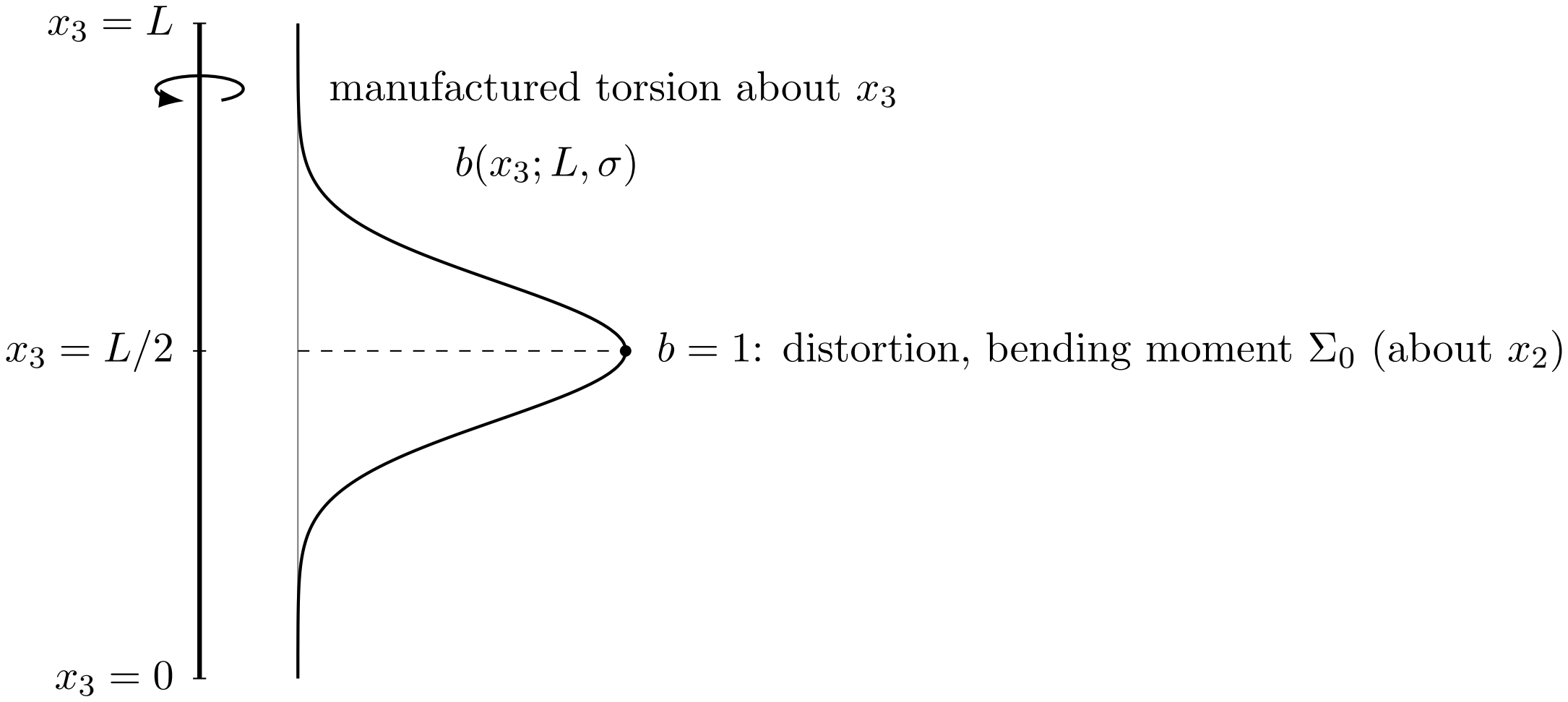

We define the perturbed (``data-driven'') fields, for a \emph{dimensionless} perturbation amplitude $\hat\tau\ge0$ (using the same hat notation as $\hat\rho$) and an intensity $\gamma\ge0$ (the corresponding dimensioned amplitude $\tau:=\alphamat\hat\tau$ carries the units of the modulus $\alphamat$ to match ${P}$; only $\hat\tau$ appears from here on, since ${F}$ is dimensionless while ${P}$ carries the units of $\alphamat$), by
\begin{align}
\tilde{{F}}({x})&:={F}({x})+\hat\tau\, {R}_F({x}),
\label{eq:Ftilde}\\
\tilde{{P}}({x})&:={P}({x})+\alphamat\hat\tau\, {R}_P({x})+\alphamat\hat\tau\gamma\, b(x_3;L,\sigma)\,{\Sigma}_0 {F}({x})^{-T},
\label{eq:Ptilde}
\end{align}
where ${P}={T}({F})$ is the manufactured stress field \eqref{eq:P}, and ${R}_F,{R}_P:{\Omega}\to{\R^{3\times3}}$ are generic, bounded, oscillatory fields representing measurement or discretization noise; one high-frequency choice is, for an integer $m\ge1$ and fixed generic tensors ${E}_1,{E}_2\in{\R^{3\times3}}$,
\begin{equation}
    \label{eq:noise}
    {R}_F({x})=\sin(m\pi x_3/L)\,{E}_1,\qquad {R}_P({x})=\cos(m\pi x_3/L)\,{E}_2;
\end{equation}
any other smooth, bounded, zero-mean field is equally admissible and none of the results below depend on this specific choice. Note that ${F}^{-T}$ in \eqref{eq:Ptilde} uses the \emph{original, unperturbed} ${F}$, not $\tilde{{F}}$, which keeps the injected contribution to the angular-momentum residual exactly computable.

\begin{observation}[Exact angular-momentum residual of the perturbed data]
\label{obs:residual}
With $\tilde{{F}},\tilde{{P}}$ as in \eqref{eq:Ftilde}--\eqref{eq:Ptilde},
\begin{equation}
    \label{eq:residual-exact}
    {\A}(\tilde{{F}},\tilde{{P}})=
    \hat\tau\big({P}{R}_F^T-{R}_F{P}^T\big)
    +\alphamat\hat\tau\big({R}_P{F}^T-{F}{R}_P^T\big)
    \;+\;2\alphamat\hat\tau\gamma\, b(x_3;L,\sigma)\,{\Sigma}_0
    \;+\;\alphamat\hat\tau^2\,{\Xi}({x}),
\end{equation}
where the first two terms are generic skew-symmetric noise-driven perturbations, both linear in $\hat\tau$ (the second additionally scaled by $\alphamat$ to match ${P}$'s units), and
\begin{equation}
    {\Xi}:={R}_P{R}_F^T-{R}_F{R}_P^T+\gamma b\big({\Sigma}_0{F}^{-T}{R}_F^T-{R}_F{F}^{-1}{\Sigma}_0^T\big)
\end{equation}
is a bounded remainder, uniformly in ${\Omega}$ for fixed $\gamma,\sigma$.
\end{observation}
\begin{proof}
Write ${N}:=\hat\tau {R}_F$ and ${M}:=\alphamat\hat\tau {R}_P + \alphamat\hat\tau\gamma b\,{\Sigma}_0{F}^{-T}$, so $\tilde{{F}} = {F} + {N}$, $\tilde{{P}}={P}+{M}$. Expanding and using ${\A}({F},{P})={0}$ (Observation~\ref{obs:baseline}),
\begin{align*}
{\A}(\tilde{{F}},\tilde{{P}})
&=({P}+{M})({F}+{N})^T-({F}+{N})({P}+{M})^T\\
&=\underbrace{\big({P}{F}^T-{F}{P}^T\big)}_{={0}}
+({P}{N}^T-{N}{P}^T)+({M}{F}^T-{F}{M}^T)
+({M}{N}^T-{N}{M}^T).
\end{align*}
The second term is $\hat\tau({P}{R}_F^T-{R}_F{P}^T)$. For the third term, by Observation~\ref{obs:injection} applied to ${\Sigma}=\alphamat\hat\tau\gamma b\,{\Sigma}_0$,
\begin{equation}
    {M}{F}^T-{F}{M}^T=\alphamat\hat\tau({R}_P{F}^T-{F}{R}_P^T)+2\alphamat\hat\tau\gamma b\,{\Sigma}_0.
\end{equation}
The fourth term is ${M}{N}^T-{N}{M}^T=\alphamat\hat\tau^2\,{\Xi}$ with ${\Xi}$ as stated
(each of ${M},{N}$ contributes one factor of $\hat\tau$, and ${M}$ one of $\alphamat$). Collecting terms gives
\eqref{eq:residual-exact}.
\end{proof}

For $\hat\tau$ small and $\gamma$ large enough the designed term $2\alphamat \hat\tau\gamma\,b(x_3;L,\sigma)\,{\Sigma}_0$ dominates pointwise near mid-height $x_3=L/2$, producing a localized, strong, and precisely quantified violation of angular momentum about the $x_2$-axis, superposed on an otherwise torsion-consistent data set. The first, noise-driven term scales with ${P}$ and is therefore not negligible for a stiff law: for the coefficients used below ($\gamma=50$) the designed term gives the largest residual near mid-height, while the noise term produces a residual of smaller magnitude along the whole column (Fig.~\ref{fig:extreme-case}, left).

\subsubsection{Data-driven problem for the twisting column} 

The data-driven problem for the manufactured/perturbed pair is the single-state problem of Section~\ref{sec:singleton}, with data $(\tilde{{F}},\tilde{{P}})$ given by \eqref{eq:Ftilde}--\eqref{eq:Ptilde}, body force \eqref{eq:f}, the clamped/twisted Dirichlet data of Section~\ref{sec:manufactured} (Fig.~\ref{fig:setup}(a)), the traction \eqref{eq:hN}, and the modulus $\alphamat$ of \eqref{eq:law} in the deviation \eqref{eq:psi}. For $\hat\tau=0$ the data are the manufactured pair itself, which is admissible and satisfies ${\A}({F},{P})={0}$ (Observation~\ref{obs:baseline}), so the solution is the manufactured state $({\varphi},{F},{P})$ with zero deviation and zero angular-momentum residual.  For $\hat\tau>0$ the corrupted data are generally not admissible. The reconstruction objective changes, and its constrained minimizers need not equal the manufactured state.

\subsection{No perturbation and no enforcement of angular-momentum conservation}
\label{sec:numerical}

We complement the analytical construction above with an actual finite-element computation, using a Firedrake~\cite{Rathgeber2016} implementation of the formulation \eqref{eq:saddle}--\eqref{eq:cK} of Section~\ref{sec:formulation} on a tetrahedral mesh $\mathcal T_h$ of ${\Omega}$, with continuous piecewise-linear (continuous Galerkin, $\mathrm{CG}_1$) and piecewise-constant (discontinuous Galerkin, $\mathrm{DG}_0$) spaces, ${\varphi}_h, {\lambda}_h \in \mathrm{CG}_1(\mathcal T_h;\R^3)$ and ${F}_h, {P}_h, {\mu}_h \in \mathrm{DG}_0(\mathcal T_h;{\R^{3\times3}})$. This subsection considers the \emph{unperturbed} case, $\hat\tau=0$ and $\hat\rho=0$ (no injected data corruption, no penalty), for the total twist $\Theta=2\pi$ (one full turn); with $\hat\tau=0$ the deviation targets $\tilde{{F}},\tilde{{P}}$ of \eqref{eq:Ftilde}--\eqref{eq:Ptilde} coincide exactly with ${F},{P}$, and with $\hat\rho=0$ the functional $\cK$ of \eqref{eq:saddle}--\eqref{eq:cK} is exactly quadratic in $({\varphi},{F},{P},{\lambda},{\mu})$ (the penalty/Lagrange-multiplier term is absent), so each solve below is a single \emph{linear} solve, not a Newton iteration---this is a mesh-convergence check that the finite-element fit to \emph{exact} manufactured data recovers the manufactured solution itself, and that doing so also drives the discrete angular-momentum residual to zero, at the rate the underlying finite-element spaces allow.

We refine isotropically: $\mathcal T_h$ consists of $N\times N\times 6N$ cubes covering ${\Omega}$, each split into $6$ tetrahedra, so that the mesh size $h:=\ell/N=L/(6N)$ is uniform across the three coordinate directions; $N\in\{4,8,16,32\}$ gives $h\in\{1/4,1/8,1/16,1/32\}\,\mathrm m$, the finest level having $\approx3.3\times10^7$ degrees of freedom. At each level we record the $L^2$ errors of the primal fields against the exact manufactured solution, and the $L^1$ and $L^2$ norms of the discrete angular-momentum residual,
\begin{equation}
    \begin{gathered}
        e_\varphi:=\|{\varphi}_h-{\varphi}\|_{L^2},\;
        e_F:=\|{F}_h-{F}\|_{L^2},\;
        e_P:=\|{P}_h-{P}\|_{L^2},\\
        e_{\A}^{(1)}:=\|{\A}({F}_h,{P}_h)\|_{L^1},\;
        e_{\A}^{(2)}:=\|{\A}({F}_h,{P}_h)\|_{L^2}.
    \end{gathered}
\end{equation}
The approximation orders suggested by the polynomial spaces and the smooth exact solution are $O(h^2)$ in $L^2$ for the deformation and $O(h)$ for its gradient and the piecewise-constant stress. In the unconstrained quadratic problem, the weighted Hilbert projection and the strong recovery construction with first-order interpolation and stress moment projection give $e_F,e_P=O(h)$ for these smooth data. Proposition~\ref{obs:eA-rate} then gives $e_{\A}^{(1)}=O(h)$. The observed deformation rate and $L^2$ residual rate are reported below; they do not follow from this first-order estimate alone, and no corresponding rates for the nonlinear constrained stationary solves are proved.%

\begin{remark}[The $L^2$ norm of the residual for the twisting column]
\label{rem:eA-L2}
{Table~\ref{tab:convergence} reports $e_{\A}^{(2)}=\|{\A}({F}_h,{P}_h)\|_{L^2}$. For this stronger norm, the product estimate from Proposition~\ref{obs:eA-rate} gives, provided ${F},{P}\in L^\infty(\Omega;\R^{3\times3})$ and ${P}_h-{P}\in L^\infty(\Omega;\R^{3\times3})$,}
\begin{equation}
    e_{\A}^{(2)}\le 2\|{F}\|_{L^\infty}e_P+2\|{P}\|_{L^\infty}e_F
    +2\|{P}_h-{P}\|_{L^\infty}e_F.
\end{equation}
{For the twisting column the exact fields are bounded: by \eqref{eq:Fnorm}, $|{F}|^2=3+\kappa^2r^2\le3+\kappa^2\ell^2/2$ on ${\Omega}$, and ${P}=\chi(r){F}+g_1\cof{F}$ by \eqref{eq:P}, with $\chi$ and the entries of $\cof{F}$ in \eqref{eq:cofF} bounded on ${\Omega}$. Thus, if $e_F,e_P=O(h)$ and the computed stress also satisfies 
the additional uniform maximum-norm bound $\|P_h-P\|_{L^\infty}=O(1)$
, the displayed inequality yields $e_{\A}^{(2)}=O(h)$. Smoothness of the exact solution gives this order for suitable piecewise-constant interpolants, but does not by itself establish it for the computed saddle-point solution. Accordingly, the $L^2$ rate in Table~\ref{tab:convergence} is an observed numerical rate; proving it for the discrete solution requires a separate maximum-norm error or stability estimate.}
\end{remark}

\begin{figure}[htbp]
\centering
\includegraphics{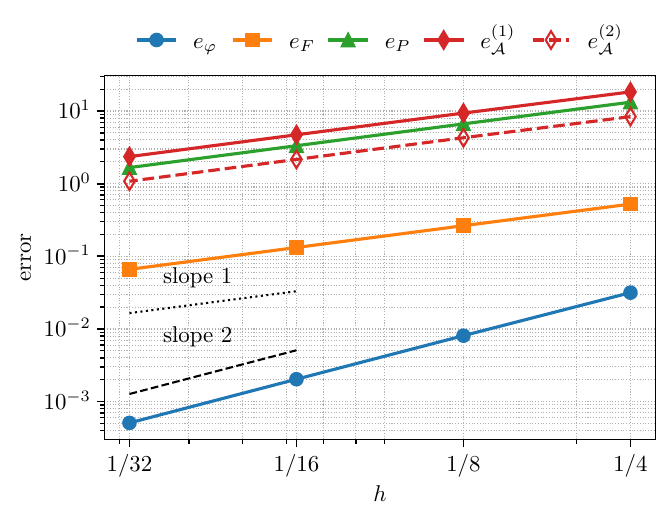}
\caption{Mesh convergence of $e_\varphi,e_F,e_P,e_{\A}^{(1)},e_{\A}^{(2)}$ for the unperturbed twisting column ($\hat\tau=\hat\rho=0$,
$\Theta=2\pi$); black lines show slopes $1$ and $2$.}
\label{fig:convergence}
\end{figure}

Table~\ref{tab:convergence} reports the computed errors and the observed convergence rates (least-squares fit over the four levels); Fig.~\ref{fig:convergence} plots all five quantities against $h$ together with reference slopes $1$ and $2$.

\begin{table}[htbp]
\centering
\begin{tabular}{lcccccc}
\toprule
$N$ & $h$ (m) & $e_\varphi$ & $e_F$ & $e_P$ & $e_{\A}^{(1)}$ & $e_{\A}^{(2)}$ \\
\midrule
$4$  & $0.2500$  & $3.163\times10^{-2}$ & $5.232\times10^{-1}$ & $13.23$              & $18.33$ & $8.370$ \\
$8$  & $0.1250$  & $8.092\times10^{-3}$ & $2.639\times10^{-1}$ & $6.651$ & $9.360$ & $4.286$ \\
$16$ & $0.0625$  & $2.036\times10^{-3}$ & $1.323\times10^{-1}$ & $3.330$ & $4.708$ & $2.157$ \\
$32$ & $0.03125$ & $5.098\times10^{-4}$ & $6.618\times10^{-2}$ & $1.665$ & $2.358$ & $1.081$ \\
\midrule
\multicolumn{2}{l}{observed rate} & $1.99$ & $0.99$ & $1.00$ & $0.99$ & $0.99$ \\
\multicolumn{2}{l}{reference order} & $2$ & $1$ & $1$ & $1$ & $1^*$ \\
\bottomrule
\end{tabular}
\caption{Mesh convergence of the unperturbed twisting column ($\hat\tau=\hat\rho=0$,
$\Theta=2\pi$); 
rates from a least-squares fit of $\log e$ against $\log h$. Reference orders are approximation targets; $^*$the $L^2$ residual order requires additional stability (Remark~\ref{rem:eA-L2}).
}
\label{tab:convergence}
\end{table}

 The observed rates on the four meshes match the approximation targets: $1.99$ for $\varphi$, $0.99$--$1.00$ for $F,P$, and $0.99$ for both residual norms. The errors $e_\varphi$ and $e_F$ do not depend on the material law: with exact data the fit of $F$ to $\tilde F$ under the compatibility constraint decouples from the stress fit. The first-order $L^1$ bound follows from Proposition~\ref{obs:eA-rate}, using the first-order field errors. The $L^2$ order is empirical, consistent with the additional stability discussed in Remark~\ref{rem:eA-L2}. Proposition~\ref{prop:discrete-cgdg} ensures distributional convergence of the products for weakly convergent compatible and discretely equilibrated $\mathrm{CG}/\mathrm{DG}$ sequences, without requiring exact continuum equilibrium of the discrete stress. For the present smooth unperturbed problem the strong $L^2$ field convergence also implies strong $L^1$ residual convergence directly. These observations do not establish analogous error estimates for nonlinear constrained stationary points.

\begin{figure}[htbp]
\centering
\includegraphics{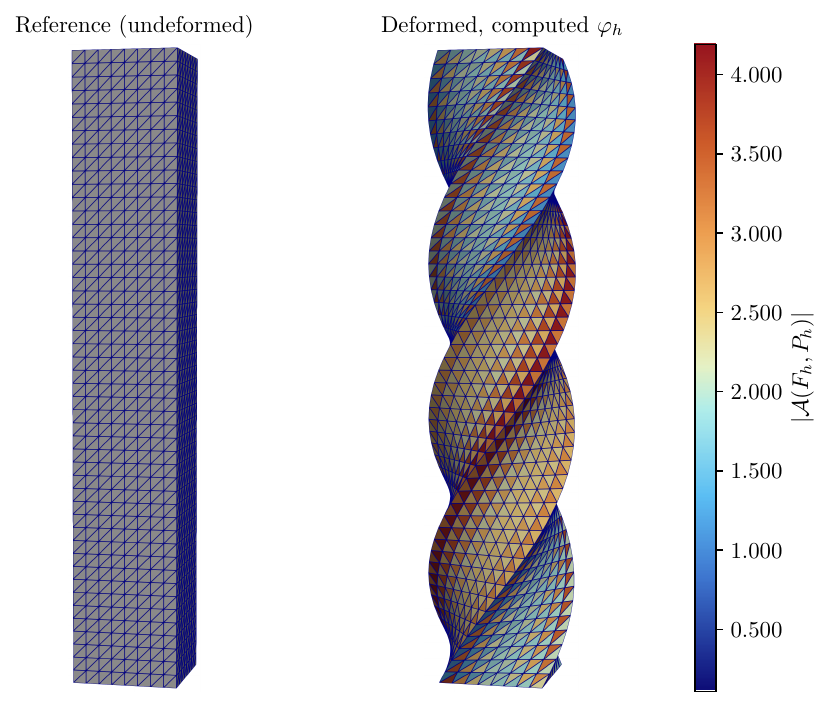}
\caption{Solved state for the unperturbed twisting column ($N=8$, $\hat\tau=\hat\rho=0$,
$\Theta=2\pi$): reference mesh (left) and mesh warped by
${\varphi}_h-{x}$, colored by $|{\A}({F}_h,{P}_h)|$ (right).}
\label{fig:paraview}
\end{figure}

Figure~\ref{fig:paraview} renders the solved state ($N=8$, $\Theta=2\pi$, unperturbed)---the plain reference mesh (left) and the same mesh warped by the \emph{actually computed} displacement field ${\varphi}_h-{x}$ (same view and scale in both subfigures). This is a direct check that the finite-element solution reproduces the expected one-full-turn twist (cf.\ Fig.~\ref{fig:setup}(b) for the geometry) without relying on the exact formula at all. Only the deformed mesh (right subfigure) is colored, by the discrete angular-momentum residual $|{\A}({F}_h,{P}_h)|$, since this field is a property of the \emph{solved} state $({F}_h,{P}_h)$ and not of the undeformed body. The residual is visibly largest along the outward-swept flanks of the twist and smallest near the more axially aligned regions, consistent with ${\A}$ scaling with distance from the twist axis (Section~\ref{sec:manufactured}).  Its values (about $0.11$ to $4.2$) are consistent with the root-mean-square residual $e_{\A}^{(2)}/\sqrt{|\Omega|}\approx1.75$ at $N=8$, using $e_{\A}^{(2)}=4.286$ from Table~\ref{tab:convergence}. The residual is plotted cellwise, exactly as computed for the piecewise-constant $({F}_h,{P}_h)$.

\subsection{Perturbation and enforcement of angular-momentum conservation}
\label{sec:enforcement}

\subsubsection{Penalized formulation}
\label{sec:enforcement-penalty}

We fix a deliberately coarse mesh ($N=4$, the coarsest level of Table~\ref{tab:convergence}, $\approx6.6\times10^4$ degrees of freedom)---this study only needs to resolve the qualitative effect of the penalty, not a converged quantitative value---and sweep the perturbation amplitude $\hat\tau\in\{0,0.02,0.04,0.06,0.08,0.1\}$ of \eqref{eq:Ftilde}--\eqref{eq:Ptilde} against the penalty weight $\hat\rho\in\{0.05,0.10,\dots,2.50\}$ (50 equispaced values) of \eqref{eq:cK}, using $\gamma=50$, $\sigma=0.15$, the noise \eqref{eq:noise} with $m=4$,
${E}_1 = {e}_1\otimes {e}_1+{e}_1\otimes {e}_2+{e}_2\otimes {e}_1-{e}_2\otimes {e}_2$,
${E}_2 = {e}_1\otimes {e}_1-{e}_1\otimes {e}_2+{e}_2\otimes {e}_2$. The discrete multiplier ${\Lambda}_h$ is built cellwise from three independent $\mathrm{DG}_0$ components and the system \eqref{eq:penalty-optimality} is solved by a semismooth Newton method, i.e., Newton's method with the generalized Jacobian of the piecewise-smooth projection in \eqref{eq:pen-Lam}. The weights are swept in increasing order: the first solve starts from the unconstrained fit ($\hat\rho=0$) with ${\Lambda}_h={0}$, and every further solve from the converged state of the previous weight. The iteration is stopped at an absolute residual of $10^{-14}$ and then followed by two further Newton steps, so that every solve ends at round-off rather than wherever the stopping test happens to trigger. We record the angular-momentum residual $e_{\A}^{(1)}$ and the primal fit error $e_\varphi$ against the \emph{exact} manufactured solution (not the corrupted data $\tilde{{F}},\tilde{{P}}$), and compare with the norm $\|{\Lambda}_h\|_{L^\infty}$ of the multiplier of the exact solve of Section~\ref{sec:enforcement-multiplier}, which, by the relation of Section~\ref{sec:formulation}, is the threshold for exact penalization.

\begin{table}[htbp]
\centering
\begin{tabular}{cccccccc}
\toprule
$\hat\tau$ & $\|{\Lambda}_h\|_{L^\infty}$ & $e_{\A}^{(1)}(\hat\rho{=}0)$ & $e_{\A}^{(1)}(\hat\rho_-)$ & $e_{\A}^{(1)}(\hat\rho_+)$
 & $e_\varphi(\hat\rho{=}0)$ & $e_\varphi(\hat\rho_+)$ \\
\midrule
$0$    & $1.568$ & $18.33$ & $3.9\times10^{-3}$ & $2.0\times10^{-14}$ & $3.163\times10^{-2}$ & $1.942\times10^{-1}$ \\
$0.02$ & $1.604$ & $18.59$ & $1.4\times10^{-4}$ & $1.9\times10^{-14}$ & $3.429\times10^{-2}$ & $2.015\times10^{-1}$ \\
$0.04$ & $1.671$ & $19.43$ & $1.8\times10^{-3}$ & $1.9\times10^{-14}$ & $4.124\times10^{-2}$ & $2.170\times10^{-1}$ \\
$0.06$ & $1.753$ & $20.78$ & $6.5\times10^{-5}$ & $1.9\times10^{-14}$ & $5.074\times10^{-2}$ & $2.392\times10^{-1}$ \\
$0.08$ & $1.844$ & $22.59$ & $1.8\times10^{-3}$ & $1.9\times10^{-14}$ & $6.162\times10^{-2}$ & $2.667\times10^{-1}$ \\
$0.1$  & $1.946$ & $24.77$ & $1.3\times10^{-3}$ & $1.9\times10^{-14}$ & $7.327\times10^{-2}$ & $2.980\times10^{-1}$ \\
\bottomrule
\end{tabular}
\caption{Exact $L^1$ penalty ($N=4$): threshold $\|{\Lambda}_h\|_{L^\infty}$ from the
multiplier solve, and $e_{\A}^{(1)}$, $e_\varphi$ at $\hat\rho=0$ and at the tested weights $\hat\rho_-<\|{\Lambda}_h\|_{L^\infty}\le\hat\rho_+$
adjacent to the threshold (grid spacing $0.05$); all $\hat\rho$ are plotted in Fig.~\ref{fig:penalty-study}.}
\label{tab:penalty-study}
\end{table}

\begin{figure}[htbp]
\centering
\includegraphics{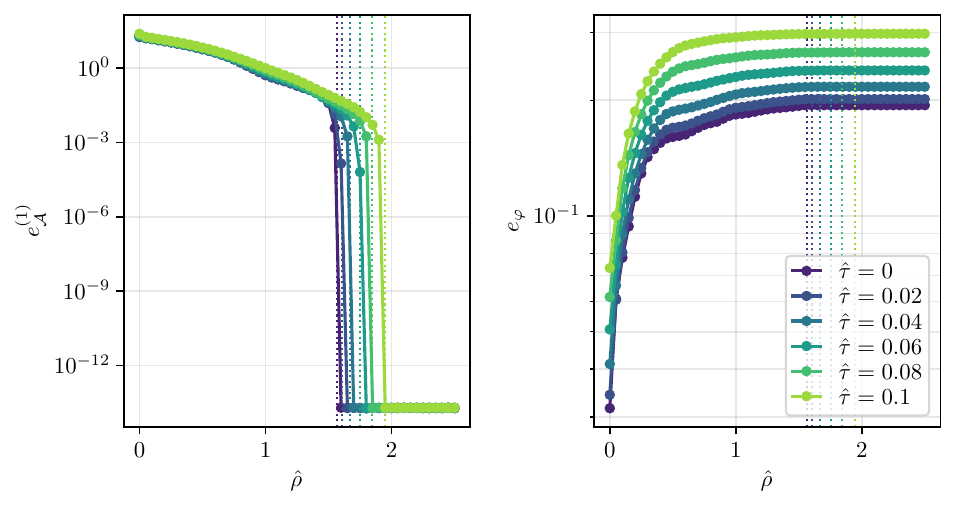}
\caption{Exact $L^1$ penalty ($N=4$): $e_{\A}^{(1)}$ (left) and
$e_\varphi$ (right) against $\hat\rho$, for each $\hat\tau$; the dotted lines mark the thresholds
$\|{\Lambda}_h\|_{L^\infty}$ of Table~\ref{tab:penalty-study} (same colors).}
\label{fig:penalty-study}
\end{figure}

Figure~\ref{fig:penalty-study} and Table~\ref{tab:penalty-study} show a sharp transition near the norm of the computed stationary multiplier. Below it, the residual decreases with the weight and is between $6\times10^{-5}$ and $4\times10^{-3}$ at the last grid point before the threshold. The fraction of cells with active bound decreases to at most $0.7\%$ there. At the first grid point above the threshold, the residual drops to round-off; the deformation errors of the penalty and multiplier solves agree to all reported digits above the threshold. The reported multiplier norm increases from $1.568$ to $1.946$ as the corruption grows. The nonzero value at zero corruption reflects a discretization-induced angular-momentum residual. These are observations for the computed stationary branches, not a general solver-convergence result or a certificate for all global minimizers.%

The right subfigure of Fig.~\ref{fig:penalty-study} shows an increase of $e_\varphi$ up to the transition, followed by a plateau, even for exact observations. At zero penalty the weighted projection onto the discrete affine compatibility and equilibrium set is not necessarily moment-balanced. Imposing the cellwise nonlinear condition restricts the feasible set and can change the reconstructed fields. The deformation error relative to the exact manufactured field is a reconstruction diagnostic, not the minimized deviation functional. The increase of the global minimum of $\Psi_0$ on restricting $\E_{0,h}$ to $\E_h$, when both minima exist, is the actual variational cost. We do not infer its magnitude from $e_\varphi$. The observed deformation-error ratios are $6.1$ at zero corruption and $4.1$ at $\hat\tau=0.1$; their interpretation is limited to the reported fields.%

\subsubsection{Lagrange-multiplier formulation}
\label{sec:enforcement-multiplier}

We solve the multiplier formulation \eqref{eq:saddle-Lambda}--\eqref{eq:saddle-optimality} of Section~\ref{sec:formulation} monolithically by Newton's method. The setting is that of Section~\ref{sec:enforcement-penalty} (mesh $N=4$, the same six perturbation amplitudes $\hat\tau$), but there is no weight $\hat\rho$ to sweep.

Discretely, ${\mu}_h,{F}_h,{P}_h\in\mathrm{DG}_0(\mathcal T_h;{\R^{3\times3}})$ as before, and ${\Lambda}_h$ is built cellwise from exactly \emph{three} independent scalar $\mathrm{DG}_0$ components---matching the three independent entries of the skew tensor ${\A}({F},{P})$---rather than a full ${\R^{3\times3}}$-valued $\mathrm{DG}_0$ tensor: pairing a full tensor multiplier against the already-skew ${\A}({F},{P})$ would leave its symmetric part completely undetermined (${S}:{\A}=0$ for every symmetric ${S}$), making the discrete system singular. With this reduced multiplier space the system is square and the ${\Lambda}$-stationarity condition forces ${\A}({F}_h,{P}_h)={0}$ \emph{pointwise, exactly}, cell by cell, to Newton/linear-solve tolerance. One further subtlety: at the trivial initial guess ${\varphi}={F}={P}={0}$, ${\A}({F},{P})={P}{F}^T-{F}{P}^T\equiv{0}$ identically, since ${\A}$ is \emph{bilinear} in $({F},{P})$; the ${\Lambda}$-$({F},{P})$ coupling in the Jacobian is then also identically zero, and the linear solve at the very first Newton iteration fails. We therefore warm-start each solve from the unconstrained fit ($\hat\rho=0$ of Section~\ref{sec:enforcement-penalty}, itself a single linear solve), which has genuinely nonzero $({F}_h,{P}_h)$, and the full system then converges directly. As in Section~\ref{sec:enforcement-penalty}, each solve is completed by two further Newton steps, so that it ends at round-off.

\begin{table}[htbp]
\centering
\begin{tabular}{lccccc}
\toprule
$\hat\tau$ & $e_{\A}^{(1)}$ ($\hat\rho{=}0$) & $e_{\A}^{(1)}$ (multiplier) & $e_\varphi$ ($\hat\rho{=}0$)
 & $e_\varphi$ (multiplier) & $\|{\Lambda}_h\|_{L^\infty}$ \\
\midrule
$0$ & $18.33$ & $1.9\times10^{-14}$ & $3.163\times10^{-2}$ & $1.942\times10^{-1}$ & $1.568$ \\
$0.02$ & $18.59$ & $1.9\times10^{-14}$ & $3.429\times10^{-2}$ & $2.015\times10^{-1}$ & $1.604$ \\
$0.04$ & $19.43$ & $1.9\times10^{-14}$ & $4.124\times10^{-2}$ & $2.170\times10^{-1}$ & $1.671$ \\
$0.06$ & $20.78$ & $1.9\times10^{-14}$ & $5.074\times10^{-2}$ & $2.392\times10^{-1}$ & $1.753$ \\
$0.08$ & $22.59$ & $1.9\times10^{-14}$ & $6.162\times10^{-2}$ & $2.667\times10^{-1}$ & $1.844$ \\
$0.1$ & $24.77$ & $2.0\times10^{-14}$ & $7.327\times10^{-2}$ & $2.980\times10^{-1}$ & $1.946$ \\
\bottomrule
\end{tabular}
\caption{Exact multiplier ($N=4$): $e_{\A}^{(1)}$ and $e_\varphi$ of the unconstrained fit ($\hat\rho=0$) and the
multiplier solve, and the multiplier bound $\|{\Lambda}_h\|_{L^\infty}$ (the maximum of $|{\Lambda}_h|$ over the cells).}
\label{tab:multiplier-study}
\end{table}

\begin{figure}[htbp]
\centering
\includegraphics{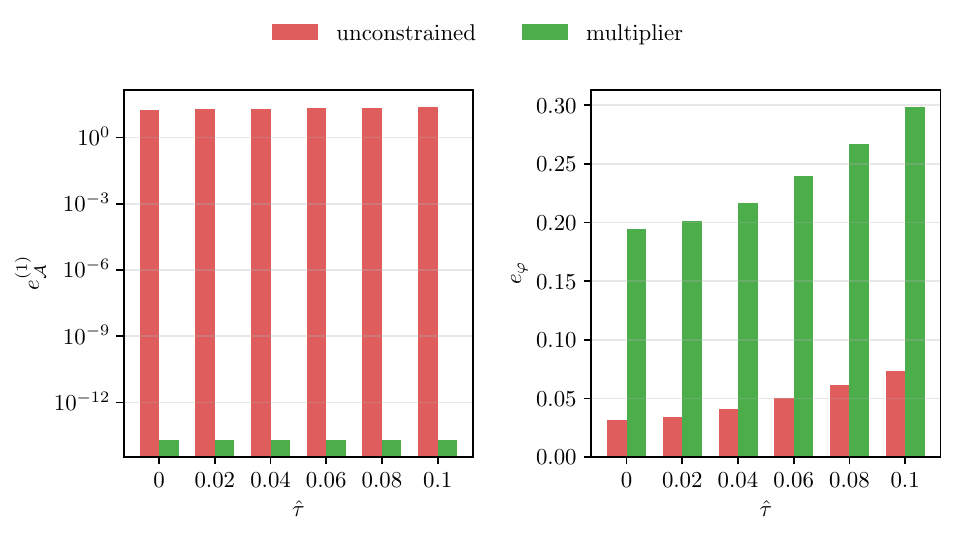}
\caption{Exact multiplier ($N=4$): $e_{\A}^{(1)}$ (left, log scale) and $e_\varphi$ (right)
of the unconstrained fit (red) and the multiplier solve (green), for each $\hat\tau$.}
\label{fig:multiplier-study}
\end{figure}

The multiplier does exactly what an exact constraint should: $e_{\A}^{(1)}$ lands at round-off ($1.9\times10^{-14}$ to $2.0\times10^{-14}$) for every $\hat\tau$ tested (Table~\ref{tab:multiplier-study}, Fig.~\ref{fig:multiplier-study}), not merely \emph{small}, as a smooth (e.g., quadratic) penalty would leave it for any finite weight---because ${\A}({F}_h,{P}_h)={0}$ is here a first-order optimality condition of the discrete system itself, not a residual being driven down by an increasing weight. This is achieved in a single solve, with no weight to tune and no continuation schedule; the linear system size is essentially unchanged (three extra scalar $\mathrm{DG}_0$ fields per cell).

The multiplier and penalty solves give matching reported deformation errors and negligible moment residuals above the computed threshold, in agreement with their stationarity relation. Equality of the full phase-space states would additionally require direct differences of $\varphi_h,F_h,P_h$ and comparison of objective values. The reported $N=4$ multiplier norms ($1.568$ to $1.946$) exceed the sufficient strict convexity bound \eqref{eq:certificate-bound}, so none of these runs is certified as a global saddle point; a restricted Hessian check or another global optimality certificate would be needed. Among all reported runs, only the unperturbed one on the finest mesh ($N=16$, $\|{\Lambda}_h\|_{L^\infty}=0.458$, Table~\ref{tab:multiplier-recovery}) satisfies \eqref{eq:certificate-bound}; subject to exact integration and exact feasibility and stationarity (the computations satisfy these only to solver tolerance), this certifies that global saddle point and global exactness for weights strictly above its multiplier norm. No claim of full state equality or global exactness is based on matching errors alone.%

Table~\ref{tab:multiplier-recovery} reports the multiplier norms on three meshes. At $\hat\tau=0$ the observed values approximately halve under refinement; at $\hat\tau=0.1$ they are $1.946$, $1.307$, $1.193$. A fixed weight $\hat\rho=1.95$ (the first weight of the grid above the $N=4$ multiplier norm, reached by the same continuation) produces cellwise moment balance to round-off on these three meshes. These finite observations prove neither a uniform bound nor convergence of a continuum multiplier. If a uniformly bounded family of global saddle-point multipliers were available, a fixed weight strictly larger than their supremum would give global exactness on every mesh. This is not established; the conditional diagonal limit of Theorem~\ref{thm:diagonal} remains relevant.%

\begin{table}[htbp]
\centering
\begin{tabular}{rccc}
\toprule
$N$ & $\|{\Lambda}_h\|_{L^\infty}$ ($\hat\tau=0$) & $\|{\Lambda}_h\|_{L^\infty}$ ($\hat\tau=0.1$)
 & $e_{\A}^{(1)}$ ($\hat\rho=1.95$, $\hat\tau=0.1$) \\
\midrule
$4$  & $1.568$  & $1.946$ & $1.9\times10^{-14}$ \\
$8$  & $0.839$  & $1.307$ & $2.0\times10^{-14}$ \\
$16$ & $0.458$ & $1.193$ & $2.0\times10^{-14}$ \\
\bottomrule
\end{tabular}
\caption{Bound of the multiplier under mesh refinement: $\|{\Lambda}_h\|_{L^\infty}$ of the
exact multiplier solve for $\hat\tau=0$ and $\hat\tau=0.1$, and the residual of the exact $L^1$ penalty
at the fixed weight $\hat\rho=1.95$.}
\label{tab:multiplier-recovery}
\end{table}

Table~\ref{tab:refinement} repeats the multiplier solve on finer meshes. For uncorrupted data the reported deformation errors decrease with successive observed orders $1.7$ and $1.8$, while the gradient error decreases at approximately first order. The deformation-error ratios relative to the unconstrained fit are $6.1$, $7.3$ and $8.3$ on the tested meshes. These are empirical rates and ratios, not an asymptotic error estimate for constrained minimizers. For $\hat\tau=0.1$, the reported deformation errors are $0.298$, $0.234$ and $0.229$; the observations are consistent with a nonzero reconstruction error for corrupted data, but do not establish its limiting value. The moment residual remains at round-off.%

\begin{table}[htbp]
\centering
\begin{tabular}{lcccc}
\toprule
$N$ & $e_\varphi$ ($\hat\tau=0$) & $e_F$ ($\hat\tau=0$) & $e_\varphi$ ($\hat\tau=0.1$) & $e_{\A}^{(1)}$ ($\hat\tau=0.1$) \\
\midrule
$4$  & $1.942\times10^{-1}$ & $7.031\times10^{-1}$ & $2.980\times10^{-1}$ & $2.0\times10^{-14}$ \\
$8$  & $5.906\times10^{-2}$ & $3.245\times10^{-1}$ & $2.340\times10^{-1}$ & $2.0\times10^{-14}$ \\
$16$ & $1.686\times10^{-2}$ & $1.477\times10^{-1}$ & $2.291\times10^{-1}$ & $2.0\times10^{-14}$ \\
\bottomrule
\end{tabular}
\caption{Exact multiplier on refined meshes: $e_\varphi$, $e_F$ at $\hat\tau=0$ and
$e_\varphi$, $e_{\A}^{(1)}$ at $\hat\tau=0.1$.}
\label{tab:refinement}
\end{table}

\subsubsection{Penalized formulation vs.\ Lagrange-multiplier formulation}
\label{sec:enforcement-comparison}

\begin{figure}[!htbp]
\centering
\includegraphics{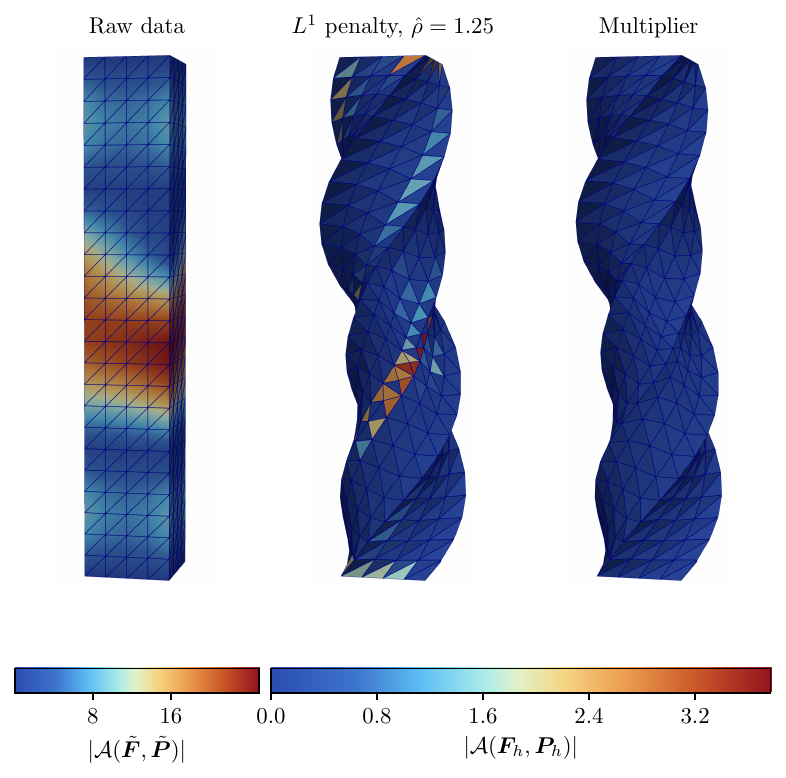}
\caption{Comparison at $\hat\tau=0.15$: raw data $(\tilde{{F}},\tilde{{P}})$ on the reference mesh (left),
exact $L^1$ penalty below the multiplier bound, $\hat\rho=1.25$ (center), and exact multiplier (right),
colored by $|{\A}|$; the last two share one scale. The solved states are colored cellwise.}
\label{fig:extreme-case}
\end{figure}

We close with a side-by-side comparison at a larger amplitude, $\hat\tau=0.15$ (one and a half times the largest tested above), on the same fixed $N=4$ mesh, with the exact $L^1$ penalty at two weights, below and above the multiplier bound $\|{\Lambda}_h\|_{L^\infty}=2.496$ ($\hat\rho=1.25$ and $\hat\rho=3.00$, i.e., $0.5$ and $1.2$ times the bound), and the exact multiplier (Table~\ref{tab:extreme-case}, Fig.~\ref{fig:extreme-case}). The multiplier solve starts from the unconstrained fit; both penalty weights are reached by the continuation in $\hat\rho$ of Section~\ref{sec:enforcement-penalty}, in steps of $0.05$. At this amplitude the raw perturbed data are already clearly inconsistent with angular momentum: $\|\tilde{{F}}-{F}\|_{L^2}=0.5196$, $\|\tilde{{P}}-{P}\|_{L^2}=11.78$, and $\|{\A}(\tilde{{F}},\tilde{{P}})\|_{L^2}=24.69$, largest near mid-height as designed, with an additional noise-driven contribution $\hat\tau({P}{R}_F^T-{R}_F{P}^T)$ along the column that is larger than for a softer law because it scales with ${P}$ (Fig.~\ref{fig:extreme-case}, left; cf.\ Fig.~\ref{fig:violation} and \eqref{eq:residual-exact}).

\begin{table}[htbp]
\centering
\begin{tabular}{lccc}
\toprule
 & $e_{\A}^{(1)}$ & reduction (vs.\ raw data) & $e_\varphi$ \\
\midrule
raw data ($\tilde{{F}},\tilde{{P}}$)                    & $4.472\times10^{1}$  & --                        & -- \\
$L^1$ penalty, $\hat\rho=1.25$                     & $6.63\times10^{-1}$ & $67\times$               & $3.886\times10^{-1}$ \\
$L^1$ penalty, $\hat\rho=3.00$                     & $2.0\times10^{-14}$  & $2.2\times10^{15}\times$ & $3.878\times10^{-1}$ \\
exact multiplier                                        & $2.0\times10^{-14}$  & $2.3\times10^{15}\times$ & $3.878\times10^{-1}$ \\
\bottomrule
\end{tabular}
\caption{Comparison at $\hat\tau=0.15$ (fixed mesh $N=4$, $\|{\Lambda}_h\|_{L^\infty}=2.496$):
$e_{\A}^{(1)}$ of the raw data and of the solved states, its reduction, and $e_\varphi$ against the exact solution.}
\label{tab:extreme-case}
\end{table}

Above the computed bound, the two stationary solves have matching deformation errors to the displayed precision and moment residuals at round-off. Below the bound the nonzero residual is confined to cells with active multiplier bound, mainly near mid-height, as predicted by the projection condition, and is reduced by a factor of $67$ relative to the raw data. The deformation error differs by about $0.2\%$ from that of the multiplier solve. It is not a measurement of the deviation objective. Since the computed multiplier norm $2.496$ exceeds \eqref{eq:certificate-bound}, global saddle-point optimality is not certified here. Direct phase-space differences and objective values are not available in the reported diagnostics; matching errors do not establish identical states. If the multiplier bound is strictly inactive in every cell of a stationary penalty solve, its cellwise residual vanishes, independently of global optimality.%

\section{Conclusions}
\label{sec:conclusions}

In this work, we have formulated three-dimensional data-driven finite elasticity with balance of angular momentum imposed as an explicit constraint on the admissible states. The local phase state is the pair $(F,P)$ in $L^p\times L^q$. Compatibility and force equilibrium are linear, frame indifference acts on the material data set, and angular momentum introduces the nonlinear pointwise constraint $PF^T-FP^T=0$. In contrast with classical hyperelasticity, where this condition follows from objectivity of the stored energy, it is not inherited by data-driven solutions when the material data are noisy or corrupted, and it must therefore be accounted for explicitly.

The compensated-compactness framework and weak closedness of the moment-balanced admissible set originate in~\cite{ContiMullerOrtiz2020}. Building on that framework, our principal analytical contributions are the weak lower semicontinuity of the $L^1$ residual penalty and a discrete distributional continuity result for the $\mathrm{CG}/\mathrm{DG}$ pairing. Under the independent nonemptiness, coercivity and deviation lower-semicontinuity hypotheses, the constrained and penalized problems attain their minima; the penalty limit is sequential weak $\Gamma$-convergence with no equi-integrability requirement. Our sufficient condition for exact finite-weight minimization is a global saddle-point multiplier; stationarity alone is not sufficient. The zero-distance constitutive equilibrium result is conditional on zero infimum; general existence is not established.

For the discrete problem, the mechanical weak closedness and strong recovery construction are verified for the $\mathrm{CG}/\mathrm{DG}$ pairing. Material consistency and the penalty-weighted recovery condition along the diagonal remain additional hypotheses. First-order $L^2$ field errors give an $O(h)$ residual in $L^1$, with no assumption of exact compatibility or equilibrium in this estimate; the $L^2$ residual rate requires further control.

The twisting column is a manufactured reconstruction benchmark built on an objective, polyconvex, and stress-free law. Its spatially prescribed singleton data are not a frame-indifferent material set, although the underlying manufactured stress law is objective. On the tested meshes the multiplier and penalty stationary solves give cellwise moment balance to solver tolerance above the observed multiplier threshold; the reported diagnostics are consistent with common stationary solutions. A sufficient global saddle certificate is available for small multipliers, but not established for all tests. No uniform bound, general nonlinear error rate or global solver convergence is inferred from the mesh studies.

Open questions include constitutive equilibrium existence for general physical finite-elasticity laws and loads; orientation preservation and noninterpenetration in the phase-space formulation; integral relaxation of general nonconvex, objective material data with the nonlinear constraint; and multiplier existence and uniform discrete stability. The growth restrictions of the CMO phase-space coercivity condition exclude singular stresses near collapse. The present analysis provides a basis for studying these issues without assuming convexity of the physical stored energy.%

\begingroup\small 
\section*{CRediT authorship contribution statement}

\noindent R.~Codina: Conceptualization, Methodology, Formal analysis, Investigation, Writing -- original draft,
Writing -- review \& editing.

\noindent C.~G.~Gebhardt: Conceptualization, Methodology, Formal analysis, Investigation, Software, Writing -- original draft,
Writing -- review \& editing.

\noindent M.~Ortiz: Conceptualization, Methodology, Formal analysis, Investigation, Writing -- original draft,
Writing -- review \& editing.

\section*{Declaration of competing interest}

\noindent The authors declare the following financial interests/personal relationships which may be considered as potential competing interests: R.~Codina reports financial support provided by the Government of Catalonia; C.~G.~Gebhardt reports financial support provided by the European Research Council; M.~Ortiz reports financial support provided by the International Centre for Numerical Methods in Engineering (CIMNE). The authors declare that they have no other known competing financial interests or personal relationships that could have appeared to influence the work reported in this paper.

\section*{Acknowledgements}

\noindent R.~Codina gratefully acknowledges support from the ICREA Acad\`emia programme of the Generalitat de Catalunya.

\noindent C.~G.~Gebhardt gratefully acknowledges the financial support from the European Research Council through the ERC Consolidator Grant ``DATA-DRIVEN OFFSHORE'' (Project ID 101083157).

\noindent M.~Ortiz gratefully acknowledges the financial support of the Centre Internacional de M\`etodes Num\`erics a l'Enginyeria (CIMNE) of the Universitat Polit\`ecnica de Catalunya (UPC), Spain, through the UNESCO Chair for Numerical Methods in Engineering.

\section*{Data availability}

\noindent The code and data supporting the numerical results are available from the corresponding author upon reasonable request.

\endgroup


\begin{thebibliography}{99}
\bibitem{KirchdoerferOrtiz2016} T. Kirchdoerfer and M. Ortiz. Data-driven computational mechanics. Computer Methods in Applied Mechanics and Engineering, 304:81--101, 2016.
\bibitem{KirchdoerferOrtiz2018} T. Kirchdoerfer and M. Ortiz. Data-driven computational dynamics. International Journal for Numerical Methods in Engineering, 113:1697--1710, 2018.
\bibitem{KirchdoerferOrtiz2017} T. Kirchdoerfer and M. Ortiz. Data driven computing with noisy material data sets. Computer Methods in Applied Mechanics and Engineering, 326:622--641, 2017.
\bibitem{Galetzka2021} A. Galetzka, D. Loukrezis, and H. De Gersem. Data-driven solvers for strongly nonlinear material response. International Journal for Numerical Methods in Engineering, 122:1538--1562, 2021.
\bibitem{ContiHoffmannOrtiz2023a} S. Conti, F. Hoffmann, and M. Ortiz. Convergence rates for ansatz-free data-driven inference in physically constrained problems. Zeitschrift f\"ur Angewandte Mathematik und Mechanik, 103:e202200481, 2023.
\bibitem{ContiHoffmannOrtiz2023b} S. Conti, F. Hoffmann, and M. Ortiz. Model-free and prior-free data-driven inference in mechanics. Archive for Rational Mechanics and Analysis, 247(7), 2023.
\bibitem{ContiMullerOrtiz2018} S. Conti, S. M\"uller, and M. Ortiz. Data-driven problems in elasticity. Archive for Rational Mechanics and Analysis, 229:79--123, 2018.
\bibitem{ContiMullerOrtiz2020} S. Conti, S. M\"uller, and M. Ortiz. Data-driven finite elasticity. Archive for Rational Mechanics and Analysis, 237:1--33, 2020.
\bibitem{CodinaGebhardtOrtizPorous} R. Codina, C. G. Gebhardt, and M. Ortiz. Existence of thermodynamically consistent solutions for data-driven porous media problems. Computer Methods in Applied Mechanics and Engineering, 464:119605, 2027.
\bibitem{Murat1978} F. Murat. Compacit\'e par compensation. Annali della Scuola Normale Superiore di Pisa, Classe di Scienze, 5:489--507, 1978.
\bibitem{Tartar1979} L. Tartar. Compensated compactness and applications to partial differential equations. In R. J. Knops, editor, Nonlinear Analysis and Mechanics: Heriot-Watt Symposium, Vol. IV, volume 39 of Research Notes in Mathematics, pages 136--212. Pitman, Boston, MA, 1979.
\bibitem{FonsecaMuller1999} I. Fonseca and S. M\"uller. $\mathcal A$-quasiconvexity, lower semicontinuity, and Young measures. SIAM Journal on Mathematical Analysis, 30:1355--1390, 1999.
\bibitem{ScottZhang1990} L. R. Scott and S. Zhang. Finite element interpolation of nonsmooth functions satisfying boundary conditions. Mathematics of Computation, 54:483--493, 1990.
\bibitem{NitscheSchatz1974} J. A. Nitsche and A. H. Schatz. Interior estimates for Ritz--Galerkin methods. Mathematics of Computation, 28:937--958, 1974.
\bibitem{Bazon2025} P. B. Bazon, C. G. Gebhardt, G. C. Buscaglia, and R. F. Ausas. Numerical approximation of a PDE-constrained optimization problem that appears in data-driven computational mechanics. International Journal for Numerical Methods in Engineering, 127:e70283, 2025.
\bibitem{Codina2026} R. Codina, R. F. Ausas, P. B. Bazon, and C. G. Gebhardt. A variational multiscale approach to PDE-constrained optimization problems arising in data-driven computational mechanics. Comput. Methods Appl. Mech. Eng., 456:118944, 2026.
\bibitem{Haider2017} J. Haider, C. H. Lee, A. J. Gil, and J. Bonet. A first-order hyperbolic framework for large strain computational solid dynamics: An upwind cell centred Total Lagrangian scheme. Int. J. Numer. Methods Eng., 109:407--456, 2017.
\bibitem{Ciarlet1988} P. G. Ciarlet. Mathematical Elasticity, Volume I: Three-Dimensional Elasticity. North-Holland, 1988.
\bibitem{Rathgeber2016} F. Rathgeber, D. A. Ham, L. Mitchell, M. Lange, F. Luporini, A. T. T. McRae, G.-T. Bercea, G. R. Markall, and P. H. J. Kelly. Firedrake: Automating the finite element method by composing abstractions. ACM Trans. Math. Softw., 43:24, 2016.
\end{thebibliography}
\end{document}